\documentclass[11pt]{amsart}
\usepackage{amsmath, amsthm, amssymb}
\usepackage{amsfonts}
\usepackage{mathtools}

\usepackage[cal=boondox]{mathalfa}
\usepackage{bbm}
\usepackage{mathrsfs}
\usepackage{stmaryrd}
\usepackage{esint}
\usepackage[T1]{fontenc}
\usepackage{lmodern}

\usepackage{graphicx}
\usepackage{tikz}
\usepackage{tikz-cd}
\usetikzlibrary{arrows}
\usepackage[all,cmtip]{xy}
\usepackage{amscd}
\usepackage{picinpar}

\usepackage{enumerate}
\usepackage{enumitem}
\usepackage{comment}
\usepackage{array,booktabs,longtable,ragged2e}
\usepackage{extarrows}
\usepackage{verbatim}
\usepackage{calc}
\usepackage{xcolor}
\usepackage{xltabular}

\usepackage{hyperref}

\numberwithin{equation}{section}

\theoremstyle{plain}
\newtheorem{thm}{Theorem}
\numberwithin{thm}{section}
\newtheorem{cor}[thm]{Corollary}
\newtheorem{lem}[thm]{Lemma}
\newtheorem{prop}[thm]{Proposition}

\newtheorem{mainthm}{Theorem}

\theoremstyle{definition}
\newtheorem{defi}[thm]{Definition}

\theoremstyle{remark}
\newtheorem{rem}[thm]{Remark}

\newcolumntype{L}[1]{>{\RaggedRight\arraybackslash}p{#1}}
\DeclareMathOperator{\PGL}{PGL}

\DeclareMathOperator{\Aut}{Aut}
\DeclareMathOperator{\End}{End}
\DeclareMathOperator{\Hom}{Hom}
\DeclareMathOperator{\Spec}{Spec}

\DeclareMathOperator{\Id}{Id}
\DeclareMathOperator{\coh}{H}

\DeclareMathOperator{\supp}{supp}

\def\bA{{\mathbb{A}}}

\def\bC{{\mathbb{C}}}

\def\bZ{{\mathbb{Z}}}

\def\bP{{\mathbb{P}}}
\def\bN{{\mathbb{N}}}
\def\bQ{{\mathbb{Q}}}
\def\bK{{\mathbb{K}}}

\def\sK{{\mathscr{K}}}

\newcommand{\dashmapsto}{\mapstochar\dashrightarrow}

\begin{document}
\title[Commuting skew products]{Commuting Skew Products and Twisted Rational Maps}
\author{Hongming Nie}
\address{Los Angeles, CA, USA}
\email{hongming.i.nie@gmail.com}

\author{Shengyuan Zhao}
\address{Universit\'e Paul Sabatier, Institut de Math\'ematiques de Toulouse, 118, route de Narbonne, F-31062 Toulouse, France}
\email{shengyuan.zhao@math.univ-toulouse.fr}

\begin{abstract}
We classify pairs of commuting dominant rational skew products on $\mathbb C^2$. We prove that, up to suitable iterates and simultaneous fiberwise change of coordinates, every such pair belongs to one of four classes: monomial, Dickson-Tchebyshev, isotrivial Latt\`es, or non-isotrivial Latt\`es. Both our result and our method are reminiscent of Ritt's classical work. Our proof proceeds by treating skew products in the formalism of twisted rational maps, which are compositions of rational functions with Galois actions. We first classify commuting twisted rational maps by studying maps between orbifolds, and then carry out a descent analysis over the function field of the base.
\end{abstract}

\maketitle

\tableofcontents

\section{Introduction}\label{sec:intro}

\subsection{History}
The study of commuting transformations plays a central role in dynamical systems. A guiding question raised by Smale asks whether the centralizer of a generic diffeomorphism of a compact manifold consists only of its iterates (see \cite{BCW}). In holomorphic dynamics, understanding the structure of commuting rational functions was one of the primary motivations of Fatou and Julia's pioneer works, see \cite{Fatou,Julia}. Ritt developed a different approach in \cite{Rittcomposite} (see \cite{ZieveMueller} for a modern treatment) and proved in \cite{Rittpermutable} his celebrated theorem stating that two complex one-variable rational functions without common iterates commute if and only if they are monomial, Tchebyshev or Latt\`es. Much later Eremenko~\cite{Eremenko} obtained an analytic proof of Ritt's theorem in the spirit of Fatou--Julia theory, and Pakovich~\cite{PakovichCommuting} obtained more precise results for rational maps sharing common iterates. 

Commuting rational maps of higher dimensional projective spaces are substantially more difficult to understand. In contrast to $\bP^1$, when $n\geq 2$, a rational self-map of $\bP^n$ is not necessarily an endomorphism since it may have an indeterminacy locus. Moreover, even a birational self-map (i.e.\ an invertible rational map) can exhibit chaotic dynamics. 

Dinh--Sibony~\cite{DinhSibonyPermutable} and Kaufmann~\cite{Kaufmann} studied commuting endomorphisms of degree $\geq 2$ of $\bP^n$ without common iterates, and obtained a complete classification when $n=2$: the only possibilities are certain maps induced by affine transformations on $\bC^2$. Yugang Zhang~\cite{Zhang} proved that a generic endomorphism of degree $\geq 2$ commutes only with its own iterates. 

Centralizers of infinite order birational self-maps of $\bP^2$ have been studied in \cite{Bis04, BlancCantat, BlancDeserti, CantatTits, CerveauDeserti, FriedlandMilnor, Lamy}; the classification is completed in the second author's paper \cite{ZhaoCentralizer}. In higher dimension results in \cite{Bis08} and \cite[Th.~1.6]{LonjouUrech} suggested that most birational self-maps of $\bP^n,n\geq 3$ have virtually cyclic centralizers. 

We mention also that Medvedev--Scanlon~\cite{MedvedevScanlon} and Medvedev--Nguyen--Scanlon~\cite{MedvedevNguyenScanlon} used Ritt's decomposition theory~\cite{Rittcomposite} to study certain skew-invariant subvarieties of coordinatewise polynomial maps. The commutation relations for twisted rational maps studied here can also be expressed in their formalism. In particular a special case of our Theorem~\ref{mainthm:main-twisted-classification} is a consequence of their work, see Remark~\ref{rem:MNS-remark}.

\subsection{Skew products}
In this paper, we study complex rational maps of $\bP_\bC^2$ which can be written, in suitable affine coordinates of $\bC^2$, in the form 
\[
\Phi:(x,z)\dashmapsto \big(p(x),\phi(x,z)\big), \qquad p\in \bC(x), \phi\in\bC(x)(z).
\]
Such maps are commonly referred to as \emph{skew product rational maps}. From an algebro-geometric viewpoint, such a map can be regarded as a rational self-map of a projective ruled surface that permutes the fibers of the rational fibration induced by the projection on the $x$ coordinate. We note that even when both $p$ and $\phi$ are polynomials, the map $\Phi$ does not necessarily extend to an endomorphism of $\bP^2_\bC$. 
When \(\Phi\) is birational, it belongs to the so-called de Jonqui\`eres group. Commuting pairs of such de Jonqui\`eres maps were classified in~\cite{ZhaoCentralizer} using two-dimensional birational geometry over \(\bC\) and an embryonic form of the method of our current paper.  
Recall:
\begin{defi}\label{def:lattes-map}
Let \(k\) be a field. A rational map \(R\in k(z)\) of degree at least two is a \emph{Latt\`es map over \(k\)} if there exist an elliptic curve \(E\) over \(k\), a quotient morphism \(\pi:E\to\bP^1_k\) by a finite
group of \(k\)-automorphisms of the curve \(E\), and an affine isogeny \(A:E\to E\) over \(k\) such that \(\pi\circ A=R\circ\pi\).
\end{defi}

We introduce the skew-product analogues of the three families appearing in Ritt's classification~\cite{Rittpermutable} of commuting one-variable rational functions: monomial, Tchebyshev, and Latt\`es maps.

\begin{defi}\label{def:classes}
Let \(X\) be a smooth projective connected complex curve. A dominant rational skew product on \(X\times\bP^1_\bC\) with respect to the first projection is a rational self-map over \(\bC\) of the form \(\Phi(x,z)=(p(x),h(x,z))\), where \(p\colon X\to X\) is a nonconstant morphism and \(h\in\bC(X)(z)\) is nonconstant in \(z\). We call \(p:X\to X\) its \emph{base map}, \(h\in\bC(X)(z)\) its \emph{fiber function}, and \(\deg_z h\) its \emph{fiber degree}. 

A \emph{fiberwise M\"obius change of coordinates over \(\bC\)} is a birational map \(H(x,z)=(x,M(x,z))\) of \(X\times\bP^1_\bC\), with \(M\in\PGL_2(\bC(X))\). The conjugate \(H\circ\Phi\circ H^{-1}\) is the skew product \((p,g)\) whose fiber function \(g\) satisfies
\[
  M(p(x),h(x,z))=g(x,M(x,z)).
\] 

A skew product \(\Phi\) of fiber degree \(d\geq 2\) is of one of the following indicated types if, up to fiberwise M\"obius conjugation over \(\bC\), it has the
corresponding form below:
\begin{enumerate}[leftmargin=*,itemsep=0pt]
\item \emph{Monomial.}
There are two subcases. The \emph{split monomial} case is \((x,z)\mapsto(p(x),c(x)z^{\pm d})\), with \(c\in\bC(X)^\times\). The \emph{non-split monomial} case is \((x,z)\mapsto(p(x),\lambda A(z)/B(z))\), where \(a\in\bC(X)^\times\) is a nonsquare, 
\(\lambda\in\bC(X)^\times\) satisfies \(a\circ p=\lambda^2a\), and \(A,B\in\bC(X)[z]\) are polynomials satisfying
\[
  (u+vt)(z+t)^d=A(z)+tB(z)\qquad\text{in }\bC(X)(t)[z]
\]
for some \(u,v\in\bC(X)\) which are not both zero and \(t\) a square root of \(a\) in an algebraic closure of \(\bC(X)\).

\item \emph{Dickson--Tchebyshev.}
\((x,z)\mapsto(p(x),c(x)\mathfrak D_d(z,a))\), where
\(a,c\in\bC(X)^\times\), and \(\mathfrak D_d\) is the Dickson polynomial of the first type (see Remark~\ref{rem:Dickson-case-remark}).

\item \emph{Isotrivial Latt\`es.}
There exist a finite cover \(\rho:Y\to X\) by a smooth projective connected curve and a morphism \(\widetilde p:Y\to Y\) such that
\(\rho\circ\widetilde p=p\circ\rho\).
There also exist a fiberwise M\"obius change of coordinates
\(H(y,z)=(y,M(y,z))\), with \(M\in\PGL_2(\bC(Y))\), and a
Latt\`es map \(h'\) over \(\bC\) such that the rational map
\(\Pi=(\rho\times\operatorname{id}_{\bP^1})\circ H^{-1}\)
makes the following diagram commutative.
\[
\begin{tikzcd}
Y\times\bP^1_\bC \arrow[r,"\widetilde p\times h'"] \arrow[d,dashed,"\Pi"']
  & Y\times\bP^1_\bC \arrow[d,dashed,"\Pi"] \\
X\times\bP^1_\bC \arrow[r,dashed,"\Phi"']
  & X\times\bP^1_\bC
\end{tikzcd}
\]
We call \(\Phi\) \emph{split} if one may take \(Y=X,\rho=\operatorname{id}_X\).

\item \emph{Non-isotrivial Latt\`es.} The base map is
the identity on $X$. Over \(\bC(X)\), there are an elliptic curve \(E\) with \(j(E)\notin\bC\), a degree-two morphism \(\pi:E\to\bP^1_{\bC(X)}\), and an affine isogeny \(A:E\to E\) such that \(\pi\circ A=h\circ\pi\).
\end{enumerate}
\end{defi}

\begin{rem}\label{rem:Dickson-case-remark}
\emph{Dickson polynomials of the first type} \(\mathfrak D_n(X,A)\in \bZ[X,A]\) are uniquely determined by the equation \(\mathfrak D_n(U+A/U,A)=U^n+(A/U)^n\). The one-variable polynomials \(T_n(X):=\mathfrak D_n(X,1)\) satisfy \(T_n(U+U^{-1})=U^n+U^{-n}\), and are called \emph{Tchebyshev polynomials}. More generally, for every commutative ring \(R\), every \(a\in R\), and every extension \(R\hookrightarrow S\) in which \(a=\alpha^2\), the image of \(\mathfrak D_n(X,a)\) in \(S[X]\) satisfies
\(\mathfrak D_n(\alpha X,a)=\alpha^n \mathfrak D_n(X,1).\) 
Thus, over a non-algebraically closed field,  Dickson polynomials may be thought of as non-split forms of Tchebyshev polynomials. See \cite{Dickson, Lidl93}. 

Note that skew products of the Dickson--Tchebyshev type also appear among Zhang's special regular polynomial maps~\cite{ZhangSpecialSkewProducts}.
\end{rem}

In the study of commuting maps, a standard hypothesis is that the maps have no common iterate, see~\cite{DinhSibonyPermutable,Eremenko,Kaufmann,Rittpermutable}; we will assume an analogous hypothesis, which is  satisfied 
when the fiber degrees of the two maps are multiplicatively independent.
\begin{mainthm}\label{mainthm:skew-product-classification}
Let \(\Phi,\Psi\) be commuting dominant rational skew products on \(X\times\bP^1_\bC\) of fiber degrees $m,n\geq 2$ respectively. Assume that no positive iterates of \(\Phi\) and \(\Psi\) have fiber functions that are equal up to postcomposition by an element of \(\PGL_2(\bC(X))\). 
Then here exist positive integers \(r,s\) such that \(\Phi^{\circ r}\) and \(\Psi^{\circ s}\) are up to a single fiberwise conjugation over \(\bC\) of the following form:
\begin{enumerate}[leftmargin=*,itemsep=0pt]
\item Either both are of split monomial type with respective exponents \(m^r,n^s\), base maps \(p,q\) and coefficients \(c_1,c_2\), satisfying
\begin{equation}\label{eq:theorem-a-coefficients}
  (c_1\circ q)c_2^{m^r}=(c_2\circ p)c_1^{n^s},
\end{equation}
or both are of non-split monomial type with the same nonsquare \(a\) in  Definition~\ref{def:classes}\textup{(1)}, base maps \(p,q\) and factors \(\lambda_1,\lambda_2\), satisfing
\[
(\lambda_1\circ q)\lambda_2=(\lambda_2\circ p)\lambda_1.
\]

\item Both are of Dickson--Tchebyshev type with the same parameter \(a\), base maps \(p,q\) and coefficients \(c_1,c_2\), satisfing 
\eqref{eq:theorem-a-coefficients} and
\[
a\circ p=c_1^2a^{m^r}, \quad a\circ q=c_2^2a^{n^s}.
\]

\item Both are of isotrivial Latt\`es type. In
Definition~\ref{def:classes}\textup{(3)} one may take the same Galois cover \(\rho:Y\to X\) of degree at most \(12\) and the same fiberwise M\"obius conjugation over \(Y\) for both of them. The induced Latt\`es maps commute and correspond to the same quotient of a complex elliptic curve.

\item Both are of non-isotrivial Latt\`es type. In
Definition~\ref{def:classes}\textup{(4)} one may take the same elliptic curve \(E\) and the same morphism \(\pi\) for both maps.
\end{enumerate}
\end{mainthm}

\subsection{Twisted rational maps}
We will prove Theorem~\ref{mainthm:skew-product-classification} using the twisted rational maps. A \emph{twisted rational map} over a field $\bK$ is a pair \((f,\sigma)\), where \(f\in\bK(z)\) and \(\sigma\in \Aut(\bK)\). It acts on \(\bP^1_{\bK}\) via the composed map \(f\circ \sigma\). This terminology was introduced in our previous work~\cite{NieZhao}. 
We will explain in \S\ref{subsec:skew-products-twisted-convention} that a two-dimensional rational skew product over \(\bC\) may be regarded as a twisted rational map over the algebraic closure \(\overline{\bC(x)}\) of the function field $\bC(x)$. A primitive form of this point of view played a key role in the second author's classification of commuting invertible skew products~\cite{ZhaoCentralizer}. The dynamics of twisted rational maps were studied in \cite{Birkett,NieZhao,DFR,AbboudXie}. Although the present paper is logically independent of these aforementioned works, it shares the same guiding philosophy of using twisted rational maps to understand the holomorphic dynamics of skew products.

The main ingredient for Theorem~\ref{mainthm:skew-product-classification} is the following classification theorem of independent interest for commuting twisted rational maps. We use the following notation and terminology. For $\phi\in \bK(z)$ and $\sigma\in \Aut( \bK)$, let  $\phi^\sigma$ denote the rational map in $\bK (z)$ obtained by applying $\sigma$ to the coefficients of $\phi$ (see Section~\ref{sec:functoriality} for a formal treatment).

\begin{mainthm}\label{mainthm:main-twisted-classification}
Let \(F=(f,\sigma)\) and \(G=(g,\tau)\) be commuting twisted rational
maps over an algebraically closed field \(\overline{\bK}\) of
characteristic zero, with \(m=\deg f>1\) and \(n=\deg g>1\).
Then at least one of the following holds.
\begin{enumerate}
\item There exist \(M\in\PGL_2(\overline{\bK})\),
\(c_f,c_g\in\overline{\bK}^{\times}\), and \(\epsilon,\delta\in\{\pm1\}\)
such that
\begin{equation}\label{eq:theorem-b-power-forms}
M\circ f\circ(M^\sigma)^{-1}=c_fz^{\epsilon m},
\quad
M\circ g\circ(M^\tau)^{-1}=c_gz^{\delta n}, \quad c_f(\sigma(c_g))^{\epsilon m}=c_g(\tau(c_f))^{\delta n}.
\end{equation}

\item There exist \(M\in\PGL_2(\overline{\bK})\) and
\(\epsilon,\delta\in\{\pm1\}\) such that
\begin{equation}\label{eq:theorem-b-tchebyshev-forms}
M\circ f\circ(M^\sigma)^{-1}=\epsilon T_m,
  \quad
M\circ g\circ(M^\tau)^{-1}=\delta T_n, \quad
\epsilon\delta^m=\delta\epsilon^n,
\end{equation}
where \(T_d\in\bZ[z]\) is the Tchebyshev polynomial.
\item \(F\) and \(G\) form a \emph{commuting twisted Latt\`es pair}, i.e.\ they satisfy the conditions of Proposition~\ref{prop:euclidean-twisted-pairs}.  

\item There exist positive integers \(r,s\), bounded in terms of \(m,n\) alone, and a degree-one twisted rational map \(H\) over \(\overline{\bK}\)
commuting with both \(F\) and \(G\) such that \(F^r=H\circ G^s\). 
If moreover \(\sigma^r\tau^{-s}\) has finite order, then there exists a positive integer \(j\) such that \(F^{rj}=G^{sj}\).
\end{enumerate}
In particular, if \(m\) and \(n\) are multiplicatively independent, then one of the first three alternatives holds.
\end{mainthm}

The first three alternatives in Theorem \ref{mainthm:main-twisted-classification} parallel the trichotomy in Ritt's classical theorem~\cite{Rittpermutable} for commuting rational maps. The twisted Latt\`es case, however, is more subtle than the classical one. A classical Latt\`es map is associated with  a single elliptic curve, whereas a twisted Latt\`es map in our sense may involve two Galois-conjugate but non-isomorphic elliptic curves; see \S\ref{subsec:twisted-lattes-pairs} for the precise structure.

\begin{rem}\label{rem:MNS-remark}
Suppose that \(f\) is a polynomial and that \(F\) is not affinely conjugate to any of the monomial or Tchebyshev forms in Theorem~\ref{mainthm:main-twisted-classification}\textup{(1)--(2)}. Then conclusion~\textup{(4)} can also be deduced from the description of skew-invariant curves by Medvedev--Nguyen--Scanlon~\cite[Thm.~1.3]{MedvedevNguyenScanlon}. 
\end{rem}

\subsection{Plan}
The starting point of the proof of Theorem~\ref{mainthm:main-twisted-classification} is Pakovich's work~\cite{PakovichSemiconjugate}. As in Ritt's original approach~\cite{Rittpermutable}, our method is to study orbifold structures naturally associated with rational maps. Once Theorem~\ref{mainthm:main-twisted-classification} has been established, we carry out an extension and descent analysis over  \(\overline{\bC(x)}\) in order to deduce Theorem~\ref{mainthm:skew-product-classification}. In particular, we prove that ``genuinely twisted'' Latt\`es maps do not arise from skew products. 
The structure of the paper is as follows.

\smallskip
In \S\ref{sec:examples}, we provide examples illustrating Theorem \ref{mainthm:skew-product-classification}.  

In \S\ref{sec:functoriality}, we develop the scheme-theoretic formalism needed to discuss Galois twists of varieties and morphisms. This formalism can be avoided when working only with \(\bP^1\) and rational functions on it, because \(\bP^1\) admits a canonical model over \(\bZ\). In the present paper, however, elliptic curves and their Galois twists also appear, and the formalism developed is needed to make the arguments precise. Theoretically there is nothing new in this formalism, but we think that a clear basic exposition could have independent interest because of lack of appropriate references. 

In \S\ref{sec:classification}, we collect some elementary properties of twisted rational maps and then introduce Pakovich's notions of minimal and good squares. 

In \S\ref{sec:parabolic-orbifolds}, we prepare technical lemmas on orbifolds and maps between orbifolds needed for the proofs of the main theorems.

In \S~\ref{sec:proof-thmB} we prove Theorem~\ref{mainthm:main-twisted-classification}. 

Sections~\ref{sec:commuting-skew-products} and \ref{sec:proof-thmA} are, historically, the starting point of this work: the other sections grew out of our attempt to carry out rigorously its outline. 
In \S~\ref{subsec:skew-products-twisted-convention} we establish the dictionary between skew products and twisted rational maps, and explain the passage from \(\bC(x)\) to the Puiseux series field, or to \(\overline{\bC(x)}\).  
We treat the alternatives of Theorem~\ref{mainthm:skew-product-classification} in the other subsections. In particular, in \S~\ref{subsec:lattes-skew-products-isotriviality},\ref{subsec:Lattes-descent}, \ref{subsec:geometrically-lattes-over-function-field}, we deal with the hardest case of twisted Latt\`es maps, based on a finiteness theorem of Griffon--Pazuki about elliptic curves over function fields. 

We finish the proof of Theorem~\ref{mainthm:skew-product-classification} in \S~\ref{sec:proof-thmA} by assembling all ingredients established in previous sections.

\subsection*{Acknowledgement and AI usage} 
The authors would like to thank Virgile Tapiero for discussions on skew products, Lucas Kaufmann for explaining \cite{Kaufmann}, Yugang Zhang for discussions on commuting maps, Serge Cantat, Charles Favre for literature suggestions. We are also grateful to Mikhail Lyubich who mentored us both during our postdoctoral years. 

The second author acknowledges partial support from the French National Research Agency under the projects GAG (ANR-24-CE40-3526-01) and DynAtrois (ANR-24-CE40-1163). 

This work was initiated when both authors were Milnor Lecturers at Institute for Mathematical Sciences at Stony Brook University in 2022. In the years that followed, there were long interruptions in our work. Working with AI tools gave us fresh impetus to return to the project and finish the paper. The strategy and most steps were known to the authors when the fiberwise degrees of the skew products are coprime. LLM was used for LaTex editing and proof revising throughout the paper. The sections involving mathematical materials first found or proved by LLM are listed below. All AI generated materials are verified and rewritten by the authors. 
\begin{xltabular}{\textwidth}{|r|>{\raggedright\arraybackslash}X|}
\hline
  \S~\ref{sec:examples}  & All examples are AI generated. \\
\hline
  \S~\ref{subsec:parabolic-orbifolds-and-image-fields} & AI first completed our old approach. Then AI suggested a replacement approach with shorter proofs and stronger conclusions. In particular, a preliminary version of Proposition~\ref{prop:bounded-index-of-image-fields} is suggested by AI, and it simplifies substantially the old approach where we needed to study explicitly spherical orbifolds. \\
\hline
\S~\ref{subsec:coverings-elliptic} & AI made generalizations.\\
\hline
\S~\ref{sec:proof-thmB} & AI simplified substantially our old proof. \\
\hline
\S~\ref{subsec:skew-products-twisted-convention}   & AI filled in some technical details. \\
\hline
\S~\ref{subsec:geometrically-lattes-over-function-field}   & AI corrected some mistakes, generalized the conclusion. \\
\hline
\S~\ref{sec:proof-thmA} & AI filled in some technical details. \\
\hline
\end{xltabular}

\section{Examples of commuting skew products}\label{sec:examples}
The aim of this section is to illustrate the alternatives in Theorem \ref{mainthm:skew-product-classification} through examples.

\subsection{Split Monomial}

Let
\[
\Phi(x,z):=(x^2,z^2/x),\qquad \Psi(x,z):=(x^3,xz^3).
\] 
Then $\Phi$ and $\Psi$ commute. This is an example of the split monomial case with $r=s=1$,   $p(x)=x^2$, $q(x)=x^3$, $c_f(x)=1/x$ and $c_g(x)=x$. We have 
\[c_g(p(x))c_f(x)^3=c_f(q(x))c_g(x)^2=1/x.\] 
Observe that there is no conjugation, via fiberwise M\"obius change of coordinates defined over $\bC(x)$, transforming  both second coordinates of $\Phi$ and $\Psi$ independent of $x$.

\subsection{Non-split Monomial}
Consider
\begin{align*}
& a:=x^2-1\in \bC(x)^\times\setminus(\bC(x)^\times)^2,\quad \alpha^2=a, \quad \alpha\in\bC(x,\sqrt{a})\setminus\bC(x), 
\\
& p:=8x^4-8x^2+1, \qquad q:=16x^5-20x^3+5x,
\\
& \lambda:=8x^3-4x, \qquad \mu:=16x^4-12x^2+1,
\\
& N_\Phi:=x^2-2xz+z^2+2z-1, \quad D_\Phi:=x^2-2xz+z^2-2z-1,
\\
& N_\Psi:=(x-z)^3-x^2-x-3z^2+3z+1, \quad  D_\Psi:=(x-z)^3+x^2-x+3z^2+3z-1.
\end{align*}
Then \(a\circ p=\lambda^2a, a\circ q=\mu^2a, (\lambda\circ q)\mu=(\mu\circ p)\lambda\), and the skew products 
$$
\Phi(x,z):=\left(p,-\frac{(x+1)\lambda N_\Phi}{D_\Phi}\right),\quad
\Psi(x,z):=\left(q,-\frac{(x+1)\mu N_\Psi}{D_\Psi}\right)
$$
commute and have fiberwise degrees \(2\) and \(3\). They are of non-split monomial type, and are not simultaneously conjugate, via any fiberwise M\"obius conjugation defined over $\bC(x)$,  to a non-split monomial pair with both second coordinate independent of $x$.

\subsection{Dickson--Tchebyshev}

The following two skew products of Dickson--Tchebyshev type commute:
\begin{align*}
  \Phi(x,z)&=\left(x^4,x\mathfrak D_2(z,x)\right)
            =\left(x^4,xz^2-2x^2\right),\\
  \Psi(x,z)&=\left(x^5,x\mathfrak D_3(z,x)\right)
            =\left(x^5,xz^3-3x^2z\right)
\end{align*}
As \(x\notin\bC(x)^{*2}\), they are not simultaneously conjugate, via any fiberwise M\"obius conjugation defined over $\bC(x)$, to a pair whose fiber functions are both independent of $x$. Furthermore,  $xz^2-2x^2$ and $xz^3-3x^2z$ are not conjugate to Tchebyshev polynomials in \(z\) over \(\bC(x)\), although they are conjugate to Tchebyshev polynomials over \(\bC(\sqrt{x})\).

\subsection{Non-split isotrivial Latt\`es}

Consider the elliptic curve $E_0$ over \(\bC\) defined by \(V^2=U^3-U\). 
For each integer \(n\geq2\), let \(L_n\in\bC(z)\) be the classical Latt\`es map induced by multiplication by \(n\) on \(E_0\). In particular, 
\[ 
L_2(z)=\frac{(z^2+1)^2}{4z(z^2-1)}, \quad 
L_3(z)=z-\frac{8(z^3-z)(z^6-5z^4-5z^2+1)}{(3z^4-6z^2-1)^2}.
\]
We have \(L_2\circ L_3=L_3\circ L_2\). 
Consider 
\begin{align*}
& M_x(z):=\sqrt{x}z, \quad M_x\in\PGL_2(\bC(\sqrt x)), 
\\
& f_x(z):=M_x^{-1}\circ L_2\circ M_x(z)=\frac{(xz^2+1)^2}{4xz(xz^2-1)},
\\
& g_x(z):=M_x^{-1}\circ L_3\circ M_x(z)=z-\frac{8(xz^3-z)(x^3z^6-5x^2z^4-5xz^2+1)}{(3x^2z^4-6xz^2-1)^2},
\\ 
& \Phi(x,z):=\bigl(x,f_x(z)\bigr), \qquad \Psi(x,z):=\bigl(x,g_x(z)\bigr).
\end{align*}
Then the skew products $\Phi,\Psi$ are of isotrivial Lattès type and commute. However they are not of split type over $\bC(x)$. 

\subsection{Non-isotrivial Latt\`es}

Denote \(F=\bC(x)\) and let \(E\) be the Legendre elliptic curve over \(F\) with affine equation \(V^2=U(U-1)(U-x)\) and origin at infinity. Let \(\pi:E\to\bP^1_F\) be the degree-two morphism given by \(\pi(U,V)=[U:1]\) on the affine chart of \(E\). For \(n=3,5\), multiplication by \(n\) on \(E\) commutes with the involution \((U,V)\mapsto(U,-V)\), thus induces a rational map \(f_n(x,z)\in F(z)\) satisfying \(\pi\circ[n]=f_n\circ\pi\).

The skew products
\[
  \Phi(x,z)=(x,f_3(x,z)),\qquad \Psi(x,z)=(x,f_5(x,z))
\]
commute since \([3]\circ[5]=[5]\circ[3]=[15]\), and have fiber degrees \(9\) and \(25\), respectively. Since \(j(E)=256(1-x+x^2)^3/(x^2(1-x)^2)\notin\bC\), both skew products are of non-isotrivial Latt\`es type.

\section{Functoriality of twists}\label{sec:functoriality}

In this section, we establish the scheme-theoretic formalism of twists. Throughout this section, $k$ denotes an arbitrary field.

\subsection{Twisting schemes by field embeddings}\label{subsec:field-twist-functor}
Let \(\eta:k\hookrightarrow k\) be a field embedding. We denote the morphism of schemes induced by \(\eta\) by
\[
  s_\eta:\Spec k\longrightarrow \Spec k.
\]
For field embeddings \(\xi,\eta:k\hookrightarrow k\), denoting \(\xi\eta:=\xi\circ\eta\), we have
\[
  s_{\xi\eta}=s_\eta\circ s_\xi .
\]

Let \(X\) be a \(k\)-scheme with structure morphism
\(p_X:X\to\Spec k\).  The \(\eta\)-twist of \(X\) is the \(k\)-scheme
\(X^\eta\) defined by the following base change over $\bZ$:
\[
\begin{tikzcd}
  X^\eta \arrow[r,"b_X^\eta"] \arrow[d,"p_{X^\eta}"']
    & X \arrow[d,"p_X"]\\
  \Spec k \arrow[r,"s_\eta"']
    & \Spec k .
\end{tikzcd}
\]

We shall use the following form of the universal property of the fiber product construction of $X^\eta$.  If \(T\) is a \(k\)-scheme with structure morphism \(p_T:T\to\operatorname{Spec}k\), then composition with \(b_X^\eta\) gives a bijection between \(k\)-morphisms \(T\to X^\eta\) and $\bZ$-morphisms \(v:T\to X\) satisfying
\begin{equation*}\label{eq:functoriality-formula-1}
 p_X\circ v=s_\eta\circ p_T .
\end{equation*}
Indeed, a \(k\)-morphism \(u:T\to X^\eta\) gives
\(v=b_X^\eta\circ u\), and the above equality  follows from the defining square. Conversely, such a morphism \(v\), together with \(p_T:T\to\operatorname{Spec}k\), determines a unique $\bZ$-morphism \(u:T\to X^\eta\) by the fiber-product universal property, and the equality \(p_{X^\eta}\circ u=p_T\) makes \(u\) a \(k\)-morphism.

Let \(f:X\to Y\) be a \(k\)-morphism.  The morphism
\(f\circ b_X^\eta:X^\eta\to Y\) satisfies
\[
  p_Y\circ f\circ b_X^\eta
  =
  p_X\circ b_X^\eta
  =
  s_\eta\circ p_{X^\eta}.
\]
By the preceding \(k\)-scheme form of the universal property, there is a unique
\(k\)-morphism
\[
  f^\eta_{\mathrm{raw}}:X^\eta\to Y^\eta
\]
such that
\begin{equation}\label{eq:defining-equation-raw-twist}
  b_Y^\eta\circ f^\eta_{\operatorname{raw}}=f\circ b_X^\eta.
\end{equation}
Equivalently, it is the unique morphism of schemes satisfying
\[
  p_{Y^\eta}\circ f^\eta_{\operatorname{raw}}=p_{X^\eta},
  \qquad
  b_Y^\eta\circ f^\eta_{\operatorname{raw}}=f\circ b_X^\eta .
\]
We call \(f^\eta_{\operatorname{raw}}\) the \emph{raw twist} of \(f\).

\begin{lem}\label{lem:raw-twist-functoriality}
Fix a field embedding \(\eta:k\hookrightarrow k\). Then the assignment
\[
  X\longmapsto X^\eta,\qquad
  f\longmapsto f^\eta_{\operatorname{raw}}
\]
is a functor from the category of \(k\)-schemes to itself.
\end{lem}

\begin{proof}
For \(f=\operatorname{id}_X\), the morphisms
\((\operatorname{id}_X)^\eta_{\operatorname{raw}}\) and
\(\operatorname{id}_{X^\eta}\) are \(k\)-morphisms \(X^\eta\to X^\eta\). Moreover, their compositions with \(b_X^\eta: X^\eta\to X\) are both equal to \(b_X^\eta\). By the
\(k\)-scheme form of the universal property above, they are equal.

Now let \(X\xrightarrow{f}Y\xrightarrow{g}Z\) be \(k\)-morphisms. Then 
\((g\circ f)^\eta_{\operatorname{raw}}\) and
\(g^\eta_{\operatorname{raw}}\circ f^\eta_{\operatorname{raw}}\) are
\(k\)-morphisms \(X^\eta\to Z^\eta\).  Their compositions with
\(b_Z^\eta:Z^\eta\to Z\) are both equal to \(g\circ f\circ b_X^\eta\).  Again by the
\(k\)-scheme form of the universal property, they are equal.
\end{proof}

For field embeddings \(\xi,\eta:k\hookrightarrow k\), we now define a canonical
\(k\)-morphism
\[
  \theta_{\xi,\eta,X}:(X^\eta)^\xi\to X^{\xi\eta}.
\]
Let \(b_{X^\eta}^\xi:(X^\eta)^\xi\to X^\eta\) be the natural map defining the
\(\xi\)-twist of \(X^\eta\).  The morphism
\(b_X^\eta\circ b_{X^\eta}^\xi:(X^\eta)^\xi\to X\) satisfies
\[
  p_X\circ b_X^\eta\circ b_{X^\eta}^\xi
  =
  s_\eta\circ p_{X^\eta}\circ b_{X^\eta}^\xi
  =
  s_\eta\circ s_\xi\circ p_{(X^\eta)^\xi}
  =
  s_{\xi\eta}\circ p_{(X^\eta)^\xi}.
\]
Therefore the \(k\)-scheme form of the universal property for
\(X^{\xi\eta}\) gives a unique \(k\)-morphism
\(\theta_{\xi,\eta,X}:(X^\eta)^\xi\to X^{\xi\eta}\) such that
\begin{equation}\label{eq:defining-equation-composition-natural}
b_X^{\xi\eta}\circ\theta_{\xi,\eta,X}
  =
b_X^\eta\circ b_{X^\eta}^\xi .
\end{equation}
Equivalently, this morphism is characterized by the two identities
\[
  p_{X^{\xi\eta}}\circ\theta_{\xi,\eta,X}=p_{(X^\eta)^\xi},
  \qquad
  b_X^{\xi\eta}\circ\theta_{\xi,\eta,X}
  =
  b_X^\eta\circ b_{X^\eta}^\xi .
\]

\begin{lem}\label{lem:theta-isomorphism}
The morphism \(\theta_{\xi,\eta,X}\) is an isomorphism of $k$-schemes.
\end{lem}

\begin{proof}
Let \(T\) be a \(k\)-scheme with structure morphism
\(p_T:T\to\operatorname{Spec}k\).  By the \(k\)-scheme form of the universal
property, a \(k\)-morphism \(T\to (X^\eta)^\xi\) is equivalent to a scheme
morphism \(w:T\to X^\eta\) satisfying
\(p_{X^\eta}\circ w=s_\xi\circ p_T\).  By applying the
same universal property to \(X^\eta\), such a \(w\) is equivalent to a scheme morphism
\(v:T\to X\) satisfying
\[
  p_X\circ v
  =
  s_\eta\circ p_{X^\eta}\circ w
  =
  s_\eta\circ s_\xi\circ p_T
  =
  s_{\xi\eta}\circ p_T .
\]
The last condition is precisely the one that, by the universal
property of \(X^{\xi\eta}\), characterizes a \(k\)-morphism
\(T\to X^{\xi\eta}\).  Thus \((X^\eta)^\xi\) and \(X^{\xi\eta}\) represent the
same functor on the category of \(k\)-schemes.  The morphism \(\theta_{\xi,\eta,X}\) is induced by this  identification, and therefore it is an isomorphism.
\end{proof}

\begin{lem}\label{lem:theta-naturality}
The isomorphism \(\theta_{\xi,\eta,X}\) is natural in \(X\).  Equivalently, for
every \(k\)-morphism \(f:X\to Y\),
\[
  \theta_{\xi,\eta,Y}\circ
  (f^\eta_{\operatorname{raw}})^\xi_{\operatorname{raw}}
  =
  f^{\xi\eta}_{\operatorname{raw}}\circ
  \theta_{\xi,\eta,X}.
\]
\end{lem}

\begin{proof}
Both sides are \(k\)-morphisms \((X^\eta)^\xi\to Y^{\xi\eta}\).  By the
\(k\)-scheme form of the universal property for \(Y^{\xi\eta}\), it suffices to
compare their compositions with \(b_Y^{\xi\eta}:Y^{\xi\eta}\to Y\).  For the
left-hand side, this composition is
\[
  b_Y^\eta\circ b_{Y^\eta}^\xi\circ
  (f^\eta_{\operatorname{raw}})^\xi_{\operatorname{raw}}
  =
  b_Y^\eta\circ f^\eta_{\operatorname{raw}}\circ b_{X^\eta}^\xi
  =
  f\circ b_X^\eta\circ b_{X^\eta}^\xi .
\]
For the right-hand side, it is
\[
  f\circ b_X^{\xi\eta}\circ\theta_{\xi,\eta,X}
  =
  f\circ b_X^\eta\circ b_{X^\eta}^\xi .
\]
The two morphisms are therefore equal.
\end{proof}

Let \(T_\eta:\operatorname{Sch}/k\to\operatorname{Sch}/k\) denote the twisting
functor \(X\mapsto X^\eta\).  Let
\[
  \epsilon_X:X^{\operatorname{id}}\xrightarrow{\sim}X
\]
be the canonical isomorphism obtained from the defining Cartesian square for
the identity automorphism of \(k\).

\begin{prop}\label{prop:twist-equivalence}
Assume that \(\eta\in\Aut(k)\). 
The functor \(T_\eta\) is an equivalence of categories.  More precisely,
\(T_{\eta^{-1}}\) is a quasi-inverse of \(T_\eta\), with natural isomorphisms
\[
  T_{\eta^{-1}}\circ T_\eta\simeq \operatorname{id}_{\operatorname{Sch}/k},
  \qquad
  T_\eta\circ T_{\eta^{-1}}\simeq \operatorname{id}_{\operatorname{Sch}/k}.
\]
\end{prop}

\begin{proof}
For a \(k\)-scheme \(X\), the first natural isomorphism is
\[
  (X^\eta)^{\eta^{-1}}
  \xrightarrow{\ \theta_{\eta^{-1},\eta,X}\ }
  X^{\operatorname{id}}
  \xrightarrow{\ \epsilon_X\ }
  X.
\]
The second isomorphism is
\[
  (X^{\eta^{-1}})^\eta
  \xrightarrow{\ \theta_{\eta,\eta^{-1},X}\ }
  X^{\operatorname{id}}
  \xrightarrow{\ \epsilon_X\ }
  X.
\]
These isomorphisms are natural in \(X\) by
Lemma~\ref{lem:theta-naturality}.  Hence \(T_{\eta^{-1}}\) is a quasi-inverse
of \(T_\eta\).
\end{proof}

\begin{prop}\label{prop:twist-hom-natural-isomorphism}
Assume that \(\eta\in\Aut(k)\). 
There is a natural isomorphism of bifunctors
\[
  \operatorname{Hom}_k(T_\eta(-),-)
  \simeq
  \operatorname{Hom}_k(-,T_{\eta^{-1}}(-))
\]
from \((\operatorname{Sch}/k)^{\operatorname{op}}\times(\operatorname{Sch}/k)\) to \(\operatorname{Set}\).  Equivalently, for \(k\)-schemes \(X\) and \(Z\),
there is a bijection
\[
  \operatorname{Hom}_k(X^\eta,Z)
  \simeq
  \operatorname{Hom}_k(X,Z^{\eta^{-1}})
\]
which is natural in both \(X\) and \(Z\).
\end{prop}

\begin{proof}
This is the Hom-isomorphism associated with the equivalence in
Proposition~\ref{prop:twist-equivalence}.  Explicitly, a \(k\)-morphism
\(u:X^\eta\to Z\) is sent to the composite
\[
  X
  \xrightarrow{\ \epsilon_X^{-1}\ }
  X^{\operatorname{id}}
  \xrightarrow{\ \theta_{\eta^{-1},\eta,X}^{-1}\ }
  (X^\eta)^{\eta^{-1}}
  \xrightarrow{\ u^{\eta^{-1}}_{\operatorname{raw}}\ }
  Z^{\eta^{-1}}.
\]
Conversely, a \(k\)-morphism \(v:X\to Z^{\eta^{-1}}\) is sent to
\[
  X^\eta
  \xrightarrow{\ v^\eta_{\operatorname{raw}}\ }
  (Z^{\eta^{-1}})^\eta
  \xrightarrow{\ \theta_{\eta,\eta^{-1},Z}\ }
  Z^{\operatorname{id}}
  \xrightarrow{\ \epsilon_Z\ }
  Z.
\]
By the functoriality of raw twists (Lemma~\ref{lem:raw-twist-functoriality}) and
the naturality of \(\theta\) (Lemma~\ref{lem:theta-naturality}), these two assignments are mutually inverse  and  natural in both variables.
\end{proof}

\begin{rem}
Suppose a $k$-variety \(X\subset\mathbb A^r_k\) is defined by equations
$$f_\alpha(x_1,\dots,
x_r)=0,$$
where \(f_\alpha\in k[x_1,\dots,x_r]\). Then 
\(X^\eta\subset\mathbb A^r_k\) is defined by
$$f_\alpha^\eta(x_1,\dots,x_r)=0,$$ 
where \(f_\alpha^\eta\) is obtained from $f_\alpha$ by applying $\eta$ to each of its coefficients
\end{rem}

\subsection{Scalar extension and normalized twist}\label{subsec:standard-P1-twist}
In this subsection, let \(R\) be a subring of \(k\).  Let \(X\) be a \(R\)-scheme. For any ring \(S\) such that \(R\subset S\subset k\), we denote
$$X_S:=X\times_{\Spec R}\Spec S,$$
denote by \(\rho_S:X_S\to X_R\) the projection, and by \(p_S:\Spec S\to \Spec R\) the structure morphism.

\begin{lem}\label{lem:standard-X-normalized-twist}
For every field embedding \(\eta:k\hookrightarrow k\) fixing \(R\) pointwise, there is a canonical \(k\)-isomorphism
\[
  c_X^\eta:(X_k)^\eta\xrightarrow{\sim}X_k
\]
characterized by 
$\rho_k\circ c_X^\eta=\rho_k\circ b_{X_k}^\eta$.
Moreover, for all field embeddings \(\xi,\eta:k\hookrightarrow k\) fixing \(R\) pointwise, 
\[
  c_X^\xi\circ(c_X^\eta)^\xi_{\operatorname{raw}}
  =
  c_X^{\xi\eta}\circ\theta_{\xi,\eta,X_k}
\]
as \(k\)-morphisms \(((X_k)^\eta)^\xi\to X_k\).
\end{lem}

\begin{proof}

Let \(T\) be a \(k\)-scheme with structure morphism
\(p_T:T\to\operatorname{Spec}k\). The universal property of the twist gives
\[
  \Hom_k(T,(X_k)^\eta)
  \simeq
  \{\,v\in\Hom_{R}(T,X_k):
       p_{X_k}\circ v=s_\eta\circ p_T\,\}.
\]
Since \(X_k=X_{R}\times_{\Spec R}\Spec k\), projection to the first factor induces a bijection
\[
  \{\,v\in\Hom_{R}(T,X_k):
       p_{X_k}\circ v=s_\eta\circ p_T\,\}
  \xrightarrow{\sim}
  \Hom_{R}(T,X_{R}).
\]
Its inverse sends  a morphism \(\bar v:T\to X_{R}\) to the unique morphism \(v:T\to X_k\) whose projections are \(\bar v\) and \(s_\eta\circ p_T\).  Compatibility over \(\Spec R\) follows from \(p_k\circ s_\eta=p_k\), where \(p_k:\Spec k\to\Spec R\).

Similarly,
\[
  \Hom_k(T,X_k)
  =
  \{\,v_0\in\Hom_{R}(T,X_k):
       p_{X_k}\circ v_0=p_T\,\}
  \xrightarrow{\sim}
  \Hom_{R}(T,X_{R}),
\]
again via projection to the first factor. Therefore we obtain a natural
bijection
\[
  \Hom_k(T,(X_k)^\eta)
  \xrightarrow{\sim}
  \Hom_k(T,X_k).
\]

By the Yoneda Lemma (see \cite[Chapter III.2]{maclane1998}), this natural bijection is represented by a unique \(k\)-isomorphism \(c_X^\eta:(X_k)^\eta\to X_k\).  The construction shows that
\[
  \rho_k\circ c_X^\eta=\rho_k\circ b_{X_k}^\eta .
\]

Now consider the two \(k\)-morphisms
\[
  c_X^\xi\circ (c_X^\eta)^\xi_{\operatorname{raw}},
  \qquad
  c_X^{\xi\eta}\circ\theta_{\xi,\eta,X_k}
\]
from \(((X_k)^\eta)^\xi\) to \(X_k\). Since \(X_k=X_{R}\times_{\Spec R}\Spec k\), via the \(X_{R}\)-projection, a \(k\)-morphism is determined by its composition with  $\rho_k$. It therefore suffices to compare the compositions of these two morphisms with \(\rho_k\).  For the first morphism, we have 
\begin{equation*}
  \rho_k\circ c_X^\xi\circ(c_X^\eta)^\xi_{\operatorname{raw}}
  =
  \rho_k\circ b_{X_k}^\xi\circ(c_X^\eta)^\xi_{\operatorname{raw}}
  =
  \rho_k\circ c_X^\eta\circ b_{(X_k)^\eta}^\xi
=
  \rho_k\circ b_{X_k}^\eta\circ b_{(X_k)^\eta}^\xi,
\end{equation*}
where the first and third equalities follow from the defining property of \(c_X^\xi\) and \(c_X^\eta\), respectively, and the second equality is the defining identity \eqref{eq:defining-equation-raw-twist} of the raw twist of \(c_X^\eta\). For the second morphism, 
\begin{equation*}
  \rho_k\circ c_X^{\xi\eta}\circ\theta_{\xi,\eta,X_k}
  =
  \rho_k\circ b_{X_k}^{\xi\eta}\circ\theta_{\xi,\eta,X_k}
  =
  \rho_k\circ b_{X_k}^\eta\circ b_{(X_k)^\eta}^\xi,
\end{equation*}
where the second equality is the defining identity \eqref{eq:defining-equation-composition-natural} for \(\theta_{\xi,\eta,X_k}\). Thus the two morphisms have the same composition with $\rho_k$, and hence are equal.
\end{proof}

We leave the verification of the following tautology to the reader.
\begin{lem}\label{lem:galois-descent-normalized-twist}
Let \(K/L\) be a finite Galois extension with Galois group \(G\). Let
\(X,Y\) be \(L\)-schemes, and let \(u:X_K\to Y_K\) be a \(K\)-morphism.
For \(\sigma\in G\), let
\[
  c_X^\sigma:(X_K)^\sigma\to X_K,
  \qquad
  c_Y^\sigma:(Y_K)^\sigma\to Y_K
\]
be the canonical isomorphisms of Lemma~\ref{lem:standard-X-normalized-twist} with \(R=L\) and \(k=K\). Then \(u\) is the base change of an
\(L\)-morphism \(X\to Y\) if and only if
\begin{equation*}
  c_Y^\sigma\circ u^\sigma_{\operatorname{raw}}
  =
  u\circ c_X^\sigma
\end{equation*}
for every \(\sigma\in G\).
\end{lem}

Let $Y$ be a $k$-scheme, and let \(h:Y\to X_k\) be a \(k\)-morphism.
For a field embedding \(\eta:k\hookrightarrow k\) fixing \(R\) pointwise, define the \emph{target-normalized twist} of $h$ by
\[
  h^\eta:=c_{X}^\eta\circ h^\eta_{\operatorname{raw}}:Y^\eta\to X_k .
\]
If \(F:X_k\to X_k\) is a self-morphism, define its \emph{normalized twist} by
\[
  F^\eta
  :=
  c_{X}^\eta\circ F^\eta_{\operatorname{raw}}\circ (c_{X}^\eta)^{-1}
  :
  X_k\to X_k .
\]

\begin{rem}\label{rem:normalized-twist-P1}
The projective line $\bP^1$ is defined over $\bZ$:
\[
  \bP^1_k=\bP^1_{\mathbb Z}\times_{\Spec\mathbb Z}\Spec k,\quad  \bP^1_{\mathbb Z}=\operatorname{Proj}\bZ[X_0,X_1],\quad \bP^1_{k}=\operatorname{Proj}k[X_0,X_1].
\]
Let \(R\) be the prime subring of \(k\). Every field embedding
\(\eta:k\hookrightarrow k\) fixes \(R\) pointwise, so applying Lemma~\ref{lem:standard-X-normalized-twist} to \(X=\bP^1_R\) we have the canonical \(k\)-isomorphism
\(c_{\bP^1}^\eta:(\bP^1_k)^\eta\xrightarrow{\sim}\bP^1_k\).
If a \(k\)-morphism \(F:\bP^1_k\to\bP^1_k\) is represented by \([F_0:F_1]\), where \(F_0,F_1\in k[X_0,X_1]\) are homogeneous polynomials of the same degree, then \(F^\eta=[F_0^\eta:F_1^\eta]\), where \(F_0^\eta,F_1^\eta\) are obtained from \(F_0,F_1\) by applying \(\eta\) to their coefficients, respectively. For \(\eta\in\Aut(k)\) this agrees with the coefficient-wise definition in \S\ref{sec:intro}.
\end{rem}

\begin{lem}\label{lem:normalized-twist-identities}
Let $Y$ be a $k$-scheme, let \(h:Y\to X_k\) be a \(k\)-morphism, and let \(F,G:X_k\to X_k\) be \(k\)-self-morphisms. For all field embeddings \(\xi,\eta:k\hookrightarrow k\) fixing \(R\) pointwise, one has
\[
  (h^\eta)^\xi=h^{\xi\eta}\circ\theta_{\xi,\eta,Y},
  \qquad
  (F\circ h)^\eta=F^\eta\circ h^\eta,
\]
as morphisms \((Y^\eta)^\xi\to X_k\) and
\(Y^\eta\to X_k\), respectively. Here the twists of \(h\), \(h^\eta\), and \(F\circ h\) are target-normalized. Moreover,
\[
  (F^\eta)^\xi=F^{\xi\eta},
  \qquad
  (F\circ G)^\eta=F^\eta\circ G^\eta
\]
as self-morphisms of \(X_k\).
\end{lem}

\begin{proof}
By Lemmas~\ref{lem:raw-twist-functoriality}, ~\ref{lem:theta-naturality},
and ~\ref{lem:standard-X-normalized-twist},
\begin{align*}
  (h^\eta)^\xi & = (c_X^\eta\circ h^\eta_{\operatorname{raw}})^\xi=c_X^\xi\circ (c_X^\eta\circ h^\eta_{\operatorname{raw}})^\xi_{\operatorname{raw}}
  =
  c_X^\xi\circ(c_X^\eta)^\xi_{\operatorname{raw}}
  \circ(h^\eta_{\operatorname{raw}})^\xi_{\operatorname{raw}} \\
  & =
  c_X^{\xi\eta}\circ\theta_{\xi,\eta,X_k}
  \circ(h^\eta_{\operatorname{raw}})^\xi_{\operatorname{raw}}
  =
  c_X^{\xi\eta}\circ h^{\xi\eta}_{\operatorname{raw}}
  \circ\theta_{\xi,\eta,Y}
  =
  h^{\xi\eta}\circ\theta_{\xi,\eta,Y}.
\end{align*}
This proves the first identity. Similarly, by Lemmas~\ref{lem:raw-twist-functoriality}, \ref{lem:theta-naturality}, and \ref{lem:standard-X-normalized-twist},
\begin{align*}
  (F^\eta)^\xi
  &=
  c_X^\xi\circ(c_X^\eta)^\xi_{\operatorname{raw}}
  \circ(F^\eta_{\operatorname{raw}})^\xi_{\operatorname{raw}}
  \circ\bigl((c_X^\eta)^\xi_{\operatorname{raw}}\bigr)^{-1}
  \circ (c_X^\xi)^{-1} \\
  &=
  c_X^{\xi\eta}\circ\theta_{\xi,\eta,X_k}
  \circ(F^\eta_{\operatorname{raw}})^\xi_{\operatorname{raw}}
  \circ\theta_{\xi,\eta,X_k}^{-1}
  \circ (c_X^{\xi\eta})^{-1} \\
  &=
  c_X^{\xi\eta}\circ F^{\xi\eta}_{\operatorname{raw}}
  \circ (c_X^{\xi\eta})^{-1}
  =
  F^{\xi\eta}.
\end{align*}
For the second identity, Lemma~\ref{lem:raw-twist-functoriality} gives
\((F\circ h)^\eta_{\operatorname{raw}}
=F^\eta_{\operatorname{raw}}\circ h^\eta_{\operatorname{raw}}\). Hence
\[
  (F\circ h)^\eta
  =
  c_X^\eta\circ F^\eta_{\operatorname{raw}}\circ h^\eta_{\operatorname{raw}}
  =
  F^\eta\circ h^\eta .
\]
Similarly \((F\circ G)^\eta
  =
  c_X^\eta\circ F^\eta_{\operatorname{raw}}
  \circ G^\eta_{\operatorname{raw}}\circ (c_X^\eta)^{-1}
  =
  F^\eta\circ G^\eta\).
\end{proof}

\subsection{Some lemmas} 
\label{subsec:twists-and-quotients}
In this subsection, we establish several lemmas on quotients and elliptic curves that will be used later. Fix a field embedding \(\eta:k\hookrightarrow k\). Let \(X\) be a \(k\)-scheme with an action of a finite group \(\Omega\) by \(k\)-automorphisms.  For each \(\omega\in\Omega\), the raw twist
\(\omega^\eta_{\operatorname{raw}}:X^\eta\to X^\eta\) is a \(k\)-automorphism.
By Lemma~\ref{lem:raw-twist-functoriality}, the assignment
\(\omega\mapsto\omega^\eta_{\operatorname{raw}}\) defines an action of
\(\Omega\) on \(X^\eta\) by \(k\)-automorphisms.  We denote the resulting subgroup of 
\(\operatorname{Aut}_k(X^\eta)\) by
\(\Omega^\eta_{\operatorname{raw}}\).

\begin{lem}\label{prop:twist-quotient-compatibility}
Assume that \(\eta\in\Aut(k)\). 
Let \(q:X\to Y\) be a categorical quotient of \(X\) by \(\Omega\) in
\(\operatorname{Sch}/k\).  Then
\(q^\eta_{\operatorname{raw}}:X^\eta\to Y^\eta\) is a categorical quotient of
\(X^\eta\) by \(\Omega^\eta_{\operatorname{raw}}\).
\end{lem}
\begin{proof}
By Proposition~\ref{prop:twist-equivalence}, \(T_\eta\) is an equivalence of categories and therefore preserves categorical quotients. Since
\(T_\eta\) sends each \(\omega\in\Omega\) to
\(\omega^\eta_{\operatorname{raw}}\), the morphism
\(T_\eta(q)=q^\eta_{\operatorname{raw}}\) is a categorical quotient of \(X^\eta\) by \(\Omega^\eta_{\operatorname{raw}}\).
\end{proof}

\begin{lem}\label{lem:j-invariant-and-twisting} 
Let \(\eta:k\hookrightarrow k\) be a field embedding, and let \(E\) be an elliptic curve over \(k\). Then the $j$-invariant satisfies \(j(E^\eta)=\eta(j(E))\). 
\end{lem} 
\begin{proof} 
Let \(\mathscr M_{1,1}\) be the moduli stack of elliptic curves over \(\Spec\mathbb Z\), and let \(j:\mathscr M_{1,1}\to\bA^1_{\mathbb Z}\) be its coarse moduli morphism; see \cite[Ch.~8]{KatzMazurBook}. The elliptic curve \(E/k\) defines a morphism \(c_E:\Spec k\to\mathscr M_{1,1}\). The element \(j(E)\in k\) is the image of the coordinate on \(\bA^1_{\mathbb Z}\) under the morphism \(j\circ c_E:\Spec k\to\bA^1_{\mathbb Z}\). By the definition of the twist in \S\ref{subsec:field-twist-functor}, \(E^\eta\) is the base change of \(E\) along \(s_\eta:\Spec k\to\Spec k\). Hence the classifying morphism of \(E^\eta\) is \(c_E\circ s_\eta\). Therefore \(j(E^\eta)\) is the image of the coordinate on \(\bA^1_{\mathbb Z}\) under \(j\circ c_E\circ s_\eta\). Since \(s_\eta\) is induced by the field embedding \(\eta:k\hookrightarrow k\), this image is \(\eta(j(E))\). 
\end{proof}

\section{Commuting equations and commutative squares}\label{sec:classification}

Let \(\bK\) be a field of characteristic \(0\), and let \(\overline{\bK}\) denote its algebraic closure. 
Recall from \S\ref{sec:intro} that, for \(f\in\bK(z)\) and $\sigma\in \Aut(\bK)$, the twisted rational map  \((f,\sigma)\) is the composed map $f\circ \sigma$ acting on $\bP^1_{\bK}$, and \(f^\sigma\) denotes the rational function obtained by applying \(\sigma\) to the coefficients of \(f\). 
For simplicity, we write \(\sigma\tau=\sigma\circ\tau\) for any $\sigma, \tau\in \Aut(\bK)$.

\subsection{Functional equations for twisted rational maps}\label{sec:twisted-semigroup-and-basic-properties}
In this subsection, we translate the commutativity condition for twisted rational maps  into functional equations involving the underlying rational functions and the corresponding field automorphisms. 

We begin with two lemmas that allow us to compare the rational and automorphism components separately.

\begin{lem}\label{lem:graph-density}
Let \(\alpha\in\operatorname{Aut}(\bK)\).  If the graph
\(\{(x,\alpha(x))\mid x\in \bK\}\subset\mathbb A^2(\bK)\) is not Zariski dense, then
\(\alpha=\operatorname{id}\).
\end{lem}

\begin{proof}
The graph is an additive subgroup of \(\mathbb G_a^2(\bK)\), so its Zariski
closure is an algebraic subgroup of \(\mathbb G_a^2\).  If this closure is
proper, then it is one-dimensional. Since \(\operatorname{char}(\bK)=0\), every one-dimensional algebraic subgroup of \(\mathbb G_a^2\) is a line through the origin. Thus the graph
is contained in a line \(aX+bY=0\).  Since the first coordinate is arbitrary,
we must have \(b\neq0\). Hence \(\alpha(x)=cx\) for some \(c\in \bK\).  Evaluating at \(x=1\)
gives \(c=1\), so $\alpha=\operatorname{id}$. 
\end{proof}

\begin{lem}\label{lem:faithfulness}
Let \(f,g\in\bK(z)\) be nonconstant rational maps, and let \(\sigma,\tau\in\operatorname{Aut}(\bK)\).  If
\(f\circ\sigma=g\circ\tau\) as maps on \(\bP^1_{\bK}\), then \(f=g\) and \(\sigma=\tau\).
\end{lem}

\begin{proof}
Set \(\alpha=\sigma\tau^{-1}\), so  \(f\circ\alpha=g\).  Write \(f=A/B\) and \(g=C/D\) where  \(A,B,C,D\in \bK[z]\) satisfy \(\operatorname{gcd}(A,B)=\operatorname{gcd}(C,D)=1\).  Then, for all \(x\in \bK\) outside a finite
set, we have
\[
  A(\alpha(x))D(x)-B(\alpha(x))C(x)=0.
\]
The two-variable-polynomial \(A(Y)D(X)-B(Y)C(X)\) is nonzero. Otherwise
\[A(Y)/B(Y)=C(X)/D(X)\] 
in \(\bK(X,Y)\), forcing both sides to be constant. This contradicts the assumption that $f$ and $g$ are nonconstant. 

Thus
a cofinite subset of the graph of \(\alpha\) lies in a proper affine curve, so
the graph is not Zariski dense. Lemma~\ref{lem:graph-density} gives
\(\alpha=\operatorname{id}\). Therefore \(\sigma=\tau\), and consequently \(f=g\).
\end{proof}

We now characterize when two twisted rational maps commute.
\begin{prop}\label{prop:basic-commuting-equation}
Let \(f,g\in\bK(z)\) be nonconstant rational maps, and let \(\sigma,\tau\in\Aut(\bK)\).  Then the twisted rational maps \((f,\sigma)\) and \((g,\tau)\) commute if and only if \(\sigma\tau=\tau\sigma\) and \( f\circ g^\sigma=g\circ f^\tau\).
\end{prop}

\begin{proof}
We compute the products:
\[
  (f,\sigma)(g,\tau)=\bigl(f\circ g^\sigma,\sigma\tau\bigr),
  \qquad
  (g,\tau)(f,\sigma)=\bigl(g\circ f^\tau,\tau\sigma\bigr).
\]
Then the conclusion follows from Lemma \ref{lem:faithfulness}.
\end{proof}

For a nonconstant twisted rational map \(F=(f,\sigma)\) over \(\bK\),
define its pullback \(F^*:\bK(z)\to\bK(z)\) by
\(F^*h=(h\circ f)^{\sigma^{-1}}\) for \(h\in\bK(z)\).

\begin{lem}\label{lem:twisted-pullback}
Let \(F=(f,\sigma)\) and \(G=(g,\tau)\) be nonconstant twisted
rational maps over \(\bK\). The image of \(F^*\) has index \(\deg f\)
in \(\bK(z)\), and \((F\circ G)^*=G^*\circ F^*\).
Moreover, \(F\) and \(G\) commute if and only if \(F^*\) and \(G^*\)
commute.
\end{lem}

\begin{proof}
We have \(F^*\vert_{\bK}=\sigma^{-1}\) and \(F^*z=f^{\sigma^{-1}}\).
Hence \(F^*(\bK(z))=\bK(f^{\sigma^{-1}})\), which has index
\(\deg(f^{\sigma^{-1}})=\deg f\) in \(\bK(z)\). 
Since \(F\circ G=(f\circ g^\sigma,\sigma\tau)\), for every \(h\in\bK(z)\) we obtain
\[
  G^*(F^*h)
  =\bigl((h\circ f)^{\sigma^{-1}}\circ g\bigr)^{\tau^{-1}}
  =\bigl(h\circ f\circ g^\sigma\bigr)^{(\sigma\tau)^{-1}}
  =(F\circ G)^*h .
\]
We recover \(\sigma\) from \(F^*\vert_{\bK}\) and \(f\) from \(f=(F^*z)^\sigma\). Thus \(F\circ G=G\circ F\) if and only if \((F\circ G)^*=(G\circ F)^*\), as required.
\end{proof}

\subsection{Orbifolds}\label{subsec:orbifold}

\begin{defi}\label{def:orbifold}
An orbifold over \(\bK\) is a pair \(\mathcal O=(X,\nu)\), where \(X\) is a smooth projective curve over \(\bK\) and \(\nu:X(\overline{\bK})\to\bN^*\cup\{\infty\}\) is a
Galois-invariant function equal to \(1\) outside a finite set.
We call \(\nu\) the ramification function of \(\mathcal O\) and its values weights.
Its support is the set of points \(x\) for which \(\nu(x)>1\). If \(x_1,\ldots,x_r\) are the geometric points in the support of \(\nu\), the signature of \(\mathcal O\) is the tuple \((\nu(x_1),\ldots,\nu(x_r))\), up to permutation.
A point \(x\) with \(\nu(x)=\infty\) is called a puncture. For a closed point \(P\) of \(X\), we write \(\nu(P)\) for the common value of \(\nu\) on the geometric points over \(P\).
\end{defi}

\begin{defi}\label{def:orbifold-twist}
Let \(\mathcal O=(X,\nu)\) be an orbifold over \(\bK\), and let \(\sigma:\bK\hookrightarrow\bK\) be a field embedding such that \([\bK:\sigma(\bK)]<\infty\). Let \(b_X^\sigma:X^\sigma\to X\) be the map from the base change of \(X\) along \(\Spec(\sigma)\), as in \S\ref{subsec:field-twist-functor}; it is finite. 
We define the \(\sigma\)-twist of \(\mathcal O\) to be the orbifold \(\mathcal O^\sigma=(X^\sigma,\nu^\sigma)\) where \(\nu^\sigma(Q)=\nu(b_X^\sigma(Q))\) at every closed point \(Q\) of \(X^\sigma\).
\end{defi}

We will use the following conventions regarding the special weight $\infty$. Every integer divides \(\infty\), and \(\infty\) divides only itself. 
For every positive integer \(e\), we set \(e\cdot\infty=\infty\), \(\gcd(e,\infty)=e\)
and \(\infty/e=\infty\). 

\begin{defi}\label{def:covering-orbifold}
Let \(\mathcal O_i=(X_i,\nu_i)\), \(i=1,2\), and let \(u:X_1\to X_2\) be a finite morphism over \(\bK\). For \(x\in X_1(\overline{\bK})\), let \(\deg_xu\) denote the local degree of \(u_{\overline{\bK}}\) at \(x\). We say that \(u:\mathcal O_1\to\mathcal O_2\) is a \emph{morphism of orbifolds}  if
\[
  \nu_2(u(x))\mid\nu_1(x)\deg_xu,
  \qquad
x\in X_1(\overline{\bK}).
\]
It is called a \emph{covering map of orbifolds} if
\[
  \nu_2(u(x))=\nu_1(x)\deg_xu,
  \qquad
  x\in X_1(\overline{\bK}).
\]
For an orbifold \(\mathcal O=(X,\nu)\), we define its Euler characteristic by
\[
  \chi(\mathcal O)
  =\chi(X)-\sum_{x\in X(\overline{\bK})}
                 \left(1-\frac{1}{\nu(x)}\right),
\]
where we use the convention \(1/\infty=0\).
We call \(\mathcal O\) \emph{parabolic} if \(\chi(\mathcal O)=0\).
\end{defi}

\begin{lem}\label{lem:orbifold-rh-defect}
Let \(\mathcal O_i=(X_i,\nu_i)\) be orbifolds over \(\bK\) for \(i=1,2\), and let \(u:X_1\to X_2\) be a finite morphism of degree \(d\geq1\). Then
\begin{equation}\label{eq:orbifold-rh-defect}
  d\chi(\mathcal O_2)-\chi(\mathcal O_1)
  =\sum_{x\in X_1(\overline{\bK})}
    \left(\frac{\deg_xu}{\nu_2(u(x))}-\frac{1}{\nu_1(x)}\right).
\end{equation}
If \(u:\mathcal O_1\to\mathcal O_2\) is a morphism of orbifolds, then \(\chi(\mathcal O_1)\leq d\chi(\mathcal O_2)\), with equality if and only if \(u\) is a covering map of orbifolds.
\end{lem}

\begin{proof}
By Riemann--Hurwitz Theorem, we have
\[
d\chi(X_2)-\chi(X_1)=\sum_{x\in X_1(\overline{\bK})}(\deg_xu-1).
\]
Since \(\sum_{u(x)=y}\deg_xu=d\) for every \(y\in X_2(\overline{\bK})\), we obtain \eqref{eq:orbifold-rh-defect} by expanding the two orbifold Euler characteristics.

Suppose that \(u:\mathcal O_1\to\mathcal O_2\) is a morphism of
orbifolds. If \(\nu_2(u(x))\) is finite, then
\(\nu_2(u(x))\mid\nu_1(x)\deg_xu\). Hence the summand at \(x\) is nonnegative, and it vanishes precisely when
\(\nu_2(u(x))=\nu_1(x)\deg_xu\). If \(\nu_2(u(x))=\infty\),
then \(\nu_1(x)=\infty\), so the summand vanishes and the same equality holds. Thus equality in the Euler characteristic inequality holds precisely when \(u\) is a covering map of orbifolds.
\end{proof}

Moreover, following Pakovich~\cite{PakovichSemiconjugate} we call \(u:\mathcal O_1\to\mathcal O_2\) \emph{minimal} if
\begin{equation}\label{eq:Pakovich-minimal}
  \nu_2(u(x))
  =
  \nu_1(x)
  \gcd\bigl(\deg_xu,\nu_2(u(x))\bigr),
  \qquad
  x\in X_1(\overline{\bK}).
\end{equation}
In particular, every covering map of orbifolds is minimal.

Given a finite morphism $u:X_1\to X_2$, and an orbifold structure \(\mathcal O_2=(X_2,\nu_2)\), there exists a unique orbifold structure \(u^*\mathcal O_2\) on \(X_1\) such that \(u:u^*\mathcal O_2\to\mathcal O_2\) is minimal. Its ramification function is
\[
  x\longmapsto
  \frac{\nu_2(u(x))}
       {\gcd\bigl(\deg_xu,\nu_2(u(x))\bigr)}.
\]

\begin{lem}\label{lem:minimal-pullback-composition}
Let \(v:X_0\to X_1\) and \(u:X_1\to X_2\) be finite nonconstant morphisms of smooth projective curves over \(\bK\), and let \(\mathcal O_2=(X_2,\nu_2)\) be an orbifold. Then \((u\circ v)^*\mathcal O_2=v^*(u^*\mathcal O_2)\).
\end{lem}

\begin{proof}
Let \(x\in X_0(\overline{\bK})\). If \(u(v(x))\) is a puncture
of \(\mathcal O_2\), both pullbacks have weight \(\infty\) at \(x\).
Otherwise let \(a=\nu_2(u(v(x)))\). For positive integers \(e,m\),
we have \((a/\gcd(a,e))\mid m\) if and only if \(a\mid em\).
Applying this equivalence to each pullback, we find that the weight of \(v^*(u^*\mathcal O_2)\) at \(x\) is the least positive integer \(m\) such that \(a\mid \deg_{v(x)}u\,\deg_xv\,m\).
Since \(\deg_{v(x)}u\,\deg_xv=\deg_x(u\circ v)\), this is also the weight of \((u\circ v)^*\mathcal O_2\) at \(x\).
\end{proof}

\begin{defi}[{Pakovich~\cite{PakovichSemiconjugate}}]\label{def:orbifold-rationalmap-pakovich}
To every finite morphism \(u:X_1\to X_2\), we associate orbifolds
\(\mathcal O_i^u=(X_i,\nu_i^u)\), \(i=1,2\), where
\[
  \nu_2^u(y)
  =
  \operatorname{lcm}\{\,\deg_xu:u(x)=y\,\},
  \qquad
  \nu_1^u(x)
  =
  \frac{\nu_2^u(u(x))}{\deg_xu}.
\]
\end{defi}
The functions \(\nu_1^u\) and \(\nu_2^u\) are Galois invariant, and \(u:\mathcal O_1^u\to\mathcal O_2^u\) is a covering map of orbifolds, hence minimal. Moreover, these ramification functions are unchanged under extension of the ground field.

\subsection{Commutative squares}\label{sec:squares}
In this subsection, following Pakovich~\cite{PakovichSemiconjugate}, we introduce the notions of good squares and minimal squares.

\begin{defi}
An identity \(A\circ C=D\circ B\), with \(A,B,C,D\in \bK(z)\) all of degree greater than one, is called a \emph{good square} if \(\bK(B,C)=\bK(z)\) and the curve \(A(x)=D(y)\) is irreducible over $\overline{\bK}$.
\end{defi}
\begin{defi}
An identity \(A\circ C=D\circ B\), with \(A,B,C,D\in \bK(z)\) all of degree greater than one, is called a \emph{minimal square} if, in the
commutative diagram 
\[
\begin{tikzcd}
  \mathcal O_1^B \arrow[r,"C"]
      \arrow[d,"B"']
    &
  \mathcal O_1^A \arrow[d,"A"]
  \\
  \mathcal O_2^B \arrow[r,"D"']
    &
  \mathcal O_2^A,
\end{tikzcd}
\]
the morphisms 
\[
  C:\mathcal O_1^B\to\mathcal O_1^A,
  \qquad
  D:\mathcal O_2^B\to\mathcal O_2^A,
\] 
are minimal morphisms of orbifolds.  Here the vertical arrows are covering maps of orbifolds by the definition of
the associated orbifold structures
\end{defi}

The property of being a good square is invariant under extension of the ground field.
\begin{lem}\label{lem:good-square-base-change}
Let \(L/\bK\) be a field extension, and let \(A,B,C,D\in \bK(z)\). Then \(A\circ C=D\circ B\) is a good square over \(\bK\) if and only if it is a good square over \(L\).
\end{lem}

\begin{proof}
By L\"uroth's theorem, there exists \(R\in\bK(z)\) such that \(\bK(B,C)=\bK(R)\). The same
rational identities give \(L(B,C)=L(R)\). Hence \(\bK(B,C)=\bK(z)\) if and only if \(L(B,C)=L(z)\). Geometric irreducibility is unchanged by extension of the ground field.
\end{proof}

The following result is an  analogue of \cite[Theorem~4.2]{PakovichSemiconjugate}. It shows that every good square is a minimal square.  
\begin{prop}\label{thm:good-square-pakovich-minimal-over-K}
Let \(A,B,C,D\in\bK(z)\), and suppose that \(A\circ C=D\circ B\) is a good square. Then 
\(A\circ C=D\circ B\) is a minimal square.
\end{prop}

\begin{proof}
Fix \(x\in\bP^1(\overline{\bK})\). Choose a finitely generated subfield
\(k\subseteq\overline{\bK}\) containing \(x\) and the coefficients of
\(A,B,C,D\), and let \(\overline k\) be the algebraic closure of \(k\) in \(\overline{\bK}\). By Lemma~\ref{lem:good-square-base-change}, the square
over \(\overline k\) is good.

Since \(k\) is finitely generated over $\bQ$, it admits an embedding \(k\hookrightarrow\bC\). This embedding  extends to an embedding
\(\overline k\hookrightarrow\bC\). By Lemma~\ref{lem:good-square-base-change}, the transported square over \(\bC\) is good. Over $\bC$, the result is exactly \cite[Theorem~4.2]{PakovichSemiconjugate}, which states that all four morphisms in the commutative square are minimal. 

The equalities defining minimality involve only local degrees and the ramification functions \(\nu_i^A,\nu_i^B\). These  are unchanged under extension of the ground fields. Hence the same minimality equalities  hold at \(x\). Since \(x\) is  arbitrary, the result follows.
\end{proof}

\begin{lem}\label{lem:coprime-square-is-good}
Let \(A,B,C,D\in\bK(z)\) be rational maps of degree greater than one
such that \(A\circ C=D\circ B\) and \(\deg C=\deg D\). Then
\(A\circ C=D\circ B\) is a good square if and only if
\(\bK(B,C)=\bK(z)\).

In particular, if \((f,\sigma)\) and \((g,\tau)\) are commuting twisted
rational maps over \(\bK\) of coprime degrees greater than one, then
\(f\circ g^\sigma=g\circ f^\tau\) is a good square, and hence a minimal square.
\end{lem}

\begin{proof}
If \(A\circ C=D\circ B\) is a good square, then \(\bK(B,C)=\bK(z)\) by definition. Conversely, suppose that \(\bK(B,C)=\bK(z)\).
Let \(k\subseteq\bK\) be a finitely generated extension of \(\bQ\) over which \(A,B,C,D\) and an expression for \(z\) as a rational function of \(B\) and \(C\) are defined. We use an embedding
\(k\hookrightarrow\bC\) to work over $\bC$. We have \(\bC(B,C)=\bC(z)\) and \(\deg C=\deg D\). Thus the square over \(\bC\) is good by
\cite[Lemma~2.15]{PakFin}. By Lemma~\ref{lem:good-square-base-change}, it is good over \(k\) and hence over \(\bK\).

By Proposition~\ref{prop:basic-commuting-equation}, we have \(f\circ g^\sigma=g\circ f^\tau\). By the tower law, the index \([\bK(z):\bK(g^\sigma,f^\tau)]\) divides both \(\deg g^\sigma=\deg g\) and \(\deg f^\tau=\deg f\). If these degrees are coprime, then
\(\bK(g^\sigma,f^\tau)=\bK(z)\). Thus the square is good by the first assertion and minimal by Proposition~\ref{thm:good-square-pakovich-minimal-over-K}.
\end{proof}

\section{Parabolic orbifolds}
\label{sec:parabolic-orbifolds}

\subsection{Common parabolic orbifolds}
\label{subsec:parabolic-orbifolds-and-image-fields}
As in \S\ref{sec:classification}, let \(\bK\) be a field of characteristic zero.

\begin{defi}
Let \(F=(f,\sigma)\) be a twisted rational map over \(\bK\), and let \(\mathcal O\) be an orbifold on \(\bP^1_{\bK}\). Recall that \(c_{\bP^1}^\sigma:(\bP^1_{\bK})^\sigma\to\bP^1_{\bK}\) is the canonical isomorphism of Lemma~\ref{lem:standard-X-normalized-twist}.
We say that \(F\) \emph{covers} \(\mathcal O\) if
\(f\circ c_{\bP^1}^\sigma:\mathcal O^\sigma\to\mathcal O\) is a covering map of orbifolds (see Definition~\ref{def:covering-orbifold}).
\end{defi}

\begin{lem}\label{lem:parabolic-orbifold-signatures}
Let \(\mathcal O=(\bP^1_{\bK},\nu)\) be a parabolic orbifold. If \(\mathcal O\) has a puncture, its signature is \((\infty,\infty)\) or \((2,2,\infty)\). If \(\mathcal O\) has no punctures, its signature
is one of \((2,3,6)\), \((2,4,4)\), \((3,3,3)\), and \((2,2,2,2)\).
\end{lem}

\begin{proof}
Let \(m_1\leq\cdots\leq m_r\) be the weights of the geometric points in the support of \(\nu\). Since \(\chi(\mathcal O)=0\), we have
\(\sum_{i=1}^r(1-1/m_i)=2\), where by convention \(1/\infty=0\). As each summand is between \(1/2\) and \(1\), we get \(2\leq r\leq4\). If \(r=2\), then both
summands are \(1\), hence both weights are \(\infty\). If \(r=4\), then every summand is \(1/2\), hence all four weights are \(2\).

If \(r=3\), then \(1/m_1+1/m_2+1/m_3=1\). Since \(m_1\leq m_2\leq m_3\), we have \(m_1\leq3\), with equality only if \(m_2=m_3=3\). If \(m_1=2\),
then \(1/m_2+1/m_3=1/2\), so \(2\leq m_2\leq4\). For \(m_2=2,3,4\), we obtain \(m_3=\infty,6,4\),  respectively.
\end{proof}

\begin{lem}\label{lem:parabolic-orbifold-determined-by-covering}
Let \(h:\mathcal O_1\to\mathcal O_2\) be a covering map of degree
greater than \(12\) between orbifolds on \(\bP^1_{\bK}\), and suppose
that \(\mathcal O_2\) is parabolic. For each
\(y\in\bP^1(\overline{\bK})\), let \(\nu_2^h(y)\) denote the least
common multiple of the local degrees \(\deg_x h\) at the points
\(x\in h^{-1}(y)\). If \(\nu_2^h(y)\leq 6\), then the weight of
\(y\) in \(\mathcal O_2\) is \(\nu_2^h(y)\). If \(\nu_2^h(y)>6\),
then \(y\) is a puncture of \(\mathcal O_2\), i.e.\ of weight $\infty$.

Let \(F=(f,\sigma)\) be a twisted rational map over \(\bK\) with \(\deg f>1\). Then \(F\) covers at most one parabolic orbifold on \(\bP^1_{\bK}\). If \(F\) covers a parabolic orbifold \(\mathcal O\), then every nonconstant twisted rational map over \(\bK\) commuting
with \(F\) also covers \(\mathcal O\).
\end{lem}
\begin{proof}
Since \(h\) is a covering and \(\mathcal O_2\) is parabolic, Lemma~\ref{lem:orbifold-rh-defect} implies that \(\chi(\mathcal O_1)=(\deg h)\chi(\mathcal O_2)=0\).
By Lemma~\ref{lem:parabolic-orbifold-signatures}, each of \(\mathcal O_1\) and \(\mathcal O_2\) has at most four points of weight greater than \(1\), at most two punctures, and no finite weight greater than \(6\).

Suppose that \(y\) has finite weight \(m\) in \(\mathcal O_2\). For each \(x\in h^{-1}(y)\), the product of \(\deg_x h\) and the weight of \(x\) in \(\mathcal O_1\) is \(m\). Thus every local degree above \(y\) divides \(m\). If every point of \(h^{-1}(y)\) had weight greater than \(1\), then there would be at most four such points, each of local degree at most \(m/2\leq 3\). The sum of their local degrees would then be \(\leq 12\), but the sum is \(\deg h>12\) by our hypothesis. Hence some \(x\in h^{-1}(y)\) has weight \(1\). At this point \(\deg_x h=m\), so \(\nu_2^h(y)=m\).

Suppose now that \(y\) is a puncture of \(\mathcal O_2\).
Since \(h\) is a covering, every point of \(h^{-1}(y)\) is a puncture of \(\mathcal O_1\). There are at most two such points.
As the sum of their local degrees is more than \(12\), at least one local degree is greater than \(6\). Hence \(\nu_2^h(y)>6\).

Suppose that \(F=(f,\sigma)\) covers a parabolic orbifold
\(\mathcal O\) with ramification function $\nu$, i.e.\ \(f\circ c_{\bP^1}^\sigma:\mathcal O^\sigma\to\mathcal O\) is a covering.  Let \(P\) be a closed point of
\(\bP^1_{\bK}\), regarded as a reduced closed subscheme. For \(\alpha\in\Aut(\bK)\), the base change \(P^\alpha\) of \(P\) along the isomorphism \(\Spec(\alpha):\Spec\bK\to\Spec\bK\) is a closed point of \((\bP^1_{\bK})^\alpha\). We define \(\alpha(P)\) to be the closed point \(c_{\bP^1}^\alpha(P^\alpha)\) of \(\bP^1_{\bK}\).

Since \(b_{\bP^1_{\bK}}^\sigma(P^\sigma)=P\), the weight of
\(\mathcal O^\sigma\) at \(P^\sigma\) is \(\nu(P)\) by
Definition~\ref{def:orbifold-twist}. The map \(f\circ c_{\bP^1}^\sigma\)
sends \(P^\sigma\) to \(F(P)=f(\sigma(P))\). Its ramification index
at \(P^\sigma\) is the ramification index of \(f\) at \(\sigma(P)\),
which we denote by \(\deg_P F\). Since
\(f\circ c_{\bP^1}^\sigma:\mathcal O^\sigma\to\mathcal O\) is a
covering map, we have \(\nu(F(P))=(\deg_P F)\nu(P)\).

We claim that \(P\mapsto 1/\nu(P)\) is the unique rational-valued function \(r\) on the closed points of \(\bP^1_{\bK}\) which equals \(1\) outside a finite set and satisfies \(r(P)=(\deg_P F)r(F(P))\) at every \(P\). Indeed, for any such \(r\), consider the effective
\(\bQ\)-divisor \(D=\sum_P |r(P)-1/\nu(P)|[P]\). The coefficient of \(f^*D\) at \(\sigma(P)\) is
\[
  (\deg_P F)\left\vert r(F(P))-\frac{1}{\nu(F(P))}\right\vert =\left\vert r(P)-\frac{1}{\nu(P)}\right\vert.
\]
Since \(\sigma\) permutes the closed points and preserves their
degrees over \(\bK\), we obtain \(\deg(f^*D)=\deg D\).
But \(\deg(f^*D)=(\deg f)\deg D\) and \(\deg f>1\), so \(D=0\).
Hence \(r(P)=1/\nu(P)\) for every \(P\). If \(F\) covers a second parabolic orbifold with ramification function \(\nu'\), then we can take \(r(P)=1/\nu'(P)\). Thus \(\nu'=\nu\), which proves uniqueness.

Let \(G=(g,\tau)\) be a nonconstant twisted rational map commuting
with \(F\). For every closed point \(P\), let
\(r(P)=(\deg_P G)/\nu(G(P))\), where \(G(P)=g(\tau(P))\) and
\(\deg_P G\) is the ramification index of \(g\) at \(\tau(P)\).
Since \(g\) has
finitely many ramification points and finite fibers, and \(\nu\)
equals \(1\) outside a finite set, \(r\) also equals \(1\) outside
a finite set. At \(G(P)\) we have
\(\nu(F(G(P)))=(\deg_{G(P)}F)\nu(G(P))\).
Applying the chain rule to \(G\circ F=F\circ G\), we obtain
\[
  (\deg_P F)r(F(P))
  =\frac{(\deg_P F)(\deg_{F(P)}G)}{\nu(G(F(P)))}
  =\frac{(\deg_P G)(\deg_{G(P)}F)}{\nu(F(G(P)))}
  =r(P).
\]
By the preceding paragraph, \(r(P)=1/\nu(P)\) for every \(P\).
Thus \(\nu(G(P))=(\deg_P G)\nu(P)\) at every closed point \(P\),
so \(G\) covers \(\mathcal O\).
\end{proof}

\begin{prop}\label{prop:bounded-index-of-image-fields}
Let \(F=(f,\sigma)\) and \(G=(g,\tau)\) be nonconstant twisted
rational maps over \(\bK\). Define field embeddings
\(U,V:\bK(z)\to\bK(z)\) by
\begin{equation}\label{eq:pullbacks-of-twisted-rational-maps}
  U(h)=(h\circ f)^{\sigma^{-1}},
  \quad
  V(h)=(h\circ g)^{\tau^{-1}}
  , \quad h\in\bK(z).
\end{equation}
Suppose that \(F\) and \(G\) commute, that \(\deg f,\deg g>1\),
and that \(G\) covers no parabolic orbifold on \(\bP^1_{\bK}\).
Then there exists a constant \(C\) depending only on \(\deg g\) such
that for every integer \(r\geq 1\) there is an integer \(a\geq 0\)
for which
\begin{equation}\label{eq:bounded-index-of-image-fields}
  U^r(\bK(z))\subseteq V^a(\bK(z))
  \quad\text{and}\quad
  [V^a(\bK(z)):U^r(\bK(z))]\leq C.
\end{equation}
\end{prop}

\begin{proof}
Fix an integer \(r\geq 1\), and denote \(A:=U^r(\bK(z))\) and \(n:=\deg g\). By \eqref{eq:pullbacks-of-twisted-rational-maps}, the image fields of \(U\) and \(V\) are \(\bK(f^{\sigma^{-1}})\) and \(\bK(g^{\tau^{-1}})\), respectively. Their indices in \(\bK(z)\) are therefore \(\deg f\) and \(n\). By iteration we have \([\bK(z):A]=(\deg f)^r\).

For each integer \(j\geq 0\), let \(M_j:=A\,V^j(\bK(z))\) be the
compositum of \(A\) and \(V^j(\bK(z))\) in \(\bK(z)\). Then
\(M_0=\bK(z)\) and \(A\subseteq M_{j+1}\subseteq M_j\) for every
\(j\). Since \([\bK(z):A]\) is finite, the sequence of fields \((M_j)\) eventually stabilizes. Since \(F\) and \(G\) commute, their pullbacks \(U=F^*\) and \(V=G^*\) commute by Lemma~\ref{lem:twisted-pullback}. Thus \(V(A)=U^r(V(\bK(z)))\subseteq A\), so
\begin{equation}\label{eq:compositum-successive-image-fields}
  M_{j+1}=A\,V(M_j),\qquad V(M_j)\subseteq M_{j+1}\subseteq M_j.
\end{equation}

Denote \(b_j:=[M_j:M_{j+1}]\). From \([M_j:V(M_j)]=n\) we deduce \(b_j\mid n\).
By \eqref{eq:compositum-successive-image-fields}, the fields
\(M_{j+1}\) and \(M_{j+2}\) are obtained by adjoining \(A\) to
\(V(M_j)\) and \(V(M_{j+1})\), respectively. Consequently
\(b_{j+1}\leq [V(M_j):V(M_{j+1})]=b_j\).

We know that \(n>1\) and \(b_j=1\) for all sufficiently large \(j\) because \((M_j)\) eventually stabilizes. Let \(a\) be the least \(j\geq 0\) for which \(b_j<n\). For \(j<a\), we have \([M_j:M_{j+1}]=n=[M_j:V(M_j)]\), so
\(M_{j+1}=V(M_j)\). Since \(M_0=\bK(z)\), it follows that
\(M_a=V^a(\bK(z))\). In particular, \(U^r(\bK(z))\subseteq V^a(\bK(z))\).

\medskip
\emph{Step I: bounding $[M:A]$.}

Denote by \(M\) the field \(M_j\) for sufficiently large \(j\), which does not depend on $j$. Our first goal is to bound \(d=[M:A]\). Suppose that \(d>\max(60,12n)\).
By \eqref{eq:compositum-successive-image-fields}, \(M=A\,V(M)\).
By L\"uroth's theorem, \(M=\bK(t)\) for some \(t\in\bK(z)\).
We will write \(U^r(z)=:p(t)\) and \(V(t)=:q(t)\), with \(p,q\in\bK(z)\).
Then \(A=\bK(p(t))\) and \(V(M)=\bK(q(t))\), so \(\deg p=d\),
\(\deg q=[M:V(M)]=n\), and \(\bK(p,q)=\bK(z)\).

Since \(V(U^r(z))=U^r(V(z))\), we have
\(p^{\tau^{-1}}(q(t))=U^r(g^{\tau^{-1}})
=g^{\sigma^{-r}\tau^{-1}}(p(t))\).
Let \(Y=p^{\sigma^r}\). Applying \(\sigma^r\tau\) to the coefficients
of the rational functions in \(t\) and to \(\bK(p,q)=\bK(z)\),
we obtain
\begin{equation}\label{eq:square-on-stable-field}
  Y\circ q^{\sigma^r\tau}=g\circ Y^\tau,\qquad
  \bK(Y^\tau,q^{\sigma^r\tau})=\bK(z).
\end{equation}
Let \(k\subseteq\bK\) be a finitely generated extension of \(\bQ\)
over which the four maps in \eqref{eq:square-on-stable-field} and
an expression for \(z\) as a rational function of \(Y^\tau\) and
\(q^{\sigma^r\tau}\) are defined. Embed \(k\) into \(\bC\).
Since \(\deg q=\deg g\), the square is good over \(\bC\) by
\cite[Lemma~2.15]{PakFin}, hence over \(\bK\) by
Lemma~\ref{lem:good-square-base-change}.

By Proposition~\ref{thm:good-square-pakovich-minimal-over-K},
\(g:\mathcal O_2^{Y^\tau}\to\mathcal O_2^Y\) is minimal. Since
local degrees are preserved by base change, \(c_{\bP^1}^\tau\)
carries the weights of \((\mathcal O_2^Y)^\tau\) to those of
\(\mathcal O_2^{Y^\tau}\). Thus
\(\chi(\mathcal O_2^Y)=\chi(\mathcal O_2^{Y^\tau})
\leq n\chi(\mathcal O_2^Y)\) by Lemma~\ref{lem:orbifold-rh-defect}.
As \(n>1\), we have \(\chi(\mathcal O_2^Y)\geq0\).
If \(\chi(\mathcal O_2^Y)=0\), its weights are finite and hence
at most \(6\) by Lemma~\ref{lem:parabolic-orbifold-signatures}.
If \(\chi(\mathcal O_2^Y)>0\), we may apply
\cite[Lemma~2.8]{PakFin} over \(\bC\), since the geometric local
degrees are unchanged by extension of the ground field. As \(d>60\),
the map \(Y\) over \(\bC\) is, up to
independent M\"obius changes of coordinates on the source and target,
\(z^d\), the Chebyshev polynomial \(T_d\), or, for even \(d\),
\(z\mapsto(z^{d/2}+z^{-d/2})/2\). The weights greater than \(1\)
in \(\mathcal O_2^Y\) are respectively \((d,d)\), \((2,2,d)\),
and \((2,2,d/2)\).

Let \(\mathcal O\) be the orbifold obtained from \(\mathcal O_2^Y\)
by changing every weight greater than \(6\) to \(\infty\).
Its weights are Galois invariant, and in each of the preceding
cases \(\chi(\mathcal O)=0\). For \(x\in\bP^1(\overline{\bK})\), let
\(m=\nu_2^Y(g(x))\). By \eqref{eq:Pakovich-minimal}, the weight
at \(x\) in \(\mathcal O_2^{Y^\tau}\) is \(m/\gcd(m,\deg_xg)\).
If \(m\leq6\), both weights are at most \(6\). If \(m>6\), then
\(m\geq d/2>6n\), so the weight at \(x\) is also greater than \(6\).
Thus \(g\circ c_{\bP^1}^\tau:\mathcal O^\tau\to\mathcal O\) is
minimal. Since both Euler characteristics are zero, it is a covering
by Lemma~\ref{lem:orbifold-rh-defect}. This contradicts the
hypothesis that \(G\) covers no parabolic orbifold. Hence
\([M:A]\leq\max(60,12n)\).

\medskip
\emph{Step II: controlling $b_j$.}\\

By the tower law, \([M_a:M]=\prod_{j\geq a}b_j\), where only finitely many factors exceed \(1\). Since \(b_j\) is nonincreasing, the indices at which a given divisor \(b\) of \(n\) occurs are consecutive.
Suppose that \(b_s=\cdots=b_{s+N-1}=b\) with \(1<b<n\), and let \(c=n/b\). Let \(l\) be the least positive integer such that \(c^l>\max(60,12n)\), and let \(h\) be the least positive integer such that \(b^h\geq84(c^{l+1}-2)\). We prove that \(N\leq h+l\).

In the sequel of this step, we suppose for contradiction that \(N\geq h+l+1\). By L\"uroth's theorem, for each
\(s\leq j\leq s+N\) there is a rational function \(t_j\in\bK(z)\)
such that \(M_j=\bK(t_j)\). For \(v\geq1\) and
\(s\leq j<j+v\leq s+N\), we have
\(V^v(M_j)\subseteq M_{j+v}\subseteq M_j\). Define
\(P_{j,v},Q_{j,v}\in\bK(z)\) by
\[
  t_{j+v}=P_{j,v}(t_j),\qquad
  V^v(t_j)=Q_{j,v}^{\tau^{-v}}(t_{j+v}).
\]
By the tower law, \([M_j:M_{j+v}]=b^v\), and
\([M_j:V^v(M_j)]=[M_j:V(M_j)]^v=n^v\). Hence
\(\deg P_{j,v}=b^v\) and \(\deg Q_{j,v}=c^v\).

For \(u,v\geq1\) and \(s\leq j\leq s+N-u-v\), apply \(V^v\) to
\(t_{j+u}=P_{j,u}(t_j)\) and then apply \(\tau^v\) to the
coefficients of the resulting rational functions in \(t_{j+v}\).
We obtain
\begin{equation}\label{eq:square-on-successive-image-fields}
  P_{j,u}\circ Q_{j,v}=Q_{j+u,v}\circ P_{j+v,u}^{\tau^v}.
\end{equation}
In \(M_{j+v}\), the field \(V^v(M_j)\) contains
\(V^{j+v}(\bK(z))\), and \(M_{j+u+v}\) contains \(A\). Their
compositum is therefore \(M_{j+v}\). In the coordinate \(t_{j+v}\),
and on applying \(\tau^v\) to coefficients, we obtain
\(\bK(Q_{j,v},P_{j+v,u}^{\tau^v})=\bK(z)\).
Since \(\deg P_{j+v,u}=\deg P_{j,u}\), we deduce that the square \eqref{eq:square-on-successive-image-fields} is good from \cite[Lemma~2.15]{PakFin}, using the same base change as for \eqref{eq:square-on-stable-field}.

Let \(i=s+h\) and \(H=Q_{i,l+1}\). For \(j=s\), \(u=h\), and
\(v=l+1\), the curve \(H(x)=P_{s,h}(y)\) is geometrically
irreducible and has genus zero, since the square is good and
\(x=P_{s+l+1,h}^{\tau^{l+1}}(z)\), \(y=Q_{s,l+1}(z)\)
parametrize it birationally. Since
\(\deg P_{s,h}=b^h\geq84(\deg H-2)\), we obtain
\(\chi(\mathcal O_2^H)\geq0\) by \cite[Theorem~2.17]{PakFin}
over \(\bC\). The geometric local degrees of \(H\) are unchanged
by extension of the ground field. Let \(\mathcal O\) be obtained
from \(\mathcal O_2^H\) by changing every weight greater than \(6\)
to \(\infty\). Since \(\deg H>60\), we have \(\chi(\mathcal O)=0\)
by the same computation as for \(Y\). In \(\mathcal O_1^H\), change
the weights of all points above the punctures of \(\mathcal O\)
to \(\infty\). The weights on both lines are Galois invariant,
and \(H\) is still a covering. Its domain orbifold is therefore parabolic by Lemma~\ref{lem:orbifold-rh-defect}.

By applying \(V\) to \(V^l(t_i)\) and \(V^l\) to \(V(t_i)\), we
obtain the two factorizations
\[
  H=Q_{i,l}\circ Q_{i+l,1}^{\tau^l}
   =Q_{i,1}\circ Q_{i+1,l}^{\tau}.
\]
In either factorization \(H=B\circ C\), both factors are minimal
with intermediate orbifold \(B^*\mathcal O\) by
Lemma~\ref{lem:minimal-pullback-composition}.
By Lemma~\ref{lem:orbifold-rh-defect},
\(0\leq(\deg C)\chi(B^*\mathcal O)\) and
\(\chi(B^*\mathcal O)\leq(\deg B)\chi(\mathcal O)=0\).
Thus \(\chi(B^*\mathcal O)=0\) and both factors are coverings.
In particular, \(Q_{i,l}\) is a covering onto \(\mathcal O\).
Let \(\mathcal O'=Q_{i,1}^*\mathcal O\). Then \(Q_{i+1,l}^{\tau}\)
is a covering onto \(\mathcal O'\), and
\(Q_{i,1}:\mathcal O'\to\mathcal O\) is a covering.

Apply \(\tau\) to the coefficients in
\eqref{eq:square-on-successive-image-fields} for \(j=i\), \(u=1\),
and \(v=l\). By Proposition~\ref{thm:good-square-pakovich-minimal-over-K},
\(P_{i,1}^{\tau}:\mathcal O_2^{Q_{i,l}^{\tau}}\to
\mathcal O_2^{Q_{i+1,l}^{\tau}}\) is minimal. By base change,
\(Q_{i,l}^\tau\) is a covering onto the orbifold obtained by
transporting \(\mathcal O^\tau\) by \(c_{\bP^1}^\tau\).
Since \(\deg Q_{i,l}^\tau=\deg Q_{i+1,l}^\tau=c^l>12\), we obtain
this orbifold and \(\mathcal O'\) from \(\mathcal O_2^{Q_{i,l}^\tau}\)
and \(\mathcal O_2^{Q_{i+1,l}^\tau}\), respectively, by changing
every weight greater than \(6\) to \(\infty\), by
Lemma~\ref{lem:parabolic-orbifold-determined-by-covering}.
At each puncture of \(\mathcal O'\), the fiber of
\(Q_{i+1,l}^{\tau}\) contains at most two points, since all are
punctures of its parabolic source. Hence the weight there in
\(\mathcal O_2^{Q_{i+1,l}^{\tau}}\) is at least \(c^l/2>6b\).
For \(x\in\bP^1(\overline{\bK})\), let
\(m=\nu_2^{Q_{i+1,l}^{\tau}}(P_{i,1}^\tau(x))\). The weight at
\(x\) in \(\mathcal O_2^{Q_{i,l}^\tau}\) is
\(m/\gcd(m,\deg_x P_{i,1}^\tau)\) by \eqref{eq:Pakovich-minimal}.
Since \(\deg_x P_{i,1}^\tau\leq b\), this exceeds \(6\) exactly
when \(m>6\). It follows that \(P_{i,1}^{\tau}\circ c_{\bP^1}^\tau:
\mathcal O^\tau\to\mathcal O'\) is minimal, hence a covering
because both orbifolds are parabolic.

Let \(D=Q_{i,1}\circ P_{i,1}^{\tau}\). Then
\(D\circ c_{\bP^1}^\tau:\mathcal O^\tau\to\mathcal O\) is a
covering. By \eqref{eq:pullbacks-of-twisted-rational-maps},
\[
  (t_i\circ g)^{\tau^{-1}}=V(t_i)
  =Q_{i,1}^{\tau^{-1}}(P_{i,1}(t_i)),
  \qquad t_i\circ g=D\circ t_i^\tau .
\]
Let \(\mathcal P=t_i^*\mathcal O\). By
Lemma~\ref{lem:minimal-pullback-composition},
\(g^*\mathcal P=(t_i^\tau)^*D^*\mathcal O\).
Since \(D\circ c_{\bP^1}^\tau:\mathcal O^\tau\to\mathcal O\) is a
covering and local degrees are preserved by base change,
\(c_{\bP^1}^\tau\) carries the weights of \(\mathcal P^\tau\) to
those of \(g^*\mathcal P\).
Thus \(g\circ c_{\bP^1}^\tau:\mathcal P^\tau\to\mathcal P\) is
minimal. By Lemma~\ref{lem:orbifold-rh-defect}, we have
\(\chi(\mathcal P)\leq n\chi(\mathcal P)\) and
\(\chi(\mathcal P)\leq(\deg t_i)\chi(\mathcal O)=0\).
As \(n>1\), we obtain \(\chi(\mathcal P)=0\), so \(G\) covers
\(\mathcal P\), contrary to hypothesis.

Consequently each divisor \(b\) of \(n\) with \(1<b<n\) occurs at
most \(h+l\) times, where \(h\) and \(l\) depend only on \(n\)
and \(b\). Thus \([M_a:M]=\prod_{j\geq a}b_j\) is bounded in
terms of \(n\). Together with \([M:A]\leq\max(60,12n)\) and
\(M_a=V^a(\bK(z))\), this proves \eqref{eq:bounded-index-of-image-fields}.
\end{proof}

\begin{prop}\label{prop:parabolic-orbifold-or-equal-image-fields}
Let \(F=(f,\sigma)\) and \(G=(g,\tau)\) be commuting twisted rational maps over \(\bK\) with \(\deg f,\deg g>1\). Let \(U,V\) be the field embeddings defined by \eqref{eq:pullbacks-of-twisted-rational-maps}.
Then either \(F\) and \(G\) cover a common parabolic orbifold on \(\bP^1_{\bK}\), or there exist positive integers \(r,s\), bounded in terms of \(\deg f\) and \(\deg g\), such that 
\begin{equation}\label{eq:equal-image-fields-of-powers}
  U^r(\bK(z))=V^s(\bK(z)).
\end{equation}
\end{prop}

\begin{proof}
If either \(F\) or \(G\) covers a parabolic orbifold \(\mathcal O\), then both cover \(\mathcal O\) by
Lemma~\ref{lem:parabolic-orbifold-determined-by-covering}.
Suppose henceforth that neither map covers a parabolic orbifold. Denote \(m:=\deg f\) and \(n:=\deg g\).

By Proposition~\ref{prop:bounded-index-of-image-fields}, there exists a positive integer \(C\) depending only on \(n\) such that for every \(j\geq 1\) there is an integer \(a_j\geq 0\) for which
\[
  [V^{a_j}(\bK(z)):U^j(\bK(z))]
  =\frac{m^j}{n^{a_j}}\leq C,
\]
where the equality follows from the tower law.
Since these indices are integers between \(1\) and \(C\), there exist \(1\leq i<j\leq C+1\) such that \(m^i/n^{a_i}=m^j/n^{a_j}\). Let \(r_0=j-i\) and \(s_0=a_j-a_i\). Then \(m^{r_0}=n^{s_0}>1\), so \(s_0>0\). Since \(1\leq r_0\leq C\) and \(n^{s_0}\leq m^C\), both exponents are bounded in terms of \(m\) and \(n\).

Let \(P:=U^{Cr_0}\), \(Q:=V^{Cs_0}\), and \(d:=m^{Cr_0}=n^{Cs_0}\). For each integer \(k\geq 0\), define \(j(k):=Cr_0(k+1)\), so that \(P^{k+1}=U^{j(k)}\). By the bound \(m^j/n^{a_j}\leq C\) at \(j=j(k)\) and the inequality \(d\geq 2^C\geq C\), we obtain
\[
  n^{a_{j(k)}}\geq \frac{m^{j(k)}}{C}
  =\frac{d^{k+1}}{C}\geq d^k=n^{Cs_0k}.
\]
Thus \(a_{j(k)}\geq Cs_0k\), and by \eqref{eq:bounded-index-of-image-fields}, \(P^{k+1}(\bK(z))\subseteq V^{a_{j(k)}}(\bK(z))\subseteq Q^k(\bK(z))\).

Let \(N=2^{(d^2)!}\). For each \(0\leq i\leq N\), apply \(P^{i+1}\) to the inclusion \(P^{k+1}(\bK(z))\subseteq Q^k(\bK(z))\) for \(k=N-i\), and apply \(Q^{N-i}\) to it for \(k=i\). Since \(P\) and
\(Q\) commute, we obtain
\[
  P^{N+2}(\bK(z))\subseteq P^{i+1}Q^{N-i}(\bK(z))
  \subseteq Q^N(\bK(z)).
\]
The extension \(Q^N(\bK(z))/P^{N+2}(\bK(z))\) is separable of degree
\(d^2\). Its Galois closure has degree at most \((d^2)!\), so by the
Galois correspondence there are at most \(N\) intermediate fields.
Thus two of the \(N+1\) fields \(P^{i+1}Q^{N-i}(\bK(z))\) are equal,
say for \(i=i_1\) and \(i=i_2\) with \(i_1<i_2\).
Cancelling the injective map \(P^{i_1+1}Q^{N-i_2}\), we obtain
\(P^{i_2-i_1}(\bK(z))=Q^{i_2-i_1}(\bK(z))\). This proves
\eqref{eq:equal-image-fields-of-powers} with \(r=Cr_0(i_2-i_1)\) and
\(s=Cs_0(i_2-i_1)\). Since \(i_2-i_1\leq N\) and \(N\) depends only
on \(d\), both exponents are bounded in terms of \(m\) and \(n\).
\end{proof}

\subsection{Coverings from elliptic curves}\label{subsec:coverings-elliptic}

Recall from Lemma~\ref{lem:parabolic-orbifold-signatures} that a parabolic orbifold on \(\bP^1\) with a puncture has signature \((\infty,\infty)\) or \((2,2,\infty)\). In this subsection we consider also parabolic orbifolds on \(\bP^1\) with one of the four finite-weight signatures \((2,2,2,2)\), \((3,3,3)\), \((2,4,4)\), and \((2,3,6)\) (see \cite[Corollary~4.5]{Milnor}).

For a field \(k\) of characteristic zero and \(\eta\in\Aut(k)\), recall that
\(c_{\bP^1}^\eta:(\bP^1_k)^\eta\to\bP^1_k\) is the canonical
\(k\)-isomorphism induced by the standard model \(\bP^1_{\bZ}\),
as in Lemma~\ref{lem:standard-X-normalized-twist}.
If \(E\) is an elliptic curve over \(k\) and \(\pi:E\to\bP^1_k\)
is a \(k\)-morphism, recall that its raw twist
\(\pi^\eta_{\operatorname{raw}}:E^\eta\to(\bP^1_k)^\eta\) is the \(k\)-morphism characterized by~\eqref{eq:defining-equation-raw-twist}.
By the definition in \S\ref{subsec:standard-P1-twist},
\(\pi^\eta=c_{\bP^1}^\eta\circ\pi^\eta_{\operatorname{raw}}:
E^\eta\to\bP^1_k\).

\begin{lem}\label{lem:parabolic-orbifold-twisted-lift}
Let \(\overline{\bK}\) be an algebraically closed field of characteristic
zero, and let \(\mathcal O=(\bP^1_{\overline{\bK}},\nu)\) be a parabolic
orbifold with finite weights. Then there exist an elliptic curve \(E\) over
\(\overline{\bK}\) and a finite surjective morphism of curves
\(\pi:E\to\bP^1_{\overline{\bK}}\) over \(\overline{\bK}\) such that
the induced extension of function fields is cyclic Galois and
\(\pi:(E,1)\to\mathcal O\) is a covering map of orbifolds.

Fix any such cover \(\pi\) and let \(\eta\in\Aut(\overline{\bK})\).
Let \(u\in\overline{\bK}(z)\) be a nonconstant rational function,
viewed as a \(\overline{\bK}\)-morphism from
\(\bP^1_{\overline{\bK}}\) to itself. Suppose that
\(u\circ c_{\bP^1}^\eta:\mathcal O^\eta\to\mathcal O\) is a covering
map of orbifolds. Then there exists a finite morphism of curves
\(U:E^\eta\to E\) over \(\overline{\bK}\) such that
\(\pi\circ U=u\circ\pi^\eta\).
If \(U_1,U_2:E^\eta\to E\) are two such lifts, then
\(U_2=\gamma\circ U_1\) for a unique
\(\gamma\in\Aut(E/\bP^1_{\overline{\bK}})\).
\end{lem}

\begin{proof}
Let \(S\) be the support of \(\nu\) and let \(e\) be the largest weight of \(\mathcal O\). In each of the four signatures every
weight divides \(e\). Since \(\chi(\mathcal O)=0\), the divisor
\(D=\sum_{y\in S}(e/\nu(y))[y]\) has degree \(e(\vert S\vert-2)\).
Let \(z\) be the standard affine coordinate on \(\bP^1_{\overline{\bK}}\). Since
\(D-(\deg D)[\infty]\) has degree zero, it is the divisor of some
\(a_0\in \overline{\bK}(z)^\times\). Thus \(\operatorname{ord}_y(a_0)\equiv e/\nu(y)\pmod e\)
at every \(y\in\bP^1(\overline{\bK})\), including infinity.

Let \(w_0\) be an \(e\)-th root of \(a_0\). Then the extension \(\overline{\bK}(z,w_0)/\overline{\bK}(z)\) is cyclic Galois. Let \(\pi_0:E_0\to\bP^1_{\overline{\bK}}\) be the
corresponding finite morphism of smooth projective curves over \(\overline{\bK}\).
For \(y\in\bP^1(\overline{\bK})\), let \(s\) be a local parameter at \(y\) and let
\(m=\operatorname{ord}_y(a_0)\). In \(\overline{\bK}((s))\) we have \(a_0=s^m v\)
with \(v\in \overline{\bK}[[s]]^\times\). Since \(\overline{\bK}\) is algebraically closed of
characteristic zero, \(v\) has an \(e\)-th root in \(\overline{\bK}[[s]]\).
At each point of \(E_0\) above \(y\), the completed extension is
therefore obtained by adjoining \(s^{m/e}\) to \(\overline{\bK}((s))\). Its ramification
index is the denominator of \(m/e\) in lowest terms, namely
\(e/\gcd(e,m)=\nu(y)\). Thus \(\pi_0:(E_0,1)\to\mathcal O\) is a
covering map of orbifolds. By Lemma~\ref{lem:orbifold-rh-defect},
\(2-2g(E_0)=(\deg\pi_0)\chi(\mathcal O)=0\). As \(\overline{\bK}\) is algebraically closed, \(E_0\) has a \(\overline{\bK}\)-point, which we take as its
origin.

Now fix any cover \(\pi:E\to\bP^1_{\overline{\bK}}\) as in the statement.
Since \(\pi:(E,1)\to\mathcal O\) is a covering map of orbifolds,
the inertia group at each point above \(y\) has order \(\nu(y)\).
Let \(y_0\) be a point of weight \(e\) and let \(I\) be the inertia
group at a point above \(y_0\). As the Galois group is cyclic and every weight divides \(\vert I\vert=e\), \(I\) contains every inertia group of
\(\pi\). Hence \(E/I\to\bP^1_{\overline{\bK}}\) is unramified and has degree one. Thus \(\deg\pi=\vert I\vert=e\).

We can regard \(\overline{\bK}(z)\) as a subfield of \(\overline{\bK}(E)\) via \(\pi^*\). By Kummer
theory we have \(\overline{\bK}(E)=\overline{\bK}(z,w)\) where \(w^e=a(z)\) for some \(a\in \overline{\bK}(z)^\times\).
Note that \(\gcd(e,\operatorname{ord}_y(a))=e/\nu(y)\) at every \(y\).
In particular, \(\operatorname{ord}_{y_0}(a)\) is a unit modulo \(e\).
As \(e\in\{2,3,4,6\}\), this unit is \(1\) or \(-1\) modulo \(e\).
Since \(w^{-1}\) also generates the extension and
\((w^{-1})^e=a^{-1}\), we may assume that
\(\operatorname{ord}_{y_0}(a)\equiv1\pmod e\).

For \(y\in S\), let \(r_y\) be the least positive residue of
\(\operatorname{ord}_y(a)\) modulo \(e\). Then \(r_{y_0}=1\) and
\(r_y\geq e/\nu(y)\) because \(\gcd(e,r_y)=e/\nu(y)\).
The fact that the orders of \(a\) sum to zero and are divisible by \(e\) outside
\(S\) implies that \(\sum_{y\in S}r_y\) is divisible by \(e\).
If \(\vert S\vert=3\), then this sum is positive and at most \(1+2(e-1)<2e\).
It therefore equals \(e=\deg D=\sum_{y\in S}e/\nu(y)\), so every \(r_y\) attains its lower bound.
If \(\vert S\vert=4\), then \(e=2\) and each residue is \(1\).
Thus \(\operatorname{ord}_y(a)\equiv e/\nu(y)\pmod e\) for every
\(y\in\bP^1(\overline{\bK})\).

Let \(x\) be the standard affine coordinate on the target of \(\pi^\eta\). We use the same notation for its pullback to \(E^\eta\).
By \S\ref{subsec:field-twist-functor}, \(\overline{\bK}(E^\eta)=\overline{\bK}(x,t)\) with
\(t^e=a^\eta(x)\), where \(a^\eta\) is obtained by applying \(\eta\)
to the coefficients of \(a\).
For \(P\in\bP^1(\overline{\bK})\), let \(P^\eta\) be its base change along \(\eta\)
and let \(Q=c_{\bP^1}^\eta(P^\eta)=\eta(P)\).
By Definition~\ref{def:orbifold-twist}, the weight of \(P^\eta\) in \(\mathcal O^\eta\) is \(\nu(P)\). Since \(u\circ c_{\bP^1}^\eta\) is a covering map of orbifolds, we have \(\nu(u(Q))=(\deg_Q u)\nu(P)\). Since \(Q=\eta(P)\), we also have \(\operatorname{ord}_Q(a^\eta)=\operatorname{ord}_P(a)\). Consequently,
\[
  \operatorname{ord}_Q(a\circ u)
  =(\deg_Q u)\operatorname{ord}_{u(Q)}(a)
  \equiv \frac{e}{\nu(P)}
  \equiv \operatorname{ord}_Q(a^\eta)\pmod e .
\]
As \(P\) varies, \(Q\) ranges over \(\bP^1(\overline{\bK})\). Thus
\(\operatorname{div}((a\circ u)/a^\eta)=eB\) for a degree-zero
divisor \(B\) on \(\bP^1_{\overline{\bK}}\). Since \(B\) is principal and every
nonzero constant in \(\overline{\bK}\) is an \(e\)-th power,
\((a\circ u)/a^\eta=q^e\) for some \(q\in \overline{\bK}(x)^\times\).

Now we have \((q(x)t)^e=a(u(x))\). Since \(u\) is nonconstant, the assignments
\(z\mapsto u(x)\) and \(w\mapsto q(x)t\) define a \(\overline{\bK}\)-embedding
\(\overline{\bK}(E)\to \overline{\bK}(E^\eta)\). The corresponding finite morphism of curves
\(U:E^\eta\to E\) over \(\overline{\bK}\) satisfies \(\pi\circ U=u\circ\pi^\eta\) because both sides pull \(z\) back to \(u(x)\).
If \(U_1,U_2\) are two such lifts, then both pull \(w^e\) back to
\(a(u(x))\). Hence \(U_2^*w=\zeta U_1^*w\) for a unique \(e\)-th root of unity \(\zeta\in \overline{\bK}\). The \(\overline{\bK}(z)\)-automorphism of \(\overline{\bK}(E)\) sending \(w\) to \(\zeta w\) defines a deck transformation \(\gamma\) of \(\pi\). As \(z,w\) generate \(\overline{\bK}(E)\), this is the unique deck
transformation satisfying \(U_2=\gamma\circ U_1\).
\end{proof}

\begin{cor}\label{cor:parabolic-orbifold-cyclic-cover-lifts}
Let \(\overline{\bK}\) be an algebraically closed field of characteristic zero and let \(\mathcal O\) be a parabolic orbifold without punctures on \(\bP^1_{\overline{\bK}}\). Let \(\pi:E\to\bP^1_{\overline{\bK}}\)
be a cyclic Galois cover over \(\overline{\bK}\) from an elliptic curve such that \(\pi:(E,1)\to\mathcal O\) is a covering map of orbifolds.
If \(R:\mathcal O\to\mathcal O\) is a covering map of orbifolds over \(\overline{\bK}\), then there exists a finite morphism of curves
\(A:E\to E\) over \(\overline{\bK}\) such that \(\pi\circ A=R\circ\pi\).
If \(A_1,A_2:E\to E\) are two such lifts, then \(A_2=\gamma\circ A_1\)
for a unique \(\gamma\in\Aut(E/\bP^1_{\overline{\bK}})\).
\end{cor}

\begin{proof}
Take \(\eta=\operatorname{id}_{\overline{\bK}}\). By
Definition~\ref{def:orbifold-twist}, \(c_{\bP^1}^\eta\) preserves
the weights, so \(R\circ c_{\bP^1}^\eta:\mathcal O^\eta\to\mathcal O\)
is a covering map of orbifolds. Apply
Lemma~\ref{lem:parabolic-orbifold-twisted-lift} with \(u=R\).
The canonical \(\overline{\bK}\)-isomorphism \(\epsilon_E:E^\eta\to E\)
of \S\ref{subsec:field-twist-functor} satisfies
\(\pi^\eta=\pi\circ\epsilon_E\). Thus \(U\mapsto U\circ\epsilon_E^{-1}\)
is a bijection from the lifts in the lemma to the lifts of \(R\) through \(\pi\), and it commutes with postcomposition by deck transformations of \(\pi\).
\end{proof}

We establish the following uniform bound for the field of definition of the coordinate change.  
\begin{lem}\label{lem:degree-splitting-coordinate}
Let \(\mathcal O=(\mathbb{P}^1_{\bK},\nu)\) and
\(\mathcal O_0=(\mathbb{P}^1_{\bK},\nu_0)\) be two parabolic orbifolds
defined over \(\bK\). Suppose that the support of \(\nu\) contains at
least three geometric points and that \(\mathcal O_{\overline{\bK}}\)
and \((\mathcal O_0)_{\overline{\bK}}\) are isomorphic.
If \(M\in\operatorname{PGL}_2(\overline{\bK})\) satisfies
\((M^*\nu_0)_{\overline{\bK}}=\nu_{\overline{\bK}}\), then the field of definition of $M$ satisfies
\[
  [\bK(M):\bK]\leq 12.
\]
\end{lem}

\begin{proof}
Consider
\[
  G_0:=\operatorname{Aut}_{\overline{\bK}}
  (\mathbb P^1_{\overline{\bK}},\nu_0)
  =\left\{U\in\operatorname{PGL}_2(\overline{\bK})\mid U^*\nu_0=\nu_0\right\}.
\]
We first show that the Galois orbit of \(M\) is controlled by \(G_0\).
For every \(\gamma\in\operatorname{Gal}(\overline{\bK}/\bK)\), both \(\nu\) and \(\nu_0\) are fixed by \(\gamma\), because they are defined over \(\bK\). Thus both \(M\) and \(M^\gamma\) are isomorphisms from
\(\mathcal O_{\overline{\bK}}\) to \((\mathcal O_0)_{\overline{\bK}}\).
It follows that \(M\circ(M^\gamma)^{-1}\) is an automorphism of \((\mathcal O_0)_{\overline{\bK}}\). Hence \(M\circ(M^\gamma)^{-1}\in G_0\).
Note that the Galois orbit of \(M\) injects into \(G_0\). Thus
\[
  [\bK(M):\bK]
  =\left\vert\left\{M^\gamma\mid
    \gamma\in\operatorname{Gal}(\overline{\bK}/\bK)\right\}\right\vert
  \leq\vert G_0\vert.
\]

It remains to bound \(\vert G_0\vert\). Consider the signature of
a parabolic orbifold on \(\mathbb P^1_{\overline{\bK}}\).
If the signature is one of
\((3,3,3)\), \((2,4,4)\) and \((2,3,6)\), the automorphism groups
have orders \(6\), \(2\), and \(1\), respectively. For signature \((2,2,\infty)\), every element of \(G_0\) fixes the puncture and is determined by its permutation of the two points of weight \(2\), so \(\vert G_0\vert\leq 2\). For signature \((2,2,2,2)\), the group \(G_0\) is the M\"obius stabilizer of an unordered set of four points. By the standard cross-ratio calculation, its order is \(4\), \(8\), or \(12\), according to whether the four points are general, harmonic, or equianharmonic. Thus, in every case, \(\vert G_0\vert\leq 12\). 
\end{proof}

\subsection{Twisted Latt\`es pairs}\label{subsec:twisted-lattes-pairs} 

Let \(E/\bK\) be an elliptic curve, let \(\Omega\leq\Aut_\bK(E)\) be a finite subgroup, and assume that the categorical quotient \(E/\Omega\) is $\bK$-isomorphic to \(\bP^1_\bK\). Let 
\[q:E\to E/\Omega\]
be the quotient morphism, fix an isomorphism 
\[\iota:E/\Omega\xrightarrow{\sim}\bP^1_\bK,\] 
and set \(\pi=\iota\circ q\).  For \(\eta\in\Aut(\bK)\), the raw twists (see \S\ref{subsec:field-twist-functor}) of the elements of \(\Omega\) act on \(E^\eta\); this action is denoted
\(\Omega^\eta_{\operatorname{raw}}\). Recall from \S\ref{subsec:standard-P1-twist} that the target-normalized twist \[\pi^\eta:E^\eta\to\bP^1_\bK\] 
is a categorical quotient of \(E^\eta\) by \(\Omega^\eta_{\operatorname{raw}}\), see Lemma~\ref{prop:twist-quotient-compatibility}.

An affine isogeny \(A:E^\eta\to E\) is called \emph{\((\eta,\Omega)\)-admissible} if
\(\pi\circ A\) is invariant under \(\Omega^\eta_{\operatorname{raw}}\).  By the
quotient property of \(\pi^\eta\), this is equivalent to the existence
of a unique rational map \(L_A\in\bK(z)\) such that
\[
  \pi\circ A=L_A\circ\pi^\eta .
\]
Moreover, \(\deg L_A=\deg A\).

\begin{rem}\label{rem:twisted-lattes-coordinate-dependence}
Let \(\iota':E/\Omega\xrightarrow{\sim}\bP^1_\bK\) be another \(\bK\)-isomorphism, and let \(M=\iota'\circ\iota^{-1}\in\PGL_2(\bK)\).
For an \((\eta,\Omega)\)-admissible affine isogeny \(A:E^\eta\to E\), let \(L'_A\) be the rational map induced by \(A\) using \(\iota'\).
Since \(\iota'\circ q=M\circ\pi\), we have \((\iota'\circ q)^\eta=M^\eta\circ\pi^\eta\) by Lemma~\ref{lem:normalized-twist-identities}.
Hence
\[
  L'_A\circ M^\eta\circ\pi^\eta
  =\iota'\circ q\circ A
  =M\circ L_A\circ\pi^\eta.
\]
Since \(\pi^\eta\) is surjective, we obtain \(L'_A=M\circ L_A\circ(M^\eta)^{-1}\).
By Remark~\ref{rem:normalized-twist-P1}, \(M^\eta\) is obtained by applying \(\eta\) to the coefficients of \(M\). Thus \((M^\eta)^{-1}\circ\eta=\eta\circ M^{-1}\), and consequently
\[
  L'_A\circ\eta=M\circ L_A\circ\eta\circ M^{-1}.
\]
In particular, the conjugacy class of the twisted rational map \((L_A,\eta)\) is independent of the choice of \(\iota\).
\end{rem}

\begin{rem}\label{rem:admissibility condition}
The admissibility condition also has an equivalent equivariant interpretation. Let \(A:E^\eta\to E\) be an \((\eta,\Omega)\)-admissible affine isogeny,
and let \(\omega\in\Omega^\eta_{\operatorname{raw}}\). Then \(A\circ\omega=\omega'\circ A\) for some \(\omega'\in\Omega\).
Indeed, \(\pi\circ A\circ\omega=\pi\circ A\) by admissibility.
Since the points in each geometric fiber of \(\pi\) form an \(\Omega\)-orbit, the image of \((A,A\circ\omega):E^\eta\to E\times E\) lies in the union of the graphs of the elements of \(\Omega\). As \(E^\eta\) is irreducible, the image lies in one of these graphs. 
\end{rem}

The following proposition gives a criterion for the commutation  of twisted Latt\`es pairs. Recall the morphism $\theta$ in Lemma \ref{lem:theta-isomorphism}.

\begin{prop}\label{prop:euclidean-twisted-pairs}
Let \(\sigma,\tau\in\Aut({\bK})\) commute.  Let \(A:E^\sigma\to E\) and
\(B:E^\tau\to E\) be $(\sigma,\Omega)$-admissible and $(\tau,\Omega)$-admissible affine isogenies, respectively. Then the twisted rational maps \((L_A,\sigma)\) and \((L_B,\tau)\) commute if and only if there is \(\omega_0\in\Omega\) such that
\begin{equation}\label{eq:twisted-pair-flat-formula-1}
 A\circ B^\sigma_{\operatorname{raw}}\circ\theta_{\sigma,\tau,E}^{-1}
  =
  \omega_0\circ B\circ A^\tau_{\operatorname{raw}}\circ
  \theta_{\tau,\sigma,E}^{-1}
\end{equation}
as morphisms \(E^{\sigma\tau}\to E\).
\end{prop}

\begin{proof}
By Lemma~\ref{lem:normalized-twist-identities}, the equations 
\(\pi\circ A=L_A\circ\pi^\sigma,
\pi\circ B=L_B\circ\pi^\tau\) imply
\begin{equation}\label{eq:twisted-pair-flat-formula-2}
\pi^\sigma\circ B^\sigma_{\operatorname{raw}}\circ\theta_{\sigma,\tau,E}^{-1}
  =L_B^\sigma\circ\pi^{\sigma\tau},
  \qquad
  \pi^\tau\circ A^\tau_{\operatorname{raw}}\circ\theta_{\tau,\sigma,E}^{-1}
  =L_A^\tau\circ\pi^{\sigma\tau}.
\end{equation}

Suppose first that \eqref{eq:twisted-pair-flat-formula-1} holds for some
\(\omega_0\in\Omega\). Composing both sides on the left with \(\pi\) and using \(\pi\circ\omega_0=\pi\), \eqref{eq:twisted-pair-flat-formula-2}
and the surjectivity of \(\pi^{\sigma\tau}\), we obtain \(L_A\circ L_B^\sigma=L_B\circ L_A^\tau.\) 
By Proposition~\ref{prop:basic-commuting-equation},
the twisted rational maps \((L_A,\sigma)\) and \((L_B,\tau)\) commute.

Conversely, suppose \((L_A,\sigma)\) and \((L_B,\tau)\) commute.
By Proposition~\ref{prop:basic-commuting-equation} and
\eqref{eq:twisted-pair-flat-formula-2}, we obtain
\[
  \pi\circ A\circ B^\sigma_{\operatorname{raw}}\circ\theta_{\sigma,\tau,E}^{-1}
  =
  \pi\circ B\circ A^\tau_{\operatorname{raw}}\circ\theta_{\tau,\sigma,E}^{-1}.
\]
Thus the  two morphisms from \(E^{\sigma\tau}\) to \(E\) have the same composition with $\pi$, and therefore define a morphism from \(E^{\sigma\tau}\) to the reduced fiber product of \(\pi\) with itself.  Since this fiber product is the union of the graphs of the elements of \(\Omega\) and
\(E^{\sigma\tau}\) is irreducible, its image must be contained in a single irreducible component, namely the graph of some element  \(\omega_0\in\Omega\).
Hence \eqref{eq:twisted-pair-flat-formula-1} holds, which proves the converse implication.
\end{proof}

Recall from \S\ref{subsec:parabolic-orbifolds-and-image-fields} that a
nonconstant twisted rational map \((u,\eta)\) over \(\bK\) covers an
orbifold \(\mathcal O\) on \(\bP^1_{\bK}\) if
\(u\circ c_{\bP^1}^\eta:\mathcal O^\eta\to\mathcal O\) is a covering
map of orbifolds. Here \(c_{\bP^1}^\eta:(\bP^1_{\bK})^\eta\to\bP^1_{\bK}\)
is the canonical \(\bK\)-isomorphism of Lemma~\ref{lem:standard-X-normalized-twist}.

\begin{prop}\label{prop:parabolic-coverings-twisted-lattes}
Let \((f,\sigma)\) and \((g,\tau)\) be commuting twisted rational maps of degrees greater than one over an algebraically closed field \(\overline{\bK}\) of characteristic zero. If both maps cover the same
parabolic orbifold \(\mathcal O\) with finite weights on
\(\bP^1_{\overline{\bK}}\), then they form a commuting twisted Latt\`es pair.
\end{prop}

\begin{proof}
By Lemma~\ref{lem:parabolic-orbifold-twisted-lift}, there is a cyclic
Galois cover \(\pi:E\to\bP^1_{\overline{\bK}}\) from an elliptic curve
such that \(\pi:(E,1)\to\mathcal O\) is a covering map of orbifolds.
Let \(\Omega=\Aut(E/\bP^1_{\overline{\bK}})\). Then \(\pi\) induces an isomorphism \(E/\Omega\simeq\bP^1_{\overline{\bK}}\).
Applying Lemma~\ref{lem:parabolic-orbifold-twisted-lift} to \((f,\sigma)\) and \((g,\tau)\) with \(\pi\),
we obtain finite morphisms \(A:E^\sigma\to E\) and \(B:E^\tau\to E\) such that \(\pi\circ A=f\circ\pi^\sigma\) and \(\pi\circ B=g\circ\pi^\tau\).

Both \(A\) and \(B\) are affine isogenies because a finite morphism between elliptic curves is an isogeny followed by a translation \cite[Theorem~III.4.8]{SilvermanEllipticCurves}. Thus \(A\) and \(B\) are admissible with \(L_A=f\) and \(L_B=g\). Since \((f,\sigma)\) and \((g,\tau)\) commute, we have 
\(\sigma\tau=\tau\sigma\) by Proposition~\ref{prop:basic-commuting-equation}.
By Proposition~\ref{prop:euclidean-twisted-pairs}, there is an \(\omega_0\in\Omega\) satisfying \eqref{eq:twisted-pair-flat-formula-1}.
Hence \((f,\sigma)\) and \((g,\tau)\) form a commuting twisted Latt\`es pair.
\end{proof}

\section{Proof of  Theorem~\ref{mainthm:main-twisted-classification}}\label{sec:proof-thmB}

\begin{lem}\label{lem:dickson-polynomial-square}
Let \(k\) be a field of characteristic zero, let \(a,b\in k^\times\),
and let \(R\in k[z]\) have degree \(d>1\) and leading coefficient \(c\).
If \(R(z)^2-4b=(z^2-4a)H(z)^2\) for some \(H\in k[z]\), then \(R=c\mathfrak D_d(z,a)\) is a Dickson polynomial and \(b=c^2a^d\).
\end{lem}

\begin{proof}
For an indeterminate \(u\), consider the two Laurent polynomials
\[
  \frac{R(u+a/u)\pm(u-a/u)H(u+a/u)}{2}.
\]
Since \((u+a/u)^2-4a=(u-a/u)^2\), their product is \(b\).
They are therefore units in \(k[u,u^{-1}]\) and hence Laurent monomials
with opposite exponents. As their sum \(R(u+a/u)\) has highest term \(cu^d\), one of them is \(cu^d\). As the substitution \(u\mapsto a/u\) interchanges them, the other one is \(c(a/u)^d\). Thus \(b=c^2a^d\) and \(R(u+a/u)=c(u^d+(a/u)^d)=c\mathfrak D_d(u+a/u,a)\) (see Remark~\ref{rem:Dickson-case-remark}). Since \(u+a/u\) is
transcendental over \(k\), we get \(R=c\mathfrak D_d(z,a)\).
\end{proof}

\begin{proof}[Proof of Theorem~\ref{mainthm:main-twisted-classification}]
Let \(F=(f,\sigma)\) and \(G=(g,\tau)\) be as in the theorem, with
\(m=\deg f\) and \(n=\deg g\).
Suppose first that \(F\) and \(G\) cover a common parabolic orbifold
\(\mathcal O\). If all its weights are finite, then \textup{(3)} holds by
Proposition~\ref{prop:parabolic-coverings-twisted-lattes}.

If \(\mathcal O\) has a puncture, its signature is
\((\infty,\infty)\) or \((2,2,\infty)\) by
Lemma~\ref{lem:parabolic-orbifold-signatures}. Let \(M\in\PGL_2(\overline{\bK})\)
send the punctures to \(0,\infty\) in the first case, and the puncture
to \(\infty\) and the two points of weight \(2\) to \(2,-2\) in the
second case. Let \(f_0=M\circ f\circ(M^\sigma)^{-1}\) and
\(g_0=M\circ g\circ(M^\tau)^{-1}\). By the product formula for twisted rational maps in
\S\ref{sec:twisted-semigroup-and-basic-properties}, conjugation by \((M,\Id)\) sends \(F\) to \((f_0,\sigma)\) and \(G\) to \((g_0,\tau)\).
Let \(\mathcal O_0=(M^{-1})^*\mathcal O\), so that the weight of \(M(x)\)
in \(\mathcal O_0\) is the weight of \(x\) in \(\mathcal O\) for every
\(x\in\bP^1(\overline{\bK})\). The maps \(M:\mathcal O\to\mathcal O_0\) and
\(M^\sigma_{\operatorname{raw}}:\mathcal O^\sigma\to\mathcal O_0^\sigma\)
are isomorphisms of orbifolds. By the definition of \(M^\sigma\) preceding
Remark~\ref{rem:normalized-twist-P1}, we have
\[
  f_0\circ c_{\bP^1}^\sigma
  =M\circ(f\circ c_{\bP^1}^\sigma)\circ(M^\sigma_{\operatorname{raw}})^{-1}.
\]
Since \(f\circ c_{\bP^1}^\sigma:\mathcal O^\sigma\to\mathcal O\) is a covering,
so is \(f_0\circ c_{\bP^1}^\sigma:\mathcal O_0^\sigma\to\mathcal O_0\).
Likewise, \(g_0\circ c_{\bP^1}^\tau:\mathcal O_0^\tau\to\mathcal O_0\)
is a covering. The points of weight greater than one in \(\mathcal O_0\)
are \(0,\infty\) in the first case and \(2,-2,\infty\) in the second.
For \(\eta\in\{\sigma,\tau\}\), each of these points is fixed by \(\eta\),
so \(c_{\bP^1}^\eta:\mathcal O_0^\eta\to\mathcal O_0\) is an isomorphism
of orbifolds. Hence \(f_0\) and \(g_0\) are covering maps from
\(\mathcal O_0\) to itself.
Moreover, \(f_0\circ g_0^\sigma=g_0\circ f_0^\tau\) by
Proposition~\ref{prop:basic-commuting-equation}.

In the case of signature \((\infty,\infty)\), we have
\(f_0^{-1}(\{0,\infty\})=g_0^{-1}(\{0,\infty\})=\{0,\infty\}\).
Thus \(f_0=c_fz^{\epsilon m}\) and \(g_0=c_gz^{\delta n}\) for \(c_f,c_g\in\overline{\bK}^{\times}\) and \(\epsilon,\delta\in\{\pm1\}\). Comparing the coefficients of \(z^{\epsilon\delta mn}\) in
\(f_0\circ g_0^\sigma=g_0\circ f_0^\tau\), we obtain
\(c_f(\sigma(c_g))^{\epsilon m}=c_g(\tau(c_f))^{\delta n}\),
as required in \eqref{eq:theorem-b-power-forms}.

In the case of signature \((2,2,\infty)\), let \(h\) be either \(f_0\) or \(g_0\), and let \(d:=\deg h\). Since \(h^{-1}(\infty)=\{\infty\}\), \(h\) is a polynomial. The points \(2,-2\) map into \(\{2,-2\}\)
with local degree one. Every other preimage of \(2\) or \(-2\) has local degree two. Thus \(h(z)^2-4=(z^2-4)v(z)^2\) for some \(v\in\overline{\bK}[z]\). By Lemma~\ref{lem:dickson-polynomial-square} and the equality \(\mathfrak D_d(z,1)=T_d(z)\) (see Remark~\ref{rem:Dickson-case-remark}), we obtain \(h=\pm T_d\). Consequently \(f_0=\epsilon T_m\) and \(g_0=\delta T_n\) for \(\epsilon,\delta\in\{\pm1\}\). Recall also that \(T_m\circ T_n=T_n\circ T_m=T_{mn}\) and \(T_d(-z)=(-1)^dT_d(z)\).
The identity \(f_0\circ g_0^\sigma=g_0\circ f_0^\tau\) therefore reduces to \(\epsilon\delta^m=\delta\epsilon^n\), as required
in \eqref{eq:theorem-b-tchebyshev-forms}.

Suppose now that \(F\) and \(G\) cover no common parabolic orbifold. 
Let \(U=F^*\) and \(V=G^*\) be their pullbacks on \(\overline{\bK}(z)\).
By Proposition~\ref{prop:parabolic-orbifold-or-equal-image-fields}, there are positive integers \(r,s\), bounded in terms of \(m,n\), such that \(U^r\) and \(V^s\) have the same image. Taking the inverse of \(V^s\) on this image, we obtain an automorphism
\(W:=(V^s)^{-1}\circ U^r\) of \(\overline{\bK}(z)\). Define \(\rho:=\sigma^r\tau^{-s}\). We have \(W\vert_{\overline{\bK}}=\tau^s\sigma^{-r}=\rho^{-1}\). Since \(W(z)\) generates \(\overline{\bK}(z)\) over \(\overline{\bK}\), it has degree one. Hence \(H=((W(z))^\rho,\rho)\) is a degree-one twisted rational map with \(H^*=W\). By Lemma~\ref{lem:twisted-pullback},
\(V^s\circ W=U^r\) implies \(F^r=H\circ G^s\).
For \(T\in\{U,V\}\), as \(U,V\) commute, we have \(V^s\circ T\circ W=T\circ U^r =U^r\circ T=V^s\circ W\circ T\).
By injectivity of \(V^s\), we deduce that \(W\) commutes with \(U,V\), so \(H\) commutes with \(F\) and \(G\).

Suppose moreover that \(\rho\) has finite order \(t\).
Then \(H^t=(M,\Id)\) for some  \(M\in\PGL_2(\overline{\bK})\). Since \(H^t\) commutes with \(F\), we have \(M\circ f=f\circ M^\sigma\).
Let \(C\) be the set of critical points of \(f\) and let \(B=f(C)\).
The critical sets of \(M\circ f\) and \(f\circ M^\sigma\) are \(C\) and \((M^\sigma)^{-1}(C)\), respectively. Thus \(M^\sigma(C)=C\), so \(M\) permutes \(\sigma^{-1}(C)\). The branch values of the two compositions form the sets \(M(B)\) and \(B\), respectively, so \(M(B)=B\).

By Riemann--Hurwitz Theorem the total ramification of \(f\) is \(2m-2\), and each critical point contributes at most \(m-1\). If \(\sigma^{-1}(C)\cup B\) had at most two points, \(f\) would have exactly two critical points, both totally ramified.  Hence \(B=\sigma^{-1}(C)\) and \(f^{-1}(B)=C=\sigma(B)\).
Then \(F\) would cover the orbifold with punctures at the two points of \(B\) and weight one elsewhere, since \(f\) is unramified outside \(C\). By Lemma~\ref{lem:parabolic-orbifold-determined-by-covering}, \(G\) would also cover this parabolic orbifold, contrary to the assumption that \(F\) and \(G\) cover no common parabolic orbifold. Thus
\(\sigma^{-1}(C)\cup B\) contains at least three points. Since \(M\) permutes this finite set, some positive power \(M^l\) fixes it pointwise.
Hence \(M^l=\Id\). Let \(j=tl\). Then \(H^j=\Id\), and since \(H\) commutes with \(G\), we obtain
\(F^{rj}=(H\circ G^s)^j=G^{sj}\).

In case \textup{(4)} of Theorem~\ref{mainthm:main-twisted-classification} we have \(m^r=n^s\). Hence if \(m\) and \(n\) are multiplicatively independent, one of \textup{(1)}--\textup{(3)} holds.
\end{proof}

\section{Commuting skew products}\label{sec:commuting-skew-products}

Let \(X\) be a smooth projective connected curve over \(\bC\), and let \(F=\bC(X)\) be its function field. Fix an affine coordinate \(z\) on \(\bP^1_\bC\). As in Definition~\ref{def:classes}, we write a dominant rational skew product on \(X\times\bP^1_\bC\) in the form
\(\Phi(x,z)=(p(x),f(x,z))\), where \(p:X\to X\) is a nonconstant morphism and \(f\in F(z)\) is nonconstant in \(z\).

\subsection{From skew products to twisted rational maps}
\label{subsec:skew-products-twisted-convention}

For a nonconstant morphism \(p:X\to X\), let \(p^*:F\to F\) be the pullback given by \(p^*(h)=h\circ p\). For \(u\in F(z)\), recall that \(u^{p^*}\) is the rational function obtained by applying \(p^*\) to
the coefficients of \(u\) and fixing \(z\) (see \S~\ref{sec:functoriality}).

The following lemma is immediate:
\begin{lem}\label{lem:skew-product-commuting-equation}
Let \(\Phi=(p,f)\) and \(\Psi=(q,g)\) be dominant rational skew products
on \(X\times\bP^1_\bC\). Then \(\Phi\) and \(\Psi\) commute if and only
if \(p\circ q=q\circ p\) on \(X\) and
\begin{equation}\label{eq:skew-product-fiber-commutation}
  f^{q^*}\circ g=g^{p^*}\circ f \qquad\text{in }F(z).
\end{equation}
\end{lem}

Fix \(a\in X(\bC)\) and a local holomorphic coordinate \(t\) at \(a\). Consider the field of Puiseux series
\[
  \sK:=\bigcup_{N\geq1}\bC((t^{1/N})),
\]
equipped with the valuation \(v_t\) normalized by \(v_t(t)=1\).
We denote by 
\[
\iota_a:F\hookrightarrow \sK
\]  
the Laurent series embedding at \(a\) which sends each rational function to its Laurent expansion in \(t\) at \(a\).

\begin{defi}\label{defi:compatible-puiseux-datum}
Let \(p,q:X\to X\) be nonconstant commuting morphisms. A \emph{compatible Puiseux datum} for \(p,q\) is a tuple \((a,t,\iota,\sigma,\tau)\), where \(a\in X(\bC)\), \(t\) is a local holomorphic coordinate at \(a\), \(\iota:F\hookrightarrow \sK\) is the Laurent expansion embedding at \(a\), and \(\sigma,\tau\in\Aut_\bC(\sK)\), such that
\[
  p(a)=q(a)=a,\qquad
  \sigma\tau=\tau\sigma,\qquad
  \sigma\circ\iota=\iota\circ p^*,\qquad
  \tau\circ\iota=\iota\circ q^* .
\]
\end{defi}

Let \(\Phi=(p,f)\) and \(\Psi=(q,g)\) be dominant rational skew products on \(X\times\bP^1_\bC\). For positive integers \(r,s\), we will write
\[
  \Phi^{\circ r}(x,z)=\big(p^{\circ r}(x),f_r(x,z)\big),\qquad
  \Psi^{\circ s}(x,z)=\big(q^{\circ s}(x),g_s(x,z)\big).
\]
The fiber functions \(f_r,g_s\in F(z)\) are determined by \(f_1:=f\), \(g_1:=g\), and
\[
  f_{r+1}:=f^{(p^{\circ r})^*}\circ f_r,\qquad
  g_{s+1}:=g^{(q^{\circ s})^*}\circ g_s.
\]
The rest of the subsection is devoted to the proof of:
\begin{thm}\label{cor:iterated-skew-products-give-twisted-pairs} 
Let \(\Phi(x,z)=(p(x),f(x,z)), \Psi(x,z)=(q(x),g(x,z))\) be commuting dominant rational skew products, such that \(p\) and \(q\) have a common periodic point $a$ in \(X(\bC)\). Then there exist positive integers \(r,s\) and a compatible Puiseux datum \((a,t,\iota,\sigma,\tau)\) for the iterates \(p^{\circ r}\) and \(q^{\circ s}\) such that 
\[ 
\bigl(\iota(f_r)^{\sigma^{-1}},\sigma^{-1}\bigr), \qquad \bigl(\iota(g_s)^{\tau^{-1}},\tau^{-1}\bigr) 
\] 
are commuting twisted rational maps over \(\sK\). 
\end{thm} 

We first present the following consequences of Deschamps's description of continuous automorphisms of Puiseux fields
\cite[Lem.~4, Prop.~8, Rem.~after Prop.~8, and Th.~10]{Deschamps}:
\begin{lem}\label{lem:deschamps-puiseux-facts}
The following hold.
\begin{enumerate}
\item If \(R\in\Aut_\bC(\sK)\) is continuous, then for every \(N\geq1\) and every element \(\sum_{k\geq k_0} a_k t^{k/N}\in\bC(\!(t^{1/N})\!)\), 
\[
  R\left(\sum_{k\geq k_0} a_k t^{k/N}\right)
  =
  \sum_{k\geq k_0} a_k R(t^{1/N})^k .
\]

\item An automorphism \(A\in\Aut(\sK)\) fixing every element of \(\bC(\!(t)\!)\) is uniquely determined by a sequence \((\zeta_n)_{n\geq1}\) such that
\[
  \zeta_n\in\bC^\times,\qquad \zeta_n^n=1,\qquad \zeta_{mn}^m=\zeta_n
\]
for all \(m,n\geq1\), via the rule \(A(t^{1/n})=\zeta_n t^{1/n}\). 
Conversely, every such sequence defines an element of \(\Aut_{\bC(\!(t)\!)}(\sK)\).

\item If \(h\in \sK^\times\) satisfies \(v_t(h)>0\), then there exists a continuous automorphism \(R\in\Aut_\bC(\sK)\) such that \(R(t)=h\).
\end{enumerate}
\end{lem}

\begin{lem}\label{lem:local-puiseux-commuting-after-iteration}
Let \(\varphi,\psi:\bC(\!(t)\!)\hookrightarrow\bC(\!(t)\!)\) be commuting \(\bC\)-embeddings such that \(\varphi(t),\psi(t)\in t\bC[\![t]\!]\). 
\begin{enumerate}
\item If \(v_t(\varphi(t))=v_t(\psi(t))=1\), then there are commuting automorphisms \(S,T\in\Aut_\bC(\sK)\) such that
\(S\vert_{\bC(\!(t)\!)}=\varphi\) and \(T\vert_{\bC(\!(t)\!)}=\psi\). 
\item If \(v_t(\psi(t))=d>1\), then there are commuting automorphisms \(S,T\in\Aut_\bC(\sK)\) such that
\(S\vert_{\bC(\!(t)\!)}=\varphi^{\circ{(d-1)}}\) and \(T\vert_{\bC(\!(t)\!)}=\psi\).
\end{enumerate}
\end{lem}
\begin{proof}
Denote \(e=v_t(\varphi(t))\) and \(d=v_t(\psi(t))\). 
We  first consider the case where \(e=d=1\). Then \(\varphi\) and \(\psi\) are automorphisms of \(\bC(\!(t)\!)\). We write 
\[\varphi(t)=a t u(t),\qquad \psi(t)=b t v(t),\] 
where \(a,b\in\bC^\times\) and \(u(0)=v(0)=1\).

For all \(N\geq1\), choose \(a_N,b_N\in\bC^\times\) such that 
\[a_N^N=a, \qquad b_N^N=b, \qquad a_{MN}^M=a_N, \qquad b_{MN}^M=b_N.\]
For \(w(t)\in1+t\bC[\![t]\!]\), let \(w(t)^{1/N}\) denote the principal \(N\)-th root, i.e.\ the unique element of \(1+t\bC[\![t]\!]\) whose \(N\)-th power is \(w(t)\). On \(\bC(\!(t^{1/N})\!)\), define automorphisms extending \(\varphi\) and \(\psi\) by
\[
  t^{1/N}\mapsto a_Nt^{1/N}u(t)^{1/N},
  \qquad
  t^{1/N}\mapsto b_Nt^{1/N}v(t)^{1/N}.
\]
Since the images of \(t^{1/N}\) are again uniformizers of \(\bC(\!(t^{1/N})\!)\), these substitutions define automorphisms of \(\bC(\!(t^{1/N})\!)\). The choices are compatible when \(N\) varies, hence they define automorphisms \(S,T\in\Aut_\bC(\sK)\). 

The relation \(\varphi\circ\psi=\psi\circ\varphi\) implies
\[
  u(t)\varphi(v(t))=v(t)\psi(u(t)).
\]
For every \(N\geq1\), the automorphisms \(ST\) and \(TS\) agree on \(\bC(\!(t)\!)\). Since \(S\) sends principal \(N\)-th roots to principal \(N\)-th roots, their values on \(t^{1/N}\) are
\[
  a_Nb_Nt^{1/N}\bigl(u(t)\varphi(v(t))\bigr)^{1/N},
  \qquad
  a_Nb_Nt^{1/N}\bigl(v(t)\psi(u(t))\bigr)^{1/N}.
\]
These coincide by the preceding identity and by uniqueness of principal \(N\)-th roots. So \(S\) and \(T\) commute and Statement (1) holds. 

We now consider the case \(d>1\). By Lemma~\ref{lem:deschamps-puiseux-facts}, we can take extensions \(S,T\in\Aut_\bC(\sK)\) of \(\varphi,\psi\). Let \(\Gamma\) be the group of \(\bC(\!(t)\!)\)-automorphisms of \(\sK\). By Lemma~\ref{lem:deschamps-puiseux-facts}, every element \(A\in\Gamma\) corresponds to a compatible sequence \((\zeta_N)_{N\geq1}\) satisfying
\[
  \zeta_N\in\bC^\times,\qquad
  \zeta_N^N=1,\qquad
  \zeta_{MN}^M=\zeta_N
\]
for all \(M,N\geq1\), and acts by \(A(t^{1/N})=\zeta_Nt^{1/N}\). 

From now we will write the law of the abelian group $\Gamma$ additively: if \(A\) corresponds to \((\zeta_N)_{N\geq1}\), then \(mA\) corresponds to \((\zeta_N^m)_{N\geq1}\).

Suppose that \(R\in\Aut_\bC(\sK)\) extends an embedding of \(\bC(\!(t)\!)\) such that 
\(v_t(R(t))=m\). Then for every \(A\in\Gamma\) we have \(A R=R(mA)\). Indeed, for each \(N\geq1\), the quotient
\(A(R(t^{1/N}))/R(t^{1/N})\) is an \(N\)-th root of unity because \(A\) fixes \(R(t)\). Note that the leading term of \(R(t^{1/N})\) is a nonzero complex multiple of \(t^{m/N}\), which \(A\) multiplies by \(\zeta_N^m\). Hence \(A(R(t^{1/N}))=\zeta_N^m R(t^{1/N})=R((mA)(t^{1/N}))\).

Since \(\varphi\circ\psi=\psi\circ\varphi\), the automorphisms \(TS\) and \(ST\) have the same restriction to \(\bC(\!(t)\!)\). Hence there exists \(C\in\Gamma\) such that \(TS=STC\). 
Let \(A,B\in\Gamma\). Using \(A T=T(dA)\), \(B S=S(eB)\), and \(TS=STC\), we obtain
\[
  (TB)(SA)=ST(C+eB+A),
  \qquad
  (SA)(TB)=ST(dA+B).
\]
Consequently, \(SA\) and \(TB\) commute if and only if in \(\Gamma\) we have
\[
  C+(1-d)A+(e-1)B=0.
\]
For any $r\ge 1$, the relation \(TS=STC\) implies
\[
  TS^r=S^rT(1+e+\cdots+e^{r-1})C .
\]
The same calculation, applied to the pair \(S^r,T\), shows that \(S^rA\) and \(TB\) commute if and only if
\begin{equation}\label{eq:Puiseux-commuting-formula-1}
(1+e+\cdots+e^{r-1})C+(1-d)A+(e^r-1)B=0 \in \Gamma.
\end{equation}

Let \(r:=d-1\). Then $r\geq 1$ because $d>1$. We claim that
\[
  \gcd(d-1,e^r-1)
  \mid
  1+e+\cdots+e^{r-1}.
\]
Indeed, if a prime \(\ell\mid d-1\) does not divide \(e-1\), this follows from \(e^r-1=(e-1)(1+e+\cdots+e^{r-1})\). If \(\ell\mid e-1\), it follows from the estimate
\[
  v_\ell(1+e+\cdots+e^{r-1})\geq v_\ell(r)=v_\ell(d-1).
\]
By Bezout's identity \((1+e+\cdots+e^{r-1})C\) can be written in the form
\[
  (d-1)A_0+(e^r-1)B_0
\]
for some \(A_0,B_0\in\Gamma\). We can choose \(A=A_0\) and \(B=-B_0\) so that \eqref{eq:Puiseux-commuting-formula-1} is satisfied. Then \(S^rA\) and \(TB\) are commuting automorphisms extending \(\varphi^{\circ r}\) and \(\psi\) respectively. Thus statement (2) holds. 
\end{proof}

\begin{proof}[Proof of Theorem~\ref{cor:iterated-skew-products-give-twisted-pairs}]
Let \(m,n\) be the periods of \(a\) under \(p,q\), so \(p^{\circ m}(a)=q^{\circ n}(a)=a\). Let \(t\) be a local holomorphic coordinate at \(a\), and let \(\iota=\iota_a:F\hookrightarrow\sK\) be
the Laurent series embedding. The Taylor expansions at \(a\) of \(t\circ p^{\circ m}\) and \(t\circ q^{\circ n}\) have positive order since the two morphisms are nonconstant and fix \(a\). Substitution of
these series for \(t\) defines continuous \(\bC\)-embeddings \(\varphi,\psi\) of \(\bC(\!(t)\!)\) into itself, respectively. By Lemma~\ref{lem:skew-product-commuting-equation}, \(p\) and \(q\) commute. Hence \(p^{\circ m}\) and \(q^{\circ n}\) commute, and so do
their pullbacks \(\varphi,\psi\).

Let \(e=v_t(\varphi(t))\) and \(d=v_t(\psi(t))\). Take
\((i,j)=(1,1)\) if \(e=d=1\), \((i,j)=(d-1,1)\) if \(d>1\), and \((i,j)=(1,e-1)\) if \(d=1<e\). By
Lemma~\ref{lem:local-puiseux-commuting-after-iteration}, there exist commuting automorphisms \(\sigma,\tau\) of \(\sK\) extending \(\varphi^{\circ i},\psi^{\circ j}\), respectively. In the last case we apply part~(2) of the lemma to \(\psi,\varphi\) in that order.

Set \(r:=mi\) and \(s:=nj\). For each \(h\in F\), \(\sigma(\iota(h))\) and \(\tau(\iota(h))\) are the Laurent expansions at \(a\) of \(h\circ p^{\circ r}\) and \(h\circ q^{\circ s}\).
Thus \((a,t,\iota,\sigma,\tau)\) is a compatible Puiseux datum for \(p^{\circ r},q^{\circ s}\).

Since \(\Phi^{\circ r}\) and \(\Psi^{\circ s}\) commute, by \eqref{eq:skew-product-fiber-commutation} we obtain
\[
  f_r^{(q^{\circ s})^*}\circ g_s
  =g_s^{(p^{\circ r})^*}\circ f_r \in F(z).
\]
We apply \(\iota\) to the coefficients and obtain
\[
  \iota(f_r)^\tau\circ\iota(g_s)
  =\iota(g_s)^\sigma\circ\iota(f_r) \in \sK(z).
\]
Now we apply \(\sigma^{-1}\tau^{-1}\) to the coefficients. As \(\sigma\) and \(\tau\) commute, we obtain
\[
  \iota(f_r)^{\sigma^{-1}}\circ
     \bigl(\iota(g_s)^{\tau^{-1}}\bigr)^{\sigma^{-1}}
  =
  \iota(g_s)^{\tau^{-1}}\circ
     \bigl(\iota(f_r)^{\sigma^{-1}}\bigr)^{\tau^{-1}}.
\]
By Proposition~\ref{prop:basic-commuting-equation}, the two twisted
rational maps in the statement commute.
\end{proof}

\begin{rem}\label{rem:compatible-puiseux-not-automatic} 
In Theorem~\ref{cor:iterated-skew-products-give-twisted-pairs}, compatible Puiseux data may not exist for the original pair \(p\) and \(q\). For example, let 
\[p(x)=x^3, \qquad q(x)=-x^5.\]
Then \(p\circ q=q\circ p\). At the common fixed point \(\infty\), with local coordinate \(t=1/x\), the local pullbacks are \(t\mapsto t^3\) and \(t\mapsto -t^5\). Suppose that commuting Puiseux extensions \(S,T\) existed. If \(u^2=t\), then \(S(u)=\alpha u^3\), with \(\alpha^2=1\), and \(T(u)=\beta u^5\), with  \(\beta^2=-1\). The equality \(ST(u)=TS(u)\) would force \(\beta^2=1\). This is a contradiction. The same argument applies at the common fixed point \(0\), using the local coordinate \(t=x\). Hence no Puiseux data exist for this pair.
\end{rem}

\subsection{Monomial case}
\label{subsec:nonsplit-monomial-case}
We write \(\bP^1_F=\operatorname{Proj}F[X,Y]\)
and use the affine coordinate \(z=Y/X\). Let \(D_{\operatorname{sp}}\) be the effective divisor on \(\bP^1_F\) defined by
\[D_{\operatorname{sp}}:XY=0.\]
For \(a\in F^\times\), let \(D_a\) denote  the effective degree-two divisor on \(\bP^1_F\) defined by the homogeneous equation
\[
D_a:Y^2-aX^2=0.
\] 
The divisor \(D_a\) splits over \(F\) if and only if \(a\in (F^\times)^2\). 
 
\begin{prop}\label{prop:nonsplit-monomial-skew-products}
Let \((p,f)\) and \((q,g)\) be commuting dominant rational skew products on \(X\times\bP^1_\bC\) of fiber degrees \(m,n>1\), respectively. Let \(a\) be a nonsquare in \(F=\bC(X)\) and let \(s\in\overline F\)
satisfy \(s^2=a\). Suppose that
\[
  f^*D_{p^*(a)}=mD_a,\qquad g^*D_{q^*(a)}=nD_a.
\]
Then we can write \(f(z)=\lambda A_f(z)/B_f(z)\)
and \(g(z)=\mu A_g(z)/B_g(z)\) as in
Definition~\ref{def:classes}\textup{(1)}, using \(s\) as the square root of \(a\) in both formulas. Here \(\lambda\) and \(\mu\) satisfy \(q^*(\lambda)\mu=p^*(\mu)\lambda\).
\end{prop}

\begin{proof}
Let \(L=F(s)\). Since \(f\) is surjective on \(\bP^1(\overline F)\), each root of \(z^2=p^*(a)\) has a preimage under \(f\). As \(f^*D_{p^*(a)}=mD_a\), every such preimage lies in \(\{s,-s\}\). Hence \(f(s)\) and \(f(-s)\) are the two distinct roots. Likewise, \(g(s)\) and \(g(-s)\) are the two distinct roots of \(z^2=q^*(a)\).
The nontrivial automorphism of the extension \(L/F\) sends \(s\) to \(-s\). As \(f,g\in F(z)\), it sends \(f(s)\) to \(f(-s)=-f(s)\) and \(g(s)\) to \(g(-s)=-g(s)\). Hence \(\lambda=f(s)/s\) and \(\mu=g(s)/s\) belong to \(F^\times\), also \(p^*(a)=\lambda^2a\) and \(q^*(a)=\mu^2a\). Thus \(p^*,q^*\) extend
to \(L\) respectively by \(p_L^*(s)=\lambda s\) and \(q_L^*(s)=\mu s\).
Evaluating \eqref{eq:skew-product-fiber-commutation} at \(s\), we obtain
\[
  q^*(\lambda)\mu s=f^{q^*}(g(s))=g^{p^*}(f(s))=p^*(\mu)\lambda s.
\]

Let us write \(f=\lambda A_f/B_f\) where \(A_f,B_f\in F[z]\) are coprime. By conjugation, \(f(-s)=-\lambda s\), and by \(f^*D_{p^*(a)}=mD_a\), \(f\) has local degree \(m\) at \(-s\). Hence
\(A_f(z)+sB_f(z)=k(z+s)^m\) for some \(k\in L^\times\), as in Definition~\ref{def:classes}\textup{(1)}.
Let \(M(z)=(z-s)/(z+s)\) and let \(\bar k\) be the conjugate of \(k\) over \(F\). Then
\[
  M^{p_L^*}(f(z))
  =\frac{A_f(z)-sB_f(z)}{A_f(z)+sB_f(z)}
  =\frac{\bar k}{k}M(z)^m.
\]
For \(g\) we similarly obtain the expression in
Definition~\ref{def:classes}\textup{(1)} with factor \(\mu\), and \(M^{q_L^*}(g(z))=C_gM(z)^n\) for some \(C_g\in L^\times\).
\end{proof}

\subsection{Dickson-Tchebyshev case}
\label{subsec:tchebyshev-dickson-case}

Dickson polynomials are generalization of Tchebyshev polynomials over a commutative ring introduced in \cite{Dickson}. 
For \(d\geq 0\), the Dickson polynomials  of the first kind \(\mathfrak D_d(z,a)\in\bZ[a,z]\) are defined recursively by
\begin{equation}\label{eq:dickson-recurrence}
  \mathfrak D_0(z,a)=2,\quad
  \mathfrak D_1(z,a)=z,\quad
  \mathfrak D_{d+1}(z,a)=z\mathfrak D_d(z,a)-a\mathfrak D_{d-1}(z,a).
\end{equation}
For \(d\geq1\), they admit the explicit expression 
\begin{equation*}
  \mathfrak D_d(z,a)
  =
  \sum_{i=0}^{\lfloor d/2\rfloor}
  \frac{d}{d-i}\binom{d-i}{i}(-a)^i z^{d-2i}.
\end{equation*} 
When \(a=1\), 
they specialize to the Tchebyshev polynomials: 
\[\mathfrak D_d(z,1)=T_d(z).\]

The identities in the following lemma are classical and  follow by induction from the recurrence \eqref{eq:dickson-recurrence}. We omit the routine verification.

\begin{lem}\label{lem:dickson-identities}
For \(d,e\geq1\), the following identities hold over \(\bZ\):
\begin{equation}\label{eq:dickson-functional-equation}
  \mathfrak D_d\left(u+\frac{a}{u},a\right)
  =
  u^d+\frac{a^d}{u^d},
\end{equation}
\begin{equation}\label{eq:dickson-composition-and-scaling}
  \mathfrak D_e(\mathfrak D_d(z,a),a^d)=\mathfrak D_{ed}(z,a),
  \qquad
  \mathfrak D_d(\rho z,\rho^2a)=\rho^d\mathfrak D_d(z,a).
\end{equation}
There is also a polynomial \(U_{d-1}(z,a)\in\bZ[a,z]\) such that
\begin{equation}\label{eq:dickson-branch-identity}
  \mathfrak D_d(z,a)^2-4a^d=(z^2-4a)U_{d-1}(z,a)^2 .
\end{equation}
\end{lem}

Recall from \S\ref{subsec:nonsplit-monomial-case} the divisor notation $D_a$ and the field $F=\bC(X)$.
\begin{lem}\label{lem:one-dickson-form}
Let \(\eta:F\to F\) be a \(\bC\)-embedding, let \(a\in F^\times\), and let
\(R\in F(z)\) have degree \(d>1\). The following conditions are equivalent.

\begin{enumerate}
\item One has \(R^*\infty=d\infty\), and there exists an effective divisor
\(E\) on \(\bP^1_F\) such that
\begin{equation}\label{eq:one-dickson-divisor-condition}
  R^*D_{4\eta(a)}=D_{4a}+2E.
\end{equation}

\item There exists \(c\in F^\times\) such that
\begin{equation*} 
  \eta(a)=c^2a^d,\qquad R=c\mathfrak D_d(z,a).
\end{equation*}
\end{enumerate}
\end{lem}

\begin{proof}
Assume that \textup{(1)} holds. Since \(R^*\infty=d\infty\), we have \(R\in F[z]\). Let \(c\) be the leading coefficient of \(R\).
By \eqref{eq:one-dickson-divisor-condition}, the quotient
\((R^2-4\eta(a))/(z^2-4a)\) is a polynomial in \(F[z]\) in which
every irreducible factor has even multiplicity. Moreover its leading coefficient is \(c^2\), so it is a square in \(F[z]\). Applying Lemma~\ref{lem:dickson-polynomial-square}, we obtain \(R=c\mathfrak D_d(z,a)\) and \(\eta(a)=c^2a^d\), as required in \textup{(2)}. 

Conversely, assume that statement (2) holds. Then \(R\in F[z]\), so \(R^*[\infty]=d[\infty]\).
Equation~\eqref{eq:dickson-branch-identity} yields 
\[ R^*D_{4\eta(a)}=D_{4a}+2E,\]
 where \(E\) defined by
\(U_{d-1}(z,a)=0\). So statement (1) holds. 
\end{proof}

\begin{prop}\label{prop:dickson-skew-products}
Let \(p,q:X\to X\) be commuting nonconstant morphisms. Let \(a\in F^\times\), let \(m,n>1\), and let \(f,g\in F(z)\) have degrees \(m,n\), respectively.
Then the following conditions are equivalent.

\begin{enumerate}
\item The maps satisfy 
\begin{equation}\label{eq:dickson-skew-commutation}
  f^{q^*}\circ g=g^{p^*}\circ f, \quad
  f^*\infty=m\infty,\quad g^*\infty=n\infty,
\end{equation}
and there exist effective divisors \(E_f,E_g\) on \(\bP^1_F\) such that
\begin{equation*}   f^*D_{4p^*(a)}=D_{4a}+2E_f,
  \qquad
  g^*D_{4q^*(a)}=D_{4a}+2E_g .
\end{equation*}

\item There exist \(c_f,c_g\in F^\times\) such that
\begin{align}
&  p^*(a)=c_f^2a^m,\quad q^*(a)=c_g^2a^n, 
\quad f=c_f\mathfrak D_m(z,a),
  \quad
  g=c_g\mathfrak D_n(z,a),  
   \label{eq:dickson-skew-parameters}
\\
&  q^*(c_f)c_g^m=p^*(c_g)c_f^n.\label{eq:dickson-skew-coefficients}
\end{align}
\end{enumerate}
\end{prop}

\begin{proof}
Assume that statement (1) holds. Applying Lemma~\ref{lem:one-dickson-form}  to \(f\) and \(g\) yields \eqref{eq:dickson-skew-parameters}. By \eqref{eq:dickson-composition-and-scaling}, we have 
\[f^{q^*}\circ g = q^*(c_f)c_g^m\mathfrak D_{mn}(z,a),\qquad g^{p^*}\circ f= p^*(c_g)c_f^n\mathfrak D_{mn}(z,a).\] 
Thus \eqref{eq:dickson-skew-commutation} is equivalent to \eqref{eq:dickson-skew-coefficients}. Hence statement (2) holds. 

Conversely, assume that statement (2) holds. Lemma~\ref{lem:one-dickson-form}, Equations \eqref{eq:dickson-composition-and-scaling}, and \eqref{eq:dickson-skew-coefficients} give the desired equations. Thus statement (1) follows. 
\end{proof}

\subsection{Weil Height and isotriviality}\label{subsec:lattes-skew-products-isotriviality}

Let \(p:X\to X\) be a nonconstant morphism. Fix \(a\in X(\bC)\) and a local holomorphic coordinate \(t\) at \(a\). Recall from
\S\ref{subsec:skew-products-twisted-convention} the Laurent series embedding \(\iota=\iota_a:F\hookrightarrow\sK\) at \(a\). Set
$$F_{\iota}:=\iota(F)$$
and let $\overline{F_{\iota}}$ be the algebraic closure of $F_{\iota}$ in $\sK$. 

We equip  \(\overline{F_\iota}\) with the standard Weil height, defined as follows. 
For \(u\in\overline{F_\iota}\), choose a finite extension \(L/F_\iota\) with \(u\in L\), and let \(C_L\) be the smooth projective curve over \(\bC\) whose function field is \(L\). If  \(u\not\in\bC\), then \(u\) can be thought of as a morphism \(u:C_L\to\bP^1_\bC\). We set 
\[ 
h_W(u):=\frac{\deg(u:C_L\to\bP^1_\bC)}{[L:F_\iota]}, 
\] 
with the convention \(h_W(u)=0\) when \(u\in\bC\). This quantity is independent of the choice of the finite extension \(L\). In particular, if \(X=\bP^1_\bC\) with affine coordinate \(x\) and \(u=\iota(P/Q)\), where \(P,Q\in\bC[x]\) are coprime, then
\[h_W(u)=\max\{\deg P,\deg Q\}.\] 

Since \(F\) is finite over \(p^*(F)\), the embedding
\(\iota\circ p^*\circ\iota^{-1}:F_\iota\to F_\iota\) extends to an automorphism of \(\overline{F_\iota}\). 
The following lemma describes the behavior of the Weil height under such an automorphism.
\begin{lem}\label{lem:height-scaling-under-base-map} 
Let \(p:X\to X\) be a nonconstant morphism of degree \(\delta\), and let
\(\sigma\in\Aut_\bC(\overline{F_\iota})\) be a field automorphism satisfing \(\sigma\circ\iota=\iota\circ p^*\). Then for every \(u\in\overline{F_\iota}\), 
\[ 
h_W(\sigma(u))=\delta h_W(u), \qquad h_W(\sigma^{-1}(u))=\delta^{-1}h_W(u). 
\] 
\end{lem}
\begin{proof} 
The assertion is clear if \(u\in\bC\). Assume that \(u\notin\bC\), and choose a finite extension \(L/{F_\iota}\) containing \(u\). Set \(F_\iota'=\sigma({F_\iota})\), \(L'=\sigma(L)\), and \(N={F_\iota}L'\). Then \(F_\iota'=\iota(p^*(F))\), so
\([F_\iota:F_\iota']=[F:p^*(F)]=\delta\). Also \(L'/{F_\iota}'\) is isomorphic to \(L/{F_\iota}\), hence \([L':{F_\iota}']=[L:{F_\iota}]\). 

By the tower law for \(F_\iota'\subseteq L'\subseteq N\) and
\(F_\iota'\subseteq F_\iota\subseteq N\), we have
\[
  \frac{[N:L']}{[N:F_\iota]}
  =\frac{[F_\iota:F_\iota']}{[L':F_\iota']}
  =\frac{\delta}{[L:F_\iota]}.
\]
Since \(\sigma\) fixes \(\bC\), we have  \(\bC(\sigma(u))=\sigma(\bC(u))\), and hence 
\[ 
[L':\bC(\sigma(u))]=[L:\bC(u)] . 
\] 
Using the field \(N\) to compute the height of \(\sigma(u)\), we  obtain 
\[ 
h_W(\sigma(u)) = \frac{[N:\bC(\sigma(u))]}{[N:{F_\iota}]} = \frac{[N:L']\,[L':\bC(\sigma(u))]}{[N:{F_\iota}]} = \delta\frac{[L:\bC(u)]}{[L:{F_\iota}]} = \delta h_W(u). 
\] 
Applying the first identity to \(\sigma^{-1}(u)\) we get \(h_W(u)=\delta\, h_W(\sigma^{-1}(u))\). This finishes the proof. 
\end{proof}
We now establish a criterion for isotrivial elliptic curves. We first work on the case $\deg p>1$.

\begin{lem}[{Griffon--Pazuki~\cite[Theorem~A]{GriffonPazuki}}]
\label{lem:isogenous-elliptic-curves-have-same-j-height} 
Let \(E_1,E_2\) be elliptic curves over \(\overline{F_\iota}\). If \(E_1\) and \(E_2\) are isogenous, then \(h_W(j(E_1))=h_W(j(E_2))\). 
\end{lem} 

Recall from \S\ref{subsec:field-twist-functor} that, for an elliptic curve \(E\) over \(\overline{F_\iota}\) and
\(\sigma\in\Aut_\bC(\overline{F_\iota})\), the twist \(E^{\sigma^{-1}}\) is the base change of \(E\) along
\(s_{\sigma^{-1}}:Spec\overline{F_\iota}\to\Spec\overline{F_\iota}\). In other words it is obtained by applying \(\sigma^{-1}\) to the coefficients of a Weierstrass equation of \(E\).

\begin{prop}\label{prop:base-degree-forces-isotrivial-lattes}
Let \(p:X\to X\) be a nonconstant morphism of degree \(\delta>1\), and let
\(\sigma\in\Aut_\bC(\overline{F_\iota})\) be a field automorphism satisfing \(\sigma\circ\iota=\iota\circ p^*\). If \(E\) is an elliptic curve over  \(\overline{F_\iota}\) such that  \(E\) is isogenous to \(E^{\sigma^{-1}}\), then \(E\) is isotrivial. \end{prop} 
\begin{proof} 
Lemma~\ref{lem:j-invariant-and-twisting} says \(j(E^{\sigma^{-1}})=\sigma^{-1}(j_E)\). 
As \(E^{\sigma^{-1}}\) is isogenous to \(E\), by Lemma~\ref{lem:isogenous-elliptic-curves-have-same-j-height} we get \(h_W(\sigma^{-1}(j_E))=h_W(j_E)\). 
By Lemma~\ref{lem:height-scaling-under-base-map}, we also have  
\[ 
h_W(\sigma^{-1}(j_E))=\delta^{-1}h_W(j_E). 
\] 
Since \(\delta>1\), it follows that \(h_W(j_E)=0\). Hence \(j_E\in\bC\). Therefore \(E\) is isomorphic over \(\overline{F_\iota}\) to an elliptic curve defined over \(\bC\). 
\end{proof}

We now turn to the case $\deg p=1$. We will use the following finiteness result of Griffon--Pazuki:
\begin{lem}[Griffon--Pazuki]\label{thm:griffon-pazuki-bounded-degree-isogeny-class} 
Let \(K_0\) be a one-variable function field over \(\bC\), and let \(E_0/K_0\) be a non-isotrivial elliptic curve. For every integer \(D\geq1\), the set of elements \(j'\in\overline{K_0}\) satisfying the following two conditions is finite: 
\begin{enumerate} 
\item there is an elliptic curve \(E'/\overline{K_0}\), isogenous to \(E_0\) over \(\overline{K_0}\), such that \(j'=j(E')\); 
\item \([K_0(j'):K_0]\leq D\). 
\end{enumerate} 
\end{lem}
\begin{proof} 
This is exactly \cite[Proposition~6.12]{GriffonPazuki}. Note that the biseparable condition in loc.\ cit.\ is automatically satisfied in our setting because all fields involved have characteristic zero, see \cite[\S4.2]{GriffonPazuki}. We also use the classical fact that over an algebraically closed field of characteristic zero, the $j$-invariant determines uniquely the isomorphism class of an elliptic curve, see \cite[Prop.~1.4]{SilvermanEllipticCurves}.
\end{proof}

\begin{lem}\label{lem:fixed-field-infinite-order-base} 
Let \(p\in\Aut_\bC(X)\) have infinite order, and let \(\sigma\in\Aut_\bC(\overline{F_\iota})\) extend the automorphism \(\iota\circ p^*\circ \iota^{-1}:F_\iota\to F_\iota\). Then, for every \(M\geq1\), the fixed field of \(\sigma^M\) in \(\overline{F_\iota}\) is \(\bC\). 
\end{lem} 
\begin{proof} 
Let \(u\in\overline F_\iota\) satisfy \(\sigma^M(u)=u\). Suppose that \(u\notin\bC\), and set \(L:={F_\iota}(u)\). Since \(u\) is non-constant, the extension \(L/\bC(u)\) is finite. Since \(p\) has degree \(1\), we have \(\sigma^M({F_\iota})={F_\iota}\), and therefore \(\sigma^M(L)=L\). Moreover, \(\sigma^M\) fixes \(\bC(u)\). Hence \(\sigma^M\) defines an element of the finite group \(\Aut_{\bC(u)}(L)\). Therefore, some positive power \(\sigma^{MN}\) fixes \(L\) pointwise. Since \(F_\iota\subseteq L\) and  \(\sigma\circ\iota=\iota\circ p^*\), the pullback \((p^{\circ MN})^*\) fixes \(F\) pointwise. Thus \(p^{\circ MN}=\Id_X\), contradicting that \(p\) has infinite order. Therefore every element fixed by \(\sigma^M\) lies in \(\bC\).
\end{proof}

\begin{prop}\label{prop:infinite-order-base-forces-isotrivial-lattes} 
Let \(p\in\Aut_\bC(X)\) have infinite order, and let \(\sigma\in\Aut_\bC(\overline{F_\iota})\) extend \(\iota\circ p^*\circ \iota^{-1}:F_\iota\to F_\iota\). If \(E\) is an elliptic curve over \(\overline{F_\iota}\) such that \(E\) is isogenous to \(E^{\sigma^{-1}}\), then \(E\) is isotrivial. 
\end{prop} 
\begin{proof} 
Denote \(j=j(E)\). Suppose, for contradiction, that \(E\) is not isotrivial. Then \(j\notin\bC\). Choose a finite extension \(K_0/{F_\iota}\) over which \(E\) is defined. For \(n\geq0\), the curve \(E^{\sigma^{-n}}\) is isogenous to \(E\), and by Lemma~\ref{lem:j-invariant-and-twisting} its \(j\)-invariant is \(\sigma^{-n}(j)\). Since \(p\) has degree \(1\), the automorphism \(\sigma\) preserves \(F_\iota\). Hence 
\[ 
[F_\iota(\sigma^{-n}(j)):{F_\iota}]=[{F_\iota}(j):{F_\iota}] 
\] 
for all \(n\geq0\). It follows that \([K_0(\sigma^{-n}(j)):K_0]\leq [{F_\iota}(j):{F_\iota}]\) for all \(n\geq0\). By Lemma~\ref{thm:griffon-pazuki-bounded-degree-isogeny-class}, the set \(\{\sigma^{-n}(j):n\geq0\} \) is finite. Thus there exists \(m>0\) such that \(\sigma^{-m}(j)=j\). By Lemma~\ref{lem:fixed-field-infinite-order-base}, we have  \(j\in\bC\). This is a contradiction. Hence \(E\) is isotrivial. 
\end{proof}

\subsection{Descent of Latt\`es data}
\label{subsec:Lattes-descent}
We first show that endomorphisms of elliptic curves over 
\(F\) do not enlarge after passing to \(\overline{F}\). 

\begin{lem}\label{lem:endomorphisms-of-elliptic-curves-over-F-descend}
Let \(E\) be an elliptic curve defined over \(F\). Then every endomorphism of \(E_{\overline F}\) is defined over \(F\). Moreover, if \(E=(E_0)_F\) for an elliptic curve \(E_0\) over \(\bC\), then every endomorphism of \(E_{\overline F}\) is the base change of a  \(\bC\)-endomorphism of \(E_0\).
\end{lem}

\begin{proof}
Let \(\omega\) be a nonzero invariant differential on \(E\) defined over \(F\). For each \(\psi\in\End(E_{\overline F})\), define \(a_\psi\in\overline F\) by \(\psi^*\omega=a_\psi\omega\). 
In characteristic zero the map \(\psi\mapsto a_\psi\) is an injective ring homomorphism. Moreover \(\End(E_{\overline F})\) is a finitely generated
\(\bZ\)-module by \cite[Ch.~III, Cor.~5.6 and~7.5]{SilvermanEllipticCurves}.
Thus each \(a_\psi\) is algebraic over \(\bQ\) and belongs to \(\bC\).

Fix \(\psi\in\End(E_{\overline F})\), and let \(K/F\) be a finite
Galois extension over which \(\psi\) is defined.
For every \(\sigma\in\operatorname{Gal}(K/F)\), the normalized twist
\(\psi^\sigma\) satisfies \(a_{\psi^\sigma}=\sigma(a_\psi)\) because
\(\omega\) is defined over \(F\). Since \(\sigma\) fixes \(\bC\),
we have \(a_{\psi^\sigma}=a_\psi\), hence \(\psi^\sigma=\psi\) by
injectivity. By Lemma~\ref{lem:galois-descent-normalized-twist},
\(\psi\) is defined over \(F\).

Suppose now that \(E=(E_0)_F\) for an elliptic curve \(E_0\) over
\(\bC\). Since \(F/\bC\) is regular, every \(F\)-endomorphism of \((E_0)_F\)
is the base change of a \(\bC\)-endomorphism of \(E_0\) by \cite[Ch.~I, Cor.~16.4(b)]{MilneAbelianVarieties}.
\end{proof}

\begin{lem}\label{lem:isotrivial-elliptic-finite-quotient-descends}
Let \(E_0/\bC\) be an elliptic curve and denote \(E=(E_0)_{\overline F}\). Suppose that \(\Omega\leq\Aut_{\overline F}(E)\) is a finite subgroup such that \(E/\Omega\) is \(\overline{F}\)-isomorphic to \(\bP^1_{\overline{F}}\) with quotient morphism $\pi:E\to\bP^1_{\overline{F}}$. Then there exist a translation
\(\tau\in\Aut_{\overline F}(E)\) and a finite subgroup
\(\Omega_0\leq\Aut_\bC(E_0)\) such that 
\[\tau\Omega\tau^{-1}=(\Omega_0)_{\overline F}.\]
Moreover, there exists \(M\in\PGL_2(\overline F)\) such that \(M\circ\pi\circ\tau^{-1}:E\to\bP^1_{\overline F}\) is the base change of a quotient morphism \(E_0\to\bP^1_\bC\) for the action of \(\Omega_0\) on \(E_0\).
\end{lem}

\begin{proof}
Let \(T=\Omega\cap E(\overline F)\) be the subgroup of translations contained in \(\Omega\). Since \(T\) is finite, it is contained in the torsion group \(E[N]\) for some \(N\). Note that \(E[N]=E_0[N](\bC)\) after base change. Hence \(T\) is defined over \(\bC\). Let $H$ be the image of $\Omega$ under the linear-part homomorphism. Then $H$ is a subgroup of \(\Aut_{\overline F}(E,0)\) that is defined over \(\bC\) by Lemma~\ref{lem:endomorphisms-of-elliptic-curves-over-F-descend}. Since \(T\) acts freely on \(E\), the quotient \(E/T\) has genus one by the Riemann--Hurwitz formula. Since \(E/\Omega\) has genus zero, \(\Omega\ne T\) and \(H\) is nontrivial. Hence there exists a translation $\tau\in \Aut_{\overline F}(E)$ such that \(\tau\Omega\tau^{-1}\), as a semidirect product \(T\rtimes H\), is also obtained by base change from \(\bC\). Indeed, choose a generator \(u\in H\) and a lift
\(\gamma\in\Omega\). Write $\gamma(P)=u(P)+Q$ and choose \(R\in E(\overline F)\) such that
$(id-u)R=Q$. Then one can choose $\tau(P)=P-R$. Then using the universal property of the quotient and considering the degrees, we get the existence of $M$. 
\end{proof}

Recall the notion of admissibility from \S\ref{subsec:twisted-lattes-pairs}. The following result shows that every admissible affine isogeny of an elliptic curve obtained by base change from $\bC$ is  itself obtained by base change from an affine isogeny defined over \(\bC\).

\begin{lem}\label{lem:constant-admissible-affine-isogeny}
Let \(E_0/\bC\) be an elliptic curve and set \(E=(E_0)_{\overline F}.\)
Let $\Omega_0\leq\Aut_{\bC}(E_0)$ be a finite subgroup such that $E_0/\Omega_0\simeq\bP^1_{\bC},$  and let $\Omega=(\Omega_0)_{\overline F}$.
If \(A:E\to E\) is an \((id,\Omega)\)-admissible affine isogeny, then there is an affine isogeny \(A_0:E_0\to E_0\), defined over \(\bC\), such that \(A=(A_0)_{\overline F}\).
\end{lem}

\begin{proof}
We write $A$ as \(A(P)=\alpha(P)+T\), where \(\alpha:E\to E\) is an origin-preserving isogeny and \(T\in E_0(\overline F)\).
By Lemma~\ref{lem:endomorphisms-of-elliptic-curves-over-F-descend}, there is \(\alpha_0\in\End_{\bC}(E_0)\) such that \(\alpha=(\alpha_0)_{\overline{F}}\). 
It remains to prove that $T\in E_0(\bC)$.

We now define \(\omega(P):=u(P)+Q\in\Omega_0\) where $u\in\Aut_{\bC}(E_0,0), u\neq id,$ and $Q\in E_0(\bC)$. By the \((id,\Omega)\)-admissibility of \(A\), there exists
\[
\omega'(P):=v(P)+Q'\in\Omega_0
\]
with  $v\in\Aut_{\bC}(E_0,0)$ and $Q'\in E_0(\bC)$
such that
\begin{equation}\label{equ:equ1}
A\circ\omega=\omega'\circ A. 
\end{equation}
Comparing the origin-preserving parts of \eqref{equ:equ1} gives
$\alpha_0\circ u=v\circ\alpha_0.$
Since \(\End_{\bC}(E_0)\) is commutative and  \(\alpha_0\) is surjective, it follows that 
$u=v$. Comparing the translation parts of \eqref{equ:equ1} now yields
$\alpha_0(Q)+T=u(T)+Q',$ 
and hence
\[
(id-u)T=Q'-\alpha_0(Q)\in E_0(\bC).
\]
The endomorphism $id-u:E_0\to E_0$ is an isogeny defined over \(\bC\). Therefore \(T\in E_0(\bC)\). Thus \(A_0(P):=\alpha_0(P)+T\) is an affine isogeny defined over \(\bC\), and $A=(A_0)_{\overline F}$.
\end{proof}

\begin{cor}\label{cor:constant-flat-self-coverings}
Let $\mathcal O_0=(\mathbb P^1_{\mathbb C},\nu_0)$ be a parabolic orbifold without punctures. If $R\in\overline F(z)$ defines an orbifold covering \(R:(\mathcal O_0)_{\overline F}\to (\mathcal O_0)_{\overline F}\), then it is defined over $\mathbb C$.
\end{cor}

\begin{proof}
By Lemma~\ref{lem:parabolic-orbifold-twisted-lift}, there is a cyclic Galois cover \(\pi_0:E_0\to\bP^1_\bC\) from an elliptic curve over \(\bC\) such that \(\pi_0:(E_0,1)\to\mathcal O_0\) is a covering map of orbifolds. Let \(\Omega_0\) be the deck group of \(\pi_0\). Applying Corollary~\ref{cor:parabolic-orbifold-cyclic-cover-lifts} to \((\pi_0)_{\overline F}\), we deduce that the map $R$ lifts to a finite morphism \(A:(E_0)_{\overline F}\to (E_0)_{\overline F}\) satisfying
\[
(\pi_0)_{\overline F}\circ A  =R\circ(\pi_0)_{\overline F}.
\]
The morphism $A$ is an affine isogeny and is
$(\operatorname{id},(\Omega_0)_{\overline F})$-admissible. By
Lemma~\ref{lem:constant-admissible-affine-isogeny}, it is the base change of an affine isogeny $A_0:E_0\to E_0$ defined over $\mathbb C$. Therefore $A_0$ induces a rational map $R_0\in\mathbb C(z)$ satisfying \(\pi_0\circ A_0=R_0\circ\pi_0\). After base change, comparison with the preceding identity and the surjectivity of $\pi_0$ imply $R=R_0$. 
\end{proof}

\subsection{Latt\`es presentation}
\label{subsec:geometrically-lattes-over-function-field}

\begin{defi}\label{defi:lattes-presentation}
Let \(R\in F(z)\) with degree \(>1\). We define a \emph{Latt\`es presentation} of \(R\) over \(F\) to be a tuple \((C,\Gamma,\pi,A)\), where 
\begin{itemize}
    \item \(C\) is a smooth projective curve over \(F\) of genus one,
    \item \(\Gamma\subset\Aut_F(C)\) is a finite subgroup,
    \item the morphism \(\pi:C\to\bP^1_F\) realizes the categorical quotient \(C/\Gamma\),
    \item \(A:C\to C\) is a finite morphism satisfying
\begin{equation}\label{eq:genus-one-lattes-presentation}
  \pi\circ A=R\circ\pi .
\end{equation}
\end{itemize} 
\end{defi}
If \(C(F)\neq\emptyset\), then choosing a point of \(C(F)\) endows $C$ with the structure of an elliptic curve, and the above data coincide with the ordinary definition of a Latt\`es map over $F$ (see Definition~\ref{def:lattes-map}).

\begin{prop}\label{prop:geometrically-lattes-genus-one-presentation}
Let \(R,S\in F(z)\) be commuting rational maps of degree greater than one.
Let \(\mathcal O\) be a parabolic orbifold without punctures on \(\bP^1_{\overline F}\) such that \(R_{\overline F}:\mathcal O\to\mathcal O\)
is a covering map of orbifolds. Then \(R\) and \(S\) admit Latt\`es presentations \((C,\Gamma,\pi,A)\) and \((C,\Gamma,\pi,B)\) over \(F\), respectively, such that \(C(F)\neq\emptyset\) and \(A\circ B=B\circ A\).
The group \(\Gamma\) is cyclic of order equal to the largest weight of \(\mathcal O\), and \(\pi_{\overline F}:(C_{\overline F},1)\to\mathcal O\) is a covering map of orbifolds.
\end{prop}

\begin{proof}
Let \(\nu\) be the ramification function of \(\mathcal O\). Since \(R\) and
\(S\) commute, \(S_{\overline F}\) also covers \(\mathcal O\) by
Lemma~\ref{lem:parabolic-orbifold-determined-by-covering}. Since \(R\) is
defined over \(F\), \(R_{\overline F}\) covers every Galois conjugate of
\(\mathcal O\) over \(F\). By the uniqueness assertion of the same lemma,
each of these conjugates equals \(\mathcal O\). Thus \(\nu\) is
\(\operatorname{Gal}(\overline F/F)\)-invariant.

The signature of $\nu$ is one of
\[
 (2,2,2,2),\quad(3,3,3),\quad(2,4,4),\quad(2,3,6).
\]
Let \(e\) be the largest weight of \(\mathcal O\). The divisor
\(D=\sum_{P\in\supp(\nu)}(e/\nu(P))[P]\) is defined over \(F\).
Since \(\operatorname{Pic}^0(\bP^1_F)=0\), there is an \(h\in F(z)^\times\)
with \(\operatorname{div}(h)=D-(\deg D)[\infty]\). At a point \(u\in F\)
outside the zeros and poles of \(h\), normalize \(h\) by \(h(u)=1\).
Let \(\pi:C\to\bP^1_F\) be the cover defined by \(y^e=h(z)\). By the proof of Lemma~\ref{lem:parabolic-orbifold-twisted-lift}, \(C\) has genus one and \(\pi_{\overline F}:(C_{\overline F},1)\to
\mathcal O\) is a cyclic covering of degree \(e\). Its deck group \(\Gamma\) consists of the maps \(y\mapsto\zeta y\) with \(\zeta^e=1\), all defined over \(F\). Since \(h(u)=1\), the point \((z,y)=(u,1)\) lies in \(C(F)\). We take this point as the origin of the elliptic curve \(C\).

By Corollary~\ref{cor:parabolic-orbifold-cyclic-cover-lifts}, two lifts
\(U,V\) of the same orbifold self-covering through \(\pi_{\overline F}\)
satisfy \(V=\gamma\circ U\) for some \(\gamma\in\Gamma\). If their
linear parts agree, then the linear part of \(\gamma\) is the identity,
since the linear part of \(U\) is an isogeny. Thus \(\gamma\) is a
translation. Every element of \(\Gamma\) fixes the unique point above
a point of weight \(e\), so \(\gamma=1\) and \(U=V\).

We apply again Corollary~\ref{cor:parabolic-orbifold-cyclic-cover-lifts} to get lifts \(A,B\) respectively of \(R_{\overline F}\) and \(S_{\overline F}\) through \(\pi_{\overline F}\). 
Their linear parts are defined over \(F\) by
Lemma~\ref{lem:endomorphisms-of-elliptic-curves-over-F-descend}.
Every Galois conjugate of \(A\) over \(F\) therefore lifts \(R_{\overline F}\) with the same linear part as \(A\), so equals \(A\).
Thus \(A\) descends to \(F\), and likewise \(B\). Finally, \(A\circ B\) and \(B\circ A\) lift the same map because \(R\) and \(S\) commute. Hence \(A\circ B=B\circ A\).
\end{proof}

If \((C,\Gamma,\pi,A)\) is a Latt\`es presentation over \(F\), and if \(E=\operatorname{Jac}(C)\), then \(C\) is an \(E\)-torsor. Denote its class in the Galois cohomology by \(\xi(C)\in \coh^1(F,E)\). There is an equivalence:
\begin{equation*} 
  C(F)\neq\emptyset
  \quad\Longleftrightarrow\quad
  \xi(C)=0 .
\end{equation*}
See \cite[Chapter~X]{SilvermanEllipticCurves} for more details.

\section{Proof of Theorem~\ref{mainthm:skew-product-classification}}
\label{sec:proof-thmA}
Let \(X\) be a smooth projective connected curve over \(\bC\), and let
\(F=\bC(X)\). Let \(\Phi,\Psi\) be commuting dominant rational skew
products on \(X\times\bP^1_\bC\) of fiber degrees \(m,n\geq2\),
respectively. Assume that no positive iterates of \(\Phi\) and \(\Psi\)
have fiber functions that are equal up to postcomposition by an element
of \(\PGL_2(F)\).

\subsection{Step I: commuting field automorphisms}
For a nonconstant morphism \(p:X\to X\) and an orbifold \(\mathcal O\) on \(\bP^1_F\), recall that in Definition~\ref{def:orbifold-twist} we defined a \(p^*\)-twisted orbifold \(\mathcal O^{p^*}\). Recall from Remark~\ref{rem:normalized-twist-P1} that there is a canonical \(F\)-isomorphism \(c_{\bP^1}^{p^*}:(\bP^1_F)^{p^*}\to\bP^1_F\).

\begin{lem}
There exist positive iterates \(\Phi^{\circ r}=(p,f)\) and \(\Psi^{\circ s}=(q,g)\) and a parabolic orbifold \(\mathcal O\) on \(\bP^1_F\) such that
\[
  (c_{\bP^1}^{p^*})^{-1}\circ f:\mathcal O\to\mathcal O^{p^*},
  \qquad
  (c_{\bP^1}^{q^*})^{-1}\circ g:\mathcal O\to\mathcal O^{q^*}
\]
are covering maps of orbifolds, the pullbacks of \(p_0^{\circ r},q_0^{\circ s}\) extend to commuting automorphisms \(\sigma,\tau\) of \(k=F\) or of \(k=\sK\), and the two twisted rational maps 
\((f^{\sigma^{-1}},\sigma^{-1})\) and \((g^{\tau^{-1}},\tau^{-1})\) over \(k\) commute. 
\end{lem}

\begin{proof}
Let \(p_0,q_0\) be the base maps of \(\Phi,\Psi\). By
Lemma~\ref{lem:skew-product-commuting-equation}, \(p_0,q_0\) commute.
We claim that suitable iterates of \(p_0^*,q_0^*\) can be extended to commuting automorphisms of a field containing \(F\). If both base maps are automorphisms then \(p_0^*,q_0^*\) are already commuting automorphisms of $F$. Assume that one base map, say \(p_0\), has degree greater than one. Then necessarily \(X\) has genus zero or one. As the fixed points of \(p_0\) form a nonempty finite set, some fixed point \(a\) of \(p_0\) is periodic under \(q_0\). By
Theorem~\ref{cor:iterated-skew-products-give-twisted-pairs}, there are positive integers \(r,s\) such that the pullbacks of \(p_0^{\circ r},q_0^{\circ s}\) extend to commuting automorphisms \(\sigma,\tau\) of \(\sK\), where \(F\) is embedded by Laurent expansion at \(a\).

The above arguments provide us with two integers $r,s\geq 1$ such that the iterated skew products \(\Phi^{\circ r}=(p,f)\) and \(\Psi^{\circ s}=(q,g)\) give rise, by \eqref{eq:skew-product-fiber-commutation}, to two commuting twisted rational maps
\((f^{\sigma^{-1}},\sigma^{-1})\) and \((g^{\tau^{-1}},\tau^{-1})\) over \(k=F\) or over \(k=\sK\). Consider their pullback actions on \(k(z)\) defined by \(U(h):=h^\sigma\circ f\) and \(V(h):=h^\tau\circ g\).
For integers \(i,j>0\), let \(f_i,g_j\) denote the fiber functions of \(\Phi^{\circ ri},\Psi^{\circ sj}\), respectively. We have \(U^i(z)=f_i\), \(V^j(z)=g_j\), so \(U^i(k(z))=k(f_i)\) and \(V^j(k(z))=k(g_j)\).
We claim that these fields are not equal. Indeed, if they were equal, then \(f_i=N\circ g_j\) for some \(N\in\PGL_2(k)\). Evaluating at three points of \(\bP^1(F)\) with distinct images under \(g_j\), we would obtain \(N\in\PGL_2(F)\), contrary to the hypothesis of Theorem~\ref{mainthm:skew-product-classification}.

By Proposition~\ref{prop:parabolic-orbifold-or-equal-image-fields}, 
the twisted maps \((f^{\sigma^{-1}},\sigma^{-1})\) and \((g^{\tau^{-1}},\tau^{-1})\) cover a common parabolic orbifold \(\mathcal O=(\bP^1_k,\nu)\). Taking the base change along \(\sigma\) of the covering \(f^{\sigma^{-1}}\circ c_{\bP^1}^{\sigma^{-1}}:
\mathcal O^{\sigma^{-1}}\to\mathcal O\), we deduce that 
\((c_{\bP^1}^{\sigma})^{-1}\circ f:\mathcal O\to\mathcal O^\sigma\) is a covering. Likewise \((c_{\bP^1}^{\tau})^{-1}\circ g:\mathcal O\to\mathcal O^\tau\) is a covering.

Let \(i>0\) be an integer such that \(\deg f_i=m^{ri}>12\). By iteration we obtain the covering \((c_{\bP^1}^{\sigma^i})^{-1}\circ f_i: \mathcal O\to\mathcal O^{\sigma^i}\). 
Over \(F\), let \(\mathcal Q\) be the orbifold obtained from \(\mathcal O_2^{f_i}\) by changing every weight greater than \(6\) to \(\infty\). As the weights
of \(\mathcal O_2^{f_i}\) are the least common multiples of the local degrees in the fibers of \(f_i\), they are preserved by base change. By Lemma~\ref{lem:parabolic-orbifold-determined-by-covering},
\(c_{\bP^1}^{\sigma^i}:\mathcal O^{\sigma^i}\to\mathcal Q_k\) is an isomorphism of orbifolds. Thus \(f_i:\mathcal O\to\mathcal Q_k\) is a covering.

At a geometric point \(x\) of \(\bP^1_k\), let \(e=\deg_x f_i\) and
let \(w\) be the weight of \(f_i(x)\) in \(\mathcal Q_k\). Then
\(w=e\nu(x)\), so the weight of \((f_i^*\mathcal Q)_k\) at \(x\) is
\(w/\gcd(e,w)=\nu(x)\). This holds also for \(w=\infty\), by the definition following \eqref{eq:Pakovich-minimal}. Hence
\((f_i^*\mathcal Q)_k=\mathcal O\), and \(f_i^*\mathcal Q\) is
parabolic. Since \(\sigma,\tau\) extend \(p^*,q^*\), the two maps $(c_{\bP^1}^{p^*})^{-1}\circ f$ and $(c_{\bP^1}^{q^*})^{-1}\circ g$ become the coverings for \(f\)
and \(g\) over \(k\), hence are coverings over \(F\).
\end{proof}

\subsection{Step II: monomial case}\label{subsec:monomial-step}

Let \(\Phi^{\circ r}=(p,f)\), \(\Psi^{\circ s}=(q,g)\), and \(\mathcal O\) be as in Step I. Assume first that \(\mathcal O\) has signature \((\infty,\infty)\). Its two
geometric punctures form a Galois-invariant pair, so their sum defines a reduced divisor \(D\) of degree \(2\) on \(\bP^1_F\). 

If both punctures are \(F\)-rational, let \(M\in\PGL_2(F)\) send them to \(0\) and \(\infty\), so that \(M(D)=D_{\operatorname{sp}}=[0]+[\infty]\).
Otherwise the punctures are conjugate over \(F\) and both are finite. Let \(z^2+bz+c\in F[z]\) be the monic irreducible polynomial whose roots are their affine coordinates. Set \(M(z):=z+b/2\) and \(a:=b^2/4-c\). Then \(z^2+bz+c=M(z)^2-a\), \(M(D)=D_a\), and \(a\) is a nonsquare in \(F\). In both cases let \(H(x,z)=(x,M(x,z))\) be the corresponding
fiberwise M\"obius change of coordinates over \(\bC\) as in Definition~\ref{def:classes}. Conjugating both \(\Phi^{\circ r}\) and \(\Psi^{\circ s}\) by \(H\), we may assume that \(D=D_{\operatorname{sp}}\) or \(D=D_a\).

By Definition~\ref{def:orbifold-twist}, the sum of the two punctures of
\(\mathcal O^{p^*}\) is the base change of \(D\) along \(p^*\). Its image
under \(c_{\bP^1}^{p^*}\) is \(p^*D\) on \(\bP^1_F\).
Since \((c_{\bP^1}^{p^*})^{-1}\circ f:\mathcal O\to\mathcal O^{p^*}\)
is a covering, the preimages of the two punctures of \(\mathcal O^{p^*}\)
are precisely the two punctures of \(\mathcal O\). The covering being surjective, each puncture of \(\mathcal O^{p^*}\) has a single preimage, of local degree \(m^r\). Applying the same argument to \((c_{\bP^1}^{q^*})^{-1}\circ g:\mathcal O\to\mathcal O^{q^*}\), we obtain
\begin{equation}\label{eq:main-proof-formula-1}
  f^*(p^*D)=m^rD,\qquad g^*(q^*D)=n^sD.
\end{equation}

Suppose first that \(D=D_{\operatorname{sp}}\). Since
\(p^*D_{\operatorname{sp}}=q^*D_{\operatorname{sp}}=D_{\operatorname{sp}}\),
by \eqref{eq:main-proof-formula-1} there exist \(A,B\in F^\times\) and
\(\epsilon,\delta\in\{\pm1\}\) such that
\[
  f=Bz^{\epsilon m^r},\qquad g=Az^{\delta n^s}.
\]
If \(\epsilon=-1\), the fiber function of \(\Phi^{\circ 2r}\) is
\(f^{p^*}\circ f=(B\circ p)B^{-m^r}z^{m^{2r}}\). Likewise, if
\(\delta=-1\), the fiber function of \(\Psi^{\circ 2s}\) has exponent
\(n^{2s}\). Up to replacing \(r,s\) by appropriate multiples, we obtain from \eqref{eq:skew-product-fiber-commutation} that
\[
  (B\circ q)A^{m^r}=(A\circ p)B^{n^s}.
\]
This is exactly \eqref{eq:theorem-a-coefficients} with \(c_1=B\) and \(c_2=A\).

Now suppose that \(D=D_a\). By \eqref{eq:main-proof-formula-1},
\[
  f^*D_{p^*(a)}=m^rD_a,\qquad g^*D_{q^*(a)}=n^sD_a.
\]
By Proposition~\ref{prop:nonsplit-monomial-skew-products}, the two iterates
are of non-split monomial type with the same nonsquare \(a\), and their
factors \(\lambda_1,\lambda_2\) satisfy
\((\lambda_1\circ q)\lambda_2=(\lambda_2\circ p)\lambda_1\).  

\subsection{Step III: Dickson--Tchebyshev case}\label{subsec:DT-step}

Assume next that \(\mathcal O\) has signature
\((2,2,\infty)\). Its unique puncture is an
\(F\)-rational point \(S\), and the sum of its two points of weight \(2\) is a reduced effective divisor \(B\) of degree \(2\) on \(\bP^1_F\).

Let \(L\in\PGL_2(F)\) satisfy \(L(S)=\infty\). Since \(S\) lies outside the support of \(B\), we have \(L(B)=[u]+[v]\) over \(\overline F\) for distinct \(u,v\in\overline F\). The set \(\{u,v\}\) is Galois-invariant, so \(u+v\) and \((u-v)^2\) belong to \(F\). Let 
\[M(z)=L(z)-(u+v)/2,\qquad a=(u-v)^2/16.\]
Then
\(M\in\PGL_2(F)\), \(a\in F^\times\), and \(M(S)=\infty\). Moreover, 
\[M(B)=[(u-v)/2]+[(v-u)/2]=D_{4a}\]
because \((u-v)/2\) and \((v-u)/2\) are the two roots of \(z^2=4a\).
Conjugating both \(\Phi^{\circ r}\) and \(\Psi^{\circ s}\) by \(H(x,z)=(x,M(x,z))\), we may therefore assume that \(S=\infty\) and \(B=D_{4a}\).

By Definition~\ref{def:orbifold-twist}, \(c_{\bP^1}^{p^*}\) sends the
puncture of \(\mathcal O^{p^*}\) to \(\infty\) and its two points of
weight \(2\) to the roots of \(z^2=4p^*(a)\). As
\((c_{\bP^1}^{p^*})^{-1}\circ f:\mathcal O\to\mathcal O^{p^*}\) is a covering, \(\infty\) is the only preimage of \(\infty\) under \(f\).
Each root of \(z^2=4a\) is sent by \(f\) to a root of \(z^2=4p^*(a)\) with local degree \(1\), while at every other preimage of a root of \(z^2=4p^*(a)\), the local degree of \(f\) is \(2\).
Consequently \(f^*D_{4p^*(a)}-D_{4a}\) is an effective divisor defined over \(F\) with multiplicity \(2\) at each geometric point of its support.
Applying the same argument to \((c_{\bP^1}^{q^*})^{-1}\circ g\), we
obtain effective divisors \(E_f,E_g\) on \(\bP^1_F\) such that
\begin{align}
  f^*[\infty]&=m^r[\infty],&
  g^*[\infty]&=n^s[\infty],\label{eq:main-proof-formula-2}\\
  f^*D_{4p^*(a)}&=D_{4a}+2E_f,&
  g^*D_{4q^*(a)}&=D_{4a}+2E_g.\label{eq:main-proof-formula-3}
\end{align}

By Lemma~\ref{lem:skew-product-commuting-equation}, \(p\circ q=q\circ p\)
and \(f^{q^*}\circ g=g^{p^*}\circ f\). Thus by
\eqref{eq:main-proof-formula-2}, \eqref{eq:main-proof-formula-3}, and
Proposition~\ref{prop:dickson-skew-products}, there exist
\(c_f,c_g\in F^\times\) such that
\[
  f=c_f\mathfrak D_{m^r}(z,a),\qquad g=c_g\mathfrak D_{n^s}(z,a),
\]
with \(p^*(a)=c_f^2a^{m^r}\), \(q^*(a)=c_g^2a^{n^s}\), and \(q^*(c_f)c_g^{m^r}=p^*(c_g)c_f^{n^s}\). This proves
the Dickson--Tchebyshev case of Theorem~\ref{mainthm:skew-product-classification} when \(\mathcal O\) has signature \((2,2,\infty)\).

\subsection{Step IV: isotrivial Latt\`es case}\label{subsec:isotrivial-step}

Assume that \(\mathcal O\) has no punctures. By Lemma~\ref{lem:parabolic-orbifold-signatures}, the support \(S\) of \(\nu\) in \(\bP^1(\overline F)\) consists of three or four points. Let \(P_1,P_2,P_3\) be three distinct points of \(S\), 
and let \(M\in\PGL_2(\overline F)\) send them to \(0,1,\infty\), respectively. If \(S\) has three points, then \(M(S)=\{0,1,\infty\}\).
If \(S\) has four points, let \(P_4\) be the fourth point and let \(\lambda=M(P_4)\), so \(M(S)=\{0,1,\infty,\lambda\}\).

For the remainder of this subsubsection, assume that
\(M(S)\subset\bP^1(\bC)\). This includes every three-point case and the four-point case with \(\lambda\in\bC\). Under this hypothesis we will
prove that suitable iterates of \(\Phi\) and \(\Psi\) are of isotrivial Latt\`es type.

Let \(L\) be the field of definition of \(M\) over \(F\). We claim that there is a finite Galois extension \(L/F\) of degree at most \(12\) over which \(M\) is defined and induces an isomorphism from \(\mathcal O_L\) to the
base change of an orbifold on \(\bP^1_\bC\). 
Let \(\mathcal O_0\) be the orbifold on \(\bP^1_\bC\) such that \(M(P)\) has weight \(\nu(P)\) for every \(P\in S\) and every point outside \(M(S)\) has weight \(1\).
Then \(M:\mathcal O_L\to(\mathcal O_0)_L\) is an isomorphism of orbifolds, so \([L:F]\leq12\) by Lemma~\ref{lem:degree-splitting-coordinate}. In particular, \(\mathcal O_0\) is parabolic and has no punctures. By Corollary~\ref{cor:constant-flat-self-coverings}, every covering from \((\mathcal O_0)_{\overline F}\) to itself is defined over \(\bC\). 
For each \(\gamma\in\operatorname{Gal}(\overline F/F)\), both \(M\) and \(M^\gamma\) send \(S\) onto \(M(S)\), since \(\gamma\) permutes \(S\) and fixes every point of \(M(S)\). Thus \(M^\gamma\circ M^{-1}\) permutes \(M(S)\). As any M\"obius transformation sending three distinct complex points to three complex points belongs to \(\PGL_2(\bC)\), we have \(F(M^\gamma)=F(M)\) and \(\gamma(L)=L\). Thus \(L/F\) is a finite Galois extension. Let \(Y\) be the smooth projective curve over \(\bC\) whose function field is \(L\). Let \(\rho:Y\to X\) be the morphism induced by the inclusion \(F=\bC(X)\hookrightarrow L\).

Over \(L\), the composition \((c_{\bP^1}^{p^*})^{-1}\circ f\circ M^{-1}:
(\mathcal O_0)_L\to(\mathcal O^{p^*})_L\)
is a covering of orbifolds by Step I, because \(M:\mathcal O_L\to(\mathcal O_0)_L\) is an isomorphism of orbifolds.

\begin{lem}\label{lem:isotrivial-lattes-lifts}
The morphisms \(p,q\) admit lifts \(\widetilde p,\widetilde q:Y\to Y\) such that \(\widetilde p\) commutes with \(\widetilde q^{\circ j}\) for some \(j\geq1\). Conjugation by \(H(y,z)=(y,M(y,z))\) sends the skew products induced by \(\Phi^{\circ r}\) and \(\Psi^{\circ s}\) on \(Y\times\bP^1\) to \((\widetilde p,f_0)\) and \((\widetilde q,g_0)\), respectively,
where \(f_0,g_0:\mathcal O_0\to\mathcal O_0\) are coverings over \(\bC\), and \(f_0\) commutes with \(g_0^{\circ j}\).
\end{lem}
\begin{proof}
We distinguish two possibilities, according to whether \(p,q\) are both automorphisms.  

Assume first one of \(p,q\) has degree greater than one. Let \(\sigma,\tau\) be the commuting automorphisms of \(\sK\) extending \(p^*,q^*\), obtained in Step I. They preserve \(\overline F\) because \(F\) is finite over \(p^*(F)\) and \(q^*(F)\). 

Let \(f_0=M^\sigma\circ f\circ M^{-1}\) and \(g_0=M^\tau\circ g\circ M^{-1}\). By
Definition~\ref{def:orbifold-twist}, the points of weight greater
than \(1\) in \((\mathcal O^{p^*})_{\overline F}\) are
\((c_{\bP^1}^{p^*})^{-1}(\sigma(P))\) for \(P\in S\), with
respective weights \(\nu(P)\). Since \(M(P)\in\bP^1(\bC)\), we have
\(M^\sigma(\sigma(P))=\sigma(M(P))=M(P)\). The weight of \(M(P)\)
in \(\mathcal O_0\) being \(\nu(P)\), the map \(M^\sigma\circ c_{\bP^1}^{p^*}\)
is an isomorphism from \((\mathcal O^{p^*})_{\overline F}\) to \((\mathcal O_0)_{\overline F}\), so \(f_0\) is a covering of \((\mathcal O_0)_{\overline F}\) by itself. The same argument applies to \(g_0\) and \(\tau\). Hence \(f_0,g_0\in\bC(z)\) by Corollary~\ref{cor:constant-flat-self-coverings}.

Since \(M^\sigma\circ f=f_0\circ M\in L(z)\), we have
\((M^\sigma)^\gamma\circ f=M^\sigma\circ f\) for every
\(\gamma\in\operatorname{Gal}(\overline F/L)\). By surjectivity of
\(f\), we obtain \((M^\sigma)^\gamma=M^\sigma\). Hence
\(M^\sigma\in\PGL_2(L)\), so \(\sigma(L)\subset L\) because \(L\) is the defining field of $M$.
Likewise \(\tau(L)\subset L\). Let \(\widetilde p,\widetilde q:Y\to Y\) be the lift morphisms of \(p,q\) induced by \(\sigma\vert_L,\tau\vert_L\), respectively.
Since \(\sigma\vert_L\) and \(\tau\vert_L\) commute, so do \(\widetilde p\) and \(\widetilde q\).

Assume now that \(p\) and \(q\) are both automorphisms. Let
\(\sigma,\tau\in\Aut_\bC(\overline F)\) extend \(p^*,q^*\),
respectively, and let \(f_0=M^\sigma\circ f\circ M^{-1}\) and
\(g_0=M^\tau\circ g\circ M^{-1}\). For every \(P\in S\) we again have
\(M^\sigma(\sigma(P))=M^\tau(\tau(P))=M(P)\). Thus, as in the
first case, \(f_0,g_0\) are coverings of \((\mathcal O_0)_{\overline F}\)
by itself and belong to \(\bC(z)\). From \(M^\sigma\circ f=f_0\circ M\)
and \(M^\tau\circ g=g_0\circ M\) we deduce as above that
\(\sigma(L)\subset L\) and \(\tau(L)\subset L\).
Since \(\sigma(F)=\tau(F)=F\), we have
\([\sigma(L):F]=[\tau(L):F]=[L:F]\), so \(\sigma(L)=\tau(L)=L\). Let \(\widetilde p,\widetilde q\) be the automorphisms of \(Y\)
induced by \(\sigma\vert_L,\tau\vert_L\), respectively. Any two lifts
of \(p\) to \(Y\) differ by an element of the finite group of deck
transformations of \(\rho\). Since \(p\) and \(q\) commute, conjugation by \(\widetilde q\) permutes the finite set of lifts of \(p\). Hence \(\widetilde q^{\circ j}\) commutes with \(\widetilde p\) for some \(j\geq1\).

In both cases (with \(j=1\) in the first), the lifts of \(\Phi^{\circ r}\) and \(\Psi^{\circ sj}\) to \(Y\times\bP^1\) commute by Lemma~\ref{lem:skew-product-commuting-equation}, so their conjugates by \(H\) have commuting fiber maps \(f_0\) and \(g_0^{\circ j}\), both defined over \(\bC\).
\end{proof}

Let \(\widetilde p,\widetilde q,f_0,g_0\) and \(j\) be as in Lemma~\ref{lem:isotrivial-lattes-lifts}. Then \(f_0\) and \(g_0^{\circ j}\) are commuting coverings of \(\mathcal O_0\) by itself over \(\bC\), of degrees \(m^r\) and \(n^{sj}\), respectively.
Since \(\mathcal O_0\) is parabolic and has no punctures, we may apply Proposition~\ref{prop:parabolic-coverings-twisted-lattes} to deduce that \(f_0\) and \(g_0^{\circ j}\) are Latt\`es maps induced by affine isogenies of a complex elliptic curve through the same quotient map. To summarize, \(\Phi^{\circ r}\) and \(\Psi^{\circ sj}\) are of isotrivial Latt\`es type,
with the same Galois cover \(\rho:Y\to X\) of degree \([L:F]\leq12\) and the same fiberwise M\"obius conjugation \(H\) over \(Y\).

\subsection{Step V: non-isotrivial Latt\`es case}\label{subsec:nonisotrivial-step}

Assume that \(S\) consists of four points and that
\(\lambda=M(P_4)\notin\bC\), with \(M\) and \(P_4\) as in Step IV.
By Lemma~\ref{lem:parabolic-orbifold-signatures}, all four weights are \(2\). By Lemma~\ref{lem:parabolic-orbifold-twisted-lift}, there is a cyclic Galois cover \(\pi:E\to\bP^1_{\overline F}\) from an elliptic curve such that \(\pi:(E,1)\to\mathcal O_{\overline F}\) is a covering of orbifolds. Its branch set is \(S\). If \(j(E)\in\bC\), then \(E\) is isomorphic to \((E_0)_{\overline F}\) for some elliptic curve \(E_0\) over \(\bC\). Applying Lemma~\ref{lem:isotrivial-elliptic-finite-quotient-descends} to the quotient by the deck group of \(\pi\) under this isomorphism, we obtain a M\"obius transformation sending \(S\) into \(\bP^1(\bC)\). This is impossible because the cross-ratio \(\lambda\) of the four points is invariant under M\"obius transformations and is not in \(\bC\). Thus \(j(E)\notin\bC\) for every such cover.

Let \((u,h)\) be either \((p,f)\) or \((q,g)\) from Step I.
Since \(F\) is finite over \(u^*(F)\), the embedding \(u^*\) extends to an automorphism \(\eta\) of \(\overline F\). Applying \(\eta^{-1}\)
to the covering \((c_{\bP^1}^{u^*})^{-1}\circ h\) over \(\overline F\),
we obtain the covering
\[
h^{\eta^{-1}}\circ c_{\bP^1}^{\eta^{-1}}:
(\mathcal O_{\overline F})^{\eta^{-1}}\to\mathcal O_{\overline F}.
\]
By Lemma~\ref{lem:parabolic-orbifold-twisted-lift}, \(h^{\eta^{-1}}\) lifts through \(\pi\) to a finite morphism \(E^{\eta^{-1}}\to E\).
Hence \(E^{\eta^{-1}}\) and \(E\) are isogenous. We extend a Laurent series embedding \(\iota:F\hookrightarrow\sK\) to
\(\overline F\xrightarrow{\sim}\overline{F_\iota}\) as in
\S\ref{subsec:lattes-skew-products-isotriviality}.
Since \(j(E)\notin\bC\), Proposition~\ref{prop:base-degree-forces-isotrivial-lattes}
implies that \(\deg u=1\), and
Proposition~\ref{prop:infinite-order-base-forces-isotrivial-lattes}
implies that \(u\) has finite order.

Let \(a,b\) be the orders of \(p,q\), respectively, and write
\(\Phi^{\circ ra}=(\operatorname{id}_X,R)\) and
\(\Psi^{\circ sb}=(\operatorname{id}_X,T)\). Then \(R,T\in F(z)\)
commute and have degrees greater than one. Composing the successive
twists of the coverings in Step I, we obtain coverings
\(R,T:\mathcal O\to\mathcal O\), since
\((p^*)^a=(q^*)^b=\operatorname{id}_F\).
By Proposition~\ref{prop:geometrically-lattes-genus-one-presentation},
\(R\) and \(T\) lift through the same quotient
\(\pi':C\to\bP^1_F\) to commuting finite morphisms \(A,B:C\to C\)
over \(F\), where \(C\) has genus one and \(C(F)\neq\emptyset\).
The quotient has degree \(2\), the largest weight of \(\mathcal O\),
and \(\pi'_{\overline F}:(C_{\overline F},1)\to\mathcal O_{\overline F}\)
is a covering of orbifolds. Having an \(F\)-rational point, \(C\) is an elliptic curve over \(F\) and \(A,B\) are affine isogenies. 
Recall that in the first paragraph of this subsection we proved \(j(C)\notin\bC\). Thus \(\Phi^{\circ ra}\)
and \(\Psi^{\circ sb}\) are of non-isotrivial Latt\`es type corresponding to the same elliptic curve \(C\) as stated in the last case of Theorem~\ref{mainthm:skew-product-classification}.

\bibliographystyle{amsplain}
\bibliography{biblioritt}
\end{document}